\documentclass[11pt]{amsart}
\usepackage[T1]{fontenc}
\usepackage[utf8]{inputenc}
\IfFileExists{lmodern.sty}{\usepackage{lmodern}}{}
\usepackage{amsmath,amssymb,amsthm,mathrsfs,mathtools}
\usepackage[top=1.1in, bottom=1.1in, left=1.1in, right=1.1in]{geometry}
\usepackage{booktabs,array}
\IfFileExists{needspace.sty}{\usepackage{needspace}}{\newcommand{\Needspace}[1]{\par}}
\usepackage{xcolor}
\usepackage[colorlinks=true,
            linkcolor=blue,   
            citecolor=blue,  
            urlcolor=blue]{hyperref}
\hypersetup{
 pdftitle={Positive bubble towers, mass regimes, and the Robin function in a slightly supercritical fractional Brezis--Nirenberg problem},
 pdfauthor={Salom\'on Alarc\'on and Abraham Macancela},
 pdfkeywords={Fractional Laplacian, Brezis--Nirenberg problem, Positive bubble towers, Multiplicity, Robin function, Lyapunov--Schmidt reduction, Emden--Fowler transformation}
}
\newtheorem{theorem}{Theorem}[section]
\newtheorem{lemma}[theorem]{Lemma}
\newtheorem{proposition}[theorem]{Proposition}
\newtheorem{corollary}[theorem]{Corollary}
\newcommand{\R}{\mathbb R}
\newcommand{\eps}{\varepsilon}

\newcommand{\B}{\mathcal B}
\newcommand{\HH}{\mathcal H}
\newcommand{\dd}{\,\mathrm d}
\newcommand{\PV}{\operatorname{P.V.}}
\newcommand{\Q}{\mathcal Q_\delta}
\numberwithin{equation}{section}
\allowdisplaybreaks[2]
\begin{document}

\title[Positive bubble towers, mass regimes, and the Robin function]{Positive bubble towers, mass regimes, and the~Robin function in a slightly supercritical fractional Brezis--Nirenberg problem}
\author[S. Alarc\'on]{Salom\'on Alarc\'on}
\address{Departamento de Matem\'atica, Universidad T\'ecnica Federico Santa Mar\'ia,
Avenida Espa\~na 1680, Valpara\'iso, Chile.}
\email{salomon.alarcon@usm.cl}
\author[A. Macancela]{Abraham Macancela}
\address{Departamento de Matem\'atica, Universidad T\'ecnica Federico Santa Mar\'ia,
Avenida Espa\~na 1680, Valpara\'iso, Chile.}
\email{amacancela@usm.cl}
\subjclass[2020]{Primary 35R11; Secondary 35A15, 35B09, 35B33, 35B40, 35B44, 35J08, 35J61, 47G20}
\keywords{Fractional Laplacian, Brezis--Nirenberg problem, Positive bubble towers,
Multiplicity, Robin function, Lyapunov--Schmidt reduction,
Emden--Fowler transformation}

\begin{abstract}
We construct positive bubble towers for the slightly supercritical fractional Brezis--Nirenberg problem
$$
 (-\Delta)^s u=u^{\frac{N+2s}{N-2s}+\eps}+\lambda u
$$
in the unit ball of $\R^N$ with zero exterior data.
The linear coefficient $\lambda$, which we call the mass, may be fixed or tend to zero as $\eps\downarrow0$.
Here $(-\Delta)^s$ is the integral fractional Laplacian, $0<s<1$ and $N>2s$.
In dimension three, for all $s$ just above $3/4$, we obtain towers throughout a common interval of fixed masses below $\pi^2/4$, where the local problem admits no positive classical solution at any power $p\geq5$.
Towers also occur on an interval and in a disk.
For $2s<N<4s$, we prove that the Robin function of $(-\Delta)^s-\lambda$ has its unique minimum at the origin.
The projected bubbles yield only the linearization of this minimum at $\lambda=0$.
The Lyapunov--Schmidt correction recovers its full value, which determines the outer scale and vanishes at the threshold $\lambda_{\rm crit}$ for attainment of the critical Sobolev quotient.
For each integer $k\geq1$, we construct positive radial solutions with $k$ bubbles concentrating at the origin for every fixed $\lambda\in(\lambda_{\rm crit},\lambda_1)$ in this range and every fixed $\lambda\in(0,\lambda_1)$ for $N\geq4s$, where $\lambda_1$ is the first Dirichlet eigenvalue.
For $N\geq4s$, a single choice of $\lambda(\eps)\to0$ yields at least $2k$ positive radial solutions with pairwise distinct energies, two with $j$ bubbles for each $j=1,\ldots,k$.
The mass follows a power law for $N>4s$ and a logarithmic law for $N=4s$, where the second-order threshold depends on $k$ and the full exterior profile of the bubble.
\end{abstract}
\maketitle\vspace{-0.6cm}

\section{Introduction}\label{sec:introduction}

Can one prescribe the number of bubbles in a positive solution of the slightly supercritical fractional Brezis--Nirenberg problem while keeping the mass fixed?
In the three-dimensional ball, can fractional diffusion produce bubble towers at masses for which the local problem admits no positive classical solution at or above its own critical power?

For the integral fractional Laplacian $(-\Delta)^s$ in the unit ball $B_1\subset\R^N$, we identify an interval of masses depending only on $N$ and $s$.
For each fixed mass in this interval and each integer $k\geq1$, we construct positive radial solutions with $k$ bubbles concentrating at the origin as the exponent approaches the fractional critical power from above.
When $k\geq2$, the bubbles form a tower on widely separated scales, which we determine to leading order.

In dimension three, for all $s$ just above $\frac{3}{4}$, we obtain such towers throughout a common interval of masses below the classical Brezis--Nirenberg threshold $\pi^2/4$.
Towers also occur on an interval and in a disk, where the classical Laplacian has no finite critical Sobolev exponent.
In both cases, the length of the mass interval divided by the first Dirichlet eigenvalue of $(-\Delta)^s$ tends to one as $s\downarrow N/4$ and to zero as $s\uparrow N/2$.

Let $0<s<1$ and $N>2s$.
For small $\eps>0$, we seek positive solutions of
\begin{equation}\label{Main_equation}
 (-\Delta)^s u=u^{\frac{N+2s}{N-2s}+\eps}+\lambda u\quad\text{in }B_1,
\end{equation}
subject to the exterior condition
\begin{equation}\label{Main_equation2}
 u=0\quad\text{in }\R^N\setminus B_1.
\end{equation}
We call $\lambda$ the mass and denote by $\lambda_1$ the first eigenvalue of $(-\Delta)^s$ in $B_1$ subject to \eqref{Main_equation2}.
For any bounded positive solution, the Pohozaev identity \cite{RosOtonSerraPohozaev} gives $\lambda>0$, while testing the equation against a nonnegative first eigenfunction \cite{ServadeiValdinociVariational} yields $\lambda<\lambda_1$.

The fixed-mass construction of Theorem~\ref{thm:low} covers $(0,\lambda_1)$ when $N\geq4s$ and $(\lambda_{\rm crit},\lambda_1)$ when $2s<N<4s$.
In the latter case, $\lambda_{\rm crit}$ is the unique mass in $(0,\lambda_1)$ for which the Robin function of $(-\Delta)^s-\lambda$ vanishes at the origin.
Fix $\lambda$ in the corresponding interval.
For any integer $k\geq1$ and all sufficiently small $\eps>0$, there are at least $k$ positive radial solutions, one with $j$ bubbles for each $j=1,\ldots,k$.

In dimensions $N\geq3$, we recover the local problem by setting $s=1$ in \eqref{Main_equation} and replacing \eqref{Main_equation2} by $u=0$ on $\partial B_1$.
For $\eps=0$, Brezis and Nirenberg \cite{BrezisNirenberg} proved that a positive solution exists precisely when
$$
 \frac{\lambda_1^{\rm loc}}{4}<\lambda<\lambda_1^{\rm loc}
 \quad\text{if }N=3,\qquad
 0<\lambda<\lambda_1^{\rm loc}\quad\text{if }N\geq4,
$$
where $\lambda_1^{\rm loc}$ is the first Dirichlet eigenvalue of $-\Delta$ in $B_1$.
When $N=3$, $\lambda_1^{\rm loc}=\pi^2$ and the nonexistence of positive classical solutions for $0<\lambda\leq\pi^2/4$ persists for every power above $5$ \cite{Ignat2008}.

At the critical power $5$, the positivity assumption is essential.
In the three-dimensional unit ball, Sun, Wei, and Yang \cite{SunWeiYang2025} constructed infinitely many nonradial sign-changing solutions for every $\lambda>0$.
For small $\lambda>0$, they gave a simpler proof based on a single concentrating Yamabe profile \cite{SunWeiYang2026}.
In the same regime, Fern\'andez, Medina, Neves, and Pistoia \cite{FernandezMedinaNevesPistoia2026} constructed a nonradial family using a different sign-changing solution of the Yamabe equation in $\R^3$.
As $\lambda\downarrow0$, the positive and negative parts concentrate at the origin on the same scale, and the rescaled solutions converge to this profile.

In dimension three, del Pino, Dolbeault, and Musso \cite{DDM2004} constructed positive solutions of the local problem with power $5+\eps$ for each fixed $\lambda\in(\lambda_1^{\rm loc}/4,\lambda_1^{\rm loc})$.
Their construction allows one to prescribe the number of bubbles concentrating at the origin as $\eps\downarrow0$.
For $N\geq4$, they stated an analogous result for the slightly supercritical problem at each fixed $0<\lambda<\lambda_1^{\rm loc}$ \cite{DDMDuality}.

Using a heuristic phase plane argument, the same authors \cite{DDM2004b} describe a different profile in which the bubbles are superimposed on a positive solution of the critical problem at the same mass.
The fractional solutions we construct at fixed mass converge to zero locally uniformly in $B_1\setminus\{0\}$ as $\eps\downarrow0$ (see the proof of Theorem~\ref{thm:profiles}\textup{(i)}).

As the mass tends to zero, two solutions may have the same number of bubbles.
For $N\geq5$ and $k\geq1$, del Pino, Dolbeault, and Musso \cite{DDM2003} constructed two positive radial $k$-bubble solutions of the local problem in the ball for \mbox{$\lambda=M\eps^{\frac{N-4}{N-2}}$}, with $M$ large and $\eps>0$ small.
Ge, Jing, and Pacard \cite{GJP2005} used the same power law to construct towers under a nondegeneracy condition on a reduced functional.
Musso and Pistoia \cite{MussoPistoia} obtained two positive $k$-bubble solutions in any smooth bounded domain.
In $B_1\subset\R^4$, the mass in \cite{DDM2003} is of order $1/|\log\eps|$.

For $N\geq4s$ and $k\geq1$, we can choose a single mass $\lambda(\eps)>0$ tending to zero so that, for all small $\eps>0$, the fractional problem~\mbox{\eqref{Main_equation}--\eqref{Main_equation2}} has two positive radial solutions with $j$ bubbles for each $j=1,\ldots,k$.
These $2k$ solutions have pairwise distinct energies (Corollary~\ref{cor:common-mass}).
At leading order, each pair has distinct outer scales and, for $j\geq2$, the same ratios of successive scales (Theorem~\ref{Mainresult}).

At the critical power ($\eps=0$), Servadei and Valdinoci \cite{ServadeiValdinociHigh} proved existence for every $0<\lambda<\lambda_1$ when $N\geq4s$.
For $N>4s$, Guo, Li, Pistoia, and Yan \cite{GuoLiPistoiaYan2021} constructed positive solutions that, as $\lambda\downarrow0$, develop a single bubble at any prescribed nondegenerate critical point of the Robin function of $(-\Delta)^s$.
For $s>\frac{1}{2}$ and $N\geq4s+1$, they also proved nondegeneracy of these solutions \cite{GuoLiPistoiaYan2021}.
In the unit ball, the concentration point is the origin.

The two single-bubble solutions of Theorem~\ref{Mainresult}\textup{(i)--(ii)} have the same mass and slightly supercritical exponent.
They concentrate there at comparable scales with distinct leading constants.
For each $k\geq1$, the mass that produces a pair of $k$-bubble solutions follows a power law for \mbox{$N>4s$} and a logarithmic law for $N=4s$.
In dimensions one, two, and three, this transition occurs in a fixed ball as $s$ increases to $N/4$.
In the logarithmic case, the limiting function for the outer scale has two distinct critical points precisely when the second-order parameter $\nu$ in \eqref{critical:tuned-mass} exceeds a threshold that depends on $k$ and on the full exterior profile of the bubble.

Servadei and Valdinoci \cite{ServadeiValdinociLow} also studied the critical problem for $2s<N<4s$.
As $\lambda\uparrow\lambda_1$, the critical Sobolev quotient evaluated at a first eigenfunction tends to zero, so their existence criterion \cite{ServadeiValdinociHigh} applies for $\lambda$ sufficiently close to $\lambda_1$ from below.
For $0<\lambda<\lambda_1$, De Nitti and K\"onig \cite{DeNittiKoenig} proved that the infimum of this quotient is attained if and only if the Robin function of $(-\Delta)^s-\lambda$ is negative somewhere.
In the ball we prove that this function has its unique minimum at the origin.
For every fixed $\lambda$ at which the infimum is attained, we construct positive radial towers with any prescribed number $k\geq2$ of bubbles as $\eps\downarrow0$.

\subsection{Fixed masses and the Robin threshold}

For both fixed and vanishing masses, we use the standard bubbles
\begin{equation}\label{bubbles}
 w_\mu(y)=\alpha_{N,s}
 \left(\frac{\mu}{\mu^2+|y|^2}\right)^{\frac{N-2s}{2}}
 \qquad\forall y\in\R^N,\quad\forall\mu>0,
\end{equation}
where $\alpha_{N,s}>0$ is chosen so that $(-\Delta)^s w_\mu=w_\mu^{\frac{N+2s}{N-2s}}$ in $\R^N$.

For an integer $k\geq1$, we call $(u_\eps)$ a \emph{$k$-bubble family} if there are positive scales $\mu_{1,\eps},\ldots,\mu_{k,\eps}$ with $\mu_{1,\eps}\to0$ and $\mu_{i+1,\eps}/\mu_{i,\eps}\to0$ for $1\leq i<k$ such that
$$
 \sup_{0<|y|<1}|y|^{\frac{N-2s}{2}}
 \bigg|u_\eps(y)-\sum_{i=1}^k w_{\mu_{i,\eps}}(y)\bigg|
 \rightarrow0\quad\text{as }\eps\downarrow0.
$$
Here $\mu_{1,\eps}$ is the outer scale.
For $k\geq2$ we call the profile a tower.

The bubble $w_\mu$ belongs to $L^2(\R^N)$ precisely when $N>4s$.
As $\mu\downarrow0$, its Dirichlet projection $Pw_\mu$ contributes a boundary term of order $\mu^{N-2s}$ to the critical energy at zero mass.
The squared norm $\|Pw_\mu\|_{L^2(B_1)}^2$ has order $\mu^{2s}$ for $N>4s$, $\mu^{2s}|\log\mu|$ for $N=4s$, and $\mu^{N-2s}$ for $2s<N<4s$.

For fixed $0<\lambda<\lambda_1$, the mass term dominates the boundary term for $N\geq4s$.
For $2s<N<4s$ the two have the same order.
With $\mu$ as the outer scale, the coefficient of $\mu^{N-2s}$ in the corrected reduced energy is then a positive multiple of the Robin function of $(-\Delta)^s-\lambda$ at the origin (Theorem~\ref{thm:robin-energy}).

Let $2_s^*=\frac{2N}{N-2s}$ and let $\widetilde H_0^s(B_1)$ consist of the functions in $H^s(\R^N)$ vanishing almost everywhere outside $B_1$.
For $0\leq\lambda<\lambda_1$, set
\begin{equation}\label{intro:quotient}
 S_\lambda=
 \inf_{0\neq u\in\widetilde H_0^s(B_1)}
 \frac{\|(-\Delta)^{s/2}u\|_{L^2(\R^N)}^2-\lambda\|u\|_{L^2(B_1)}^2}
 {\|u\|_{L^{2_s^*}(B_1)}^2}.
\end{equation}
Let $\Phi$ be the fundamental solution of $(-\Delta)^s$ and $G_\lambda$ the Dirichlet Green function of $(-\Delta)^s-\lambda$ in $B_1$.
The regular part $H_\lambda(x,y)=\Phi(x-y)-G_\lambda(x,y)$, defined for $x\ne y$, extends continuously to the diagonal for $\lambda=0$ in every dimension $N>2s$ and also for $0<\lambda<\lambda_1$ when $2s<N<4s$.
In these cases we define the Robin function by $g_\lambda(x)=H_\lambda(x,x)$ for $x\in B_1$.

Throughout the paper we write $\ell_\eps:=|\log\eps|$.
\begin{theorem}[Fixed mass]\label{thm:low}
Fix an integer $k\geq1$.
In parts~\textup{(i)} and~\textup{(iii)}, $c$ denotes a positive constant depending only on $N$ and $s$.
\begin{enumerate}
\item[\textup{(i)}] If $N\geq4s$, fix $\lambda=\eta\in(0,\lambda_1)$.
For all sufficiently small $\eps>0$, problem~\mbox{\eqref{Main_equation}--\eqref{Main_equation2}} has a positive radial $k$-bubble family with outer scale
$$
 \mu_{1,\eps}^{2s}\sim c\,\frac{k}{\eta}
 \begin{cases}
   \eps &\text{if }N>4s,\\
   \eps/\ell_\eps &\text{if }N=4s.
 \end{cases}
$$
\item[\textup{(ii)}] If $2s<N<4s$, the Robin function $g_\lambda$ attains its minimum only at the origin for every $0\leq\lambda<\lambda_1$.
The map $\lambda\mapsto g_\lambda(0)$ is strictly decreasing and has a unique zero $\lambda_{\rm crit}\in(0,\lambda_1)$.
For $0\leq\lambda<\lambda_1$,
$$
 S_\lambda<S_0\quad\Leftrightarrow\quad
 S_\lambda\text{ is attained}\quad\Leftrightarrow\quad
 g_\lambda(0)<0\quad\Leftrightarrow\quad\lambda>\lambda_{\rm crit}.
$$
\item[\textup{(iii)}] If $2s<N<4s$, fix $\lambda=\eta\in(\lambda_{\rm crit},\lambda_1)$.
For all sufficiently small $\eps>0$, problem~\mbox{\eqref{Main_equation}--\eqref{Main_equation2}} has a positive radial $k$-bubble family with outer scale
$$
 \mu_{1,\eps}^{N-2s}\sim c\,\frac{k\eps}{-g_\eta(0)}.
$$
\end{enumerate}
\end{theorem}
The threshold $\lambda_{\rm crit}$ is exact for attainment of $S_\lambda$.
For $0<\lambda\leq\lambda_{\rm crit}$, our results leave open whether \mbox{\eqref{Main_equation}--\eqref{Main_equation2}} has a positive solution for small $\eps>0$.

By Subsection~\ref{sec:robin-minimum}, the relative length of the mass interval in part~\textup{(iii)} satisfies
$$
 \frac{\lambda_1-\lambda_{\rm crit}}{\lambda_1}
 \rightarrow
 \begin{cases}
  1 & \text{as }s\downarrow\frac{N}{4} \quad\text{for }N=1,2,3,\\
  0 & \text{as }s\uparrow\frac{N}{2} \quad\text{for }N=1,2.
 \end{cases}
$$

In dimension three, $\lambda_{\rm crit}\to0$ and $\lambda_1$ stays bounded away from zero as $s\downarrow\frac{3}{4}$.
Thus for all $s$ just above $\frac{3}{4}$, $(\lambda_{\rm crit},\lambda_1)$ contains a common compact interval of positive length below $\lambda_1^{\rm loc}/4$.
For each such $s$ and each fixed $k\geq2$, part~\textup{(iii)} yields towers throughout this interval.
\subsection{Vanishing masses and multiplicity}

For $N\geq4s$, we now fix the number of bubbles and let $\lambda$ tend to zero with $\eps$.
By balancing the mass and boundary terms, we obtain two distinct outer scales at the same mass and exponent.

The constants $\eta_k^*,\eta_0>0$ and $\nu_k^*\in\R$ are given in \eqref{threshold:power} and \eqref{critical:tuned-constants}.
\begin{theorem}[Vanishing mass]\label{Mainresult}
Fix an integer $k\geq1$ and choose one of the following mass laws.
\begin{enumerate}
\item[\textup{(i)}] If $N>4s$, take
$$
 \lambda=\eta\,\eps^{\frac{N-4s}{N-2s}}
 \qquad\text{with fixed }\eta>\eta_k^*.
$$
\item[\textup{(ii)}]\label{thm:exist-critical} If $N=4s$, take
\begin{equation}\label{critical:tuned-mass}
 \lambda=\frac{\eta_0}{\ell_\eps}
       +\frac{\eta_0\log\ell_\eps+\nu}{\ell_\eps^2}
 \qquad\text{with fixed }\nu>\nu_k^*.
\end{equation}
\end{enumerate}
In either case, for all sufficiently small $\eps>0$, problem~\mbox{\eqref{Main_equation}--\eqref{Main_equation2}} has at least two distinct positive radial solutions with the $k$-bubble profile.
For each choice of the parameters, the two families have distinct positive limits for
$$
 \frac{\mu_{1,\eps}^{N-2s}}{\eps}\quad\text{in \textup{(i)}},
 \qquad
 \frac{\mu_{1,\eps}^{N-2s}}{\eps\ell_\eps}\quad\text{in \textup{(ii)}}.
$$
For $k\geq2$, the corresponding ratios of successive scales agree to leading order.
The energy $J_\eps$ in \eqref{intro:energy} is higher for the solution with the smaller outer scale.
The energy gap divided by $\eps$ tends to a strictly positive limit.

If $N=4s$ and $\lambda=\eta/\ell_\eps$ with fixed $\eta>\eta_0$, there is a positive radial $k$-bubble family with
$$
 \mu_{1,\eps}^{2s}\sim c\,\frac{k\eps}{\eta-\eta_0},
$$
where $c$ is the constant in Theorem~\ref{thm:low}\textup{(i)} for $N=4s$.
\end{theorem}
In \eqref{critical:tuned-mass}, $\ell_\eps\lambda$ approaches $\eta_0$ from above.
In the last assertion, $\ell_\eps\lambda=\eta>\eta_0$ is fixed.
Theorem~\ref{Mainresult} leaves open the case $\lambda=\eta_0/\ell_\eps$.

For fixed $N,s,k$, the smallness condition on $\eps$ and the asymptotic estimates in Theorems~\ref{thm:low} and~\ref{Mainresult} are uniform as $\eta$ or $\nu$ ranges over a compact subset of its stated interval.

Since $\eta_k^*$ and $\nu_k^*$ increase with $k$, the mass chosen for $k$ in Theorem~\ref{Mainresult}\textup{(i)} or \textup{(ii)} also works for every $j=1,\ldots,k$.
Within each pair the energies differ at order~$\eps$.
By Theorem~\ref{thm:profiles}\textup{(ii)}, the two $j$-bubble solutions have a common limiting energy proportional to $j$.

\begin{corollary}[Multiplicity at a common mass]\label{cor:common-mass}
Fix an integer $k\geq1$ and choose $\lambda$ as in Theorem~\ref{Mainresult}\textup{(i)} or \textup{(ii)} for this $k$.
For all sufficiently small $\eps>0$, problem~\mbox{\eqref{Main_equation}--\eqref{Main_equation2}} has at least $2k$ positive radial solutions with pairwise distinct energies.
For each $j=1,\ldots,k$, two of these solutions have the $j$-bubble profile.
\end{corollary}

Del Pino, Dolbeault, and Musso \cite{DDM2003} observed the same lower bound of $2k$ solutions for the Laplacian in dimensions $N\geq5$.
Our results do not determine the exact multiplicity.

For $N=4s$ and $\lambda=\eta/\ell_\eps$ with fixed $\eta>\eta_0$, the same comparison of limiting energies gives at least $k$ distinct levels, one for each $j=1,\ldots,k$.

In dimension three, for each fixed $0<s\leq\frac{3}{4}$, the common mass in Corollary~\ref{cor:common-mass} tends to zero.
Hence the $2k$ solutions coexist below the classical threshold $\lambda_1^{\rm loc}/4$ for all sufficiently small $\eps>0$.
\subsection{Strategy of the construction}\label{sec:novelties}

In radial Emden--Fowler variables, dilations become translations.
We expand the reduced energy through order $\eps$ with an $o(\eps)$ remainder in $C^1$ with respect to the scale parameters.
At leading order only the equation for the outer scale depends on the mass.
The other equations balance the perturbation of the exponent against interactions between adjacent bubbles.

In the local problem for $N=3$, del Pino, Dolbeault, and Musso \cite{DDM2004} project each bubble with $-\Delta-\lambda$.
We project with $(-\Delta)^s$ alone in \eqref{original-projection}, so the same approximate family and linear estimates apply for all $N>2s$.

For $2s<N<4s$, fix $0<\lambda<\lambda_1$ and let $\mu$ be the outer scale.
By Theorems~\ref{thm:projected-energy} and~\ref{thm:robin-energy}, the coefficient of $\mu^{N-2s}$ is, up to a common positive factor,
$$
 \begin{cases}
  g_0(0)-\lambda\|G_0(\cdot,0)\|_{L^2(B_1)}^2
      &\text{for the projected bubbles},\\
  g_\lambda(0) &\text{after the Lyapunov--Schmidt correction}.
 \end{cases}
$$
The limiting equation for the outer scale has a positive root exactly when this coefficient is negative.
The first expression is the linearization of $g_\lambda(0)$ at $\lambda=0$ and vanishes at $\lambda_{\rm lin}>\lambda_{\rm crit}$.
The correction at order $\eps$ thus recovers the full interval $(\lambda_{\rm crit},\lambda_1)$ in Theorem~\ref{thm:low}\textup{(iii)}.

For $N=1,2$ and $s$ close to $N/2$, $\lambda_{\rm lin}>\lambda_1$, so the two coefficients have opposite signs throughout $(\lambda_{\rm crit},\lambda_1)$.
For $N=3$ and $s$ just above $\frac{3}{4}$, $\lambda_{\rm lin}<\min\{\lambda_1,\lambda_1^{\rm loc}/4\}$.
At $\lambda=\lambda_{\rm lin}$ the projected coefficient vanishes.
The negative coefficient in the reduced energy comes entirely from the correction.

By the comparison of Ba\~nuelos and M\'endez-Hern\'andez \cite{BanuelosMendezHernandez2010}, the diagonal of the Dirichlet heat kernel in the ball is maximal at the origin.
For $2s<N<4s$ and $0\leq\lambda<\lambda_1$, this and the explicit formula for $g_0$ give
$$
 g_\lambda(x)-g_\lambda(0)\geq g_0(x)-g_0(0)>0
 \qquad\forall x\in B_1\setminus\{0\}.
$$

For the regimes of Theorem~\ref{thm:projected-energy} with $N\geq4s$, the Lyapunov--Schmidt correction changes the energy by $o(\eps)$ in $C^1$ (Proposition~\ref{red:energy-transfer}).
At $N=4s$, the first term in \eqref{critical:tuned-mass} cancels the boundary term of order $\eps\ell_\eps$, and $\eta_0\log\ell_\eps/\ell_\eps^2$ cancels the term of order $\eps\log\ell_\eps$ that depends on the outer scale.
At order $\eps$, the threshold $\nu_k^*$ depends on the finite part $c_0$ of the rescaled squared $L^2$ norm of $Pw_\mu$ in \eqref{critical:mass-constant-intro}.

For $-\Delta$ in a ball, the harmonic correction to a centered bubble is constant \cite{DDM2003}.
Here the $s$-harmonic extension $h$ of the limiting exterior datum $|y|^{-(N-2s)}$ increases strictly with $|y|$ in $B_1$.
Replacing $h$ by $h(0)$ in \eqref{critical:mass-constant} would overestimate $c_0$ and hence strictly underestimate $\nu_k^*$ in \eqref{critical:tuned-constants}.

In Theorem~\ref{Mainresult}\textup{(i)--(ii)}, the $C^1$ estimate allows us to apply degree theory near both nondegenerate critical points of the limiting energy (Proposition~\ref{prop:critical-points}).
\subsection{Concentration patterns in fractional problems}\label{sec:concentration-patterns}

Symmetry fixes the center of our towers.
The exterior condition enters the leading-order equation for the outer scale in the vanishing-mass regimes of Theorem~\ref{Mainresult}.
At fixed mass, it enters only for $2s<N<4s$, through $g_\lambda(0)$ (Theorem~\ref{thm:low}\textup{(iii)}).
For the spectral fractional Laplacian at the critical power and $N>4s$, Choi, Kim, and Lee \cite{ChoiKimLee} related the location and blow-up rate of least-energy solutions to the spectral Robin function as $\lambda\downarrow0$.

When $k=2$, our bubbles share a center and $\mu_{2,\eps}/\mu_{1,\eps}\to0$.
For our slightly supercritical power with $\lambda=0$, two positive bubbles of comparable scales concentrate, along a subsequence, at distinct points in suitable bounded domains for both the integral and the spectral fractional Laplacian \cite{DavilaLopezRiosSire}.

Consider now the critical fractional Brezis--Nirenberg problem in the ball with the odd nonlinearity $|u|^{2_s^*-2}u$, where $\frac12<s<1$.
When $4s+1\leq N\leq6s$, placing negative bubbles at the vertices of a regular polygon on a positive radial solution yields infinitely many nodal solutions for each sufficiently small fixed $\lambda>0$ \cite{GuoLiPistoiaYan2021}.
For $N>6s$, the nodal parts of least-energy radial solutions with exactly one sign change concentrate at the origin at different rates as $\lambda\downarrow0$ \cite{CoraIacopettiBN}.
At $\lambda=0$, this pattern occurs in a ball for slightly subcritical powers when $s>\frac12$ \cite{CoraIacopetti}, while alternating-sign towers form around a shrinking hole at the critical power \cite{ChenLongYang2022}.

For the fractional Yamabe problem with a potential on a conformal infinity, Chen and Kim \cite{ChenKim2018} obtained nodal towers in the slightly subcritical case and positive towers in the slightly supercritical case.

For $N\geq2$, Alarc\'on, Del Pezzo, and Quaas \cite{AlarconDelPezzoQuaas2026} obtained positive radial towers in $\R^N$ with $u^r$ in place of $\lambda u$ in \eqref{Main_equation}, $\frac{N}{N-2s}<r<\frac{N+2s}{N-2s}$.
The exponent $r$ affects the outer scale.
For the same $N$, $s$, and $k\geq2$, the successive scale ratios agree to leading order with those in the ball (Theorem~\ref{thm:profiles}\textup{(i)}).

For completeness, we compare the constants.
The superscript $\mathrm{ADPQ}$ identifies those in \cite{AlarconDelPezzoQuaas2026}.
With $b=\frac{N-2s}{2}$ and $p=\frac{N+2s}{N-2s}$, both problems have the same profile $U(z)=\alpha_{N,s}(2\cosh(z/b))^{-b}$.
By \cite{AlarconDelPezzoQuaas2026} and \eqref{constants}, we have
$$
 a_2^{\mathrm{ADPQ}}=\alpha_{N,s}\int_\R e^zU^p\dd z=a_3,
 \qquad
 a_3^{\mathrm{ADPQ}}=\frac{1}{p+1}\int_\R U^{p+1}\dd z=a_2.
$$
Since $a^{\mathrm{ADPQ}}=b$, the formulas in \cite{AlarconDelPezzoQuaas2026} with $n=k$ and index $i+1$ give
$$
 \frac{\mu_{i+1,\eps}}{\mu_{i,\eps}}
 \sim\bigg(\eps\,(k-i)\frac{a_3^{\mathrm{ADPQ}}}{a_2^{\mathrm{ADPQ}}}\bigg)^{1/b}
 =\left(\eps\,\frac{(k-i)a_2}{a_3}\right)^{1/b}
 \quad\forall\,1\leq i<k.
$$
\subsection*{Organization of the paper}

In Section~\ref{sec:preliminaries} we introduce the Emden--Fowler variables and construct the projected bubbles.
We expand the energy of this family in Section~\ref{sec:energy} and carry out the Lyapunov--Schmidt reduction in Section~\ref{sec:linear}.
For $2s<N<4s$, Section~\ref{sec:robin} shows how the Robin value $g_\lambda(0)$ determines both the attainment of $S_\lambda$ and the corrected coefficient in the reduced energy.

In Section~\ref{sec:existence} we deduce Theorem~\ref{thm:low}\textup{(ii)} from Subsection~\ref{sec:robin-minimum}.
We construct the solutions in Theorem~\ref{thm:low}\textup{(i), (iii)} and Theorem~\ref{Mainresult} by the same degree argument in all six regimes.
In Subsection~\ref{sec:profiles-energy} we establish their profiles in the energy norm and their optimal global H\"older regularity.
We prove Corollary~\ref{cor:common-mass} by combining the energy gap within each pair (Theorem~\ref{Mainresult}\textup{(i)--(ii)}) with the distinct limiting energies for different numbers of bubbles (Theorem~\ref{thm:profiles}\textup{(ii)}).

\section{Preliminaries}\label{sec:preliminaries}
For $\eps\geq0$ we set
$$
 p=2_s^*-1=\frac{N+2s}{N-2s},\qquad
 q=p-1=\frac{4s}{N-2s},\qquad
 p_\eps=p+\eps.
$$
The mass $\lambda$ may depend on $\eps$.
At fixed mass we write $\lambda=\eta$, as in Theorem~\ref{thm:low}.
For $N>4s$ the mass law in Theorem~\ref{Mainresult}(i) takes the form
$$
 \lambda=\eta\eps^{1-\frac{q}{2}},\quad \eta>\eta_k^*,\qquad
 1-\frac{q}{2}=\frac{N-4s}{N-2s}.
$$
The borderline case $N=4s$ thus corresponds to $q=2$.

\subsection{Energy spaces and the Emden--Fowler transformation}
We use the normalization
$$
 (-\Delta)^su(y)=C_{N,s}\PV\int_{\R^N}
 \frac{u(y)-u(z)}{|y-z|^{N+2s}}\dd z,\qquad
 C_{N,s}=\frac{4^s\Gamma(\frac{N+2s}{2})}{\pi^{\frac{N}{2}}|\Gamma(-s)|}.
$$
Then the bubble in \eqref{bubbles} and the fundamental solution $\Phi(y)=\gamma_{N,s}|y|^{2s-N}$ satisfy
$$
 \begin{aligned}
 (-\Delta)^sw_\mu&=w_\mu^p,\quad&
 \alpha_{N,s}^q&=4^s\frac{\Gamma(\frac{N+2s}{2})}{\Gamma(\frac{N-2s}{2})},\\
 (-\Delta)^s\Phi&=\delta_0,&
 \gamma_{N,s}&=\frac{\Gamma(\frac{N-2s}{2})}{4^s\pi^{\frac{N}{2}}\Gamma(s)}.
 \end{aligned}
$$

For real-valued $u,\psi\in C_c^\infty(\R^N)$ define
\begin{equation}\label{original-bilinear}
 \mathcal E_s(u,\psi)=\frac{C_{N,s}}{2}
 \iint_{\R^N\times\R^N}
 \frac{(u(y)-u(z))(\psi(y)-\psi(z))}{|y-z|^{N+2s}}\dd y\dd z.
\end{equation}
Let $\mathcal D^{s,2}(\R^N)$ be the completion of $C_c^\infty(\R^N)$ in the norm
$$
 \mathcal E_s(u,u)^{\frac{1}{2}}=\|(-\Delta)^{\frac{s}{2}}u\|_{L^2(\R^N)}.
$$
By Sobolev's inequality \cite[Theorem~6.5]{DNPV}, for any Cauchy sequence $(u_j)$ in this norm,
$$
 u_j\rightarrow u\quad\text{in } L^{2_s^*}(\R^N)
 \quad\text{and}\quad u_{j_\ell}\rightarrow u\quad\text{a.e.}
$$
for some $u$ and some subsequence.
For fixed $j$, Fatou's lemma in \eqref{original-bilinear} gives
$$
 \mathcal E_s(u_j-u,u_j-u)
 \leq\liminf_{\ell\to\infty}\mathcal E_s(u_j-u_{j_\ell},u_j-u_{j_\ell})
 \rightarrow0\quad\text{as }j\to\infty.
$$
Thus \eqref{original-bilinear} extends by polarization and $\mathcal D^{s,2}(\R^N)\hookrightarrow L^{2_s^*}(\R^N)$.
For $\operatorname{supp}u\subseteq\overline B_1$, H\"older's inequality gives
$$
 \|u\|_{L^2(\R^N)}\leq |B_1|^{\frac{s}{N}}\|u\|_{L^{2_s^*}(\R^N)}\leq C\mathcal E_s(u,u)^{\frac{1}{2}}.
$$
Hence, with equivalent energy and global $H^s(\R^N)$ norms,
$$
 \widetilde H_0^s(B_1)
 =\{u\in\mathcal D^{s,2}(\R^N)\mid\operatorname{supp}u\subseteq\overline B_1\}
 =\overline{C_c^\infty(B_1)}^{H^s(\R^N)}.
$$
For the last equality see \cite[Theorem~3.29(ii)]{McLean}.
In fact, for $u\in\widetilde H_0^s(B_1)$,
$$
 \operatorname{supp}u(\cdot/t)\subseteq\overline B_t\quad\forall\,0<t<1
 \quad\text{and}\quad
 u(\cdot/t)\rightarrow u\quad\text{in }H^s(\R^N)\text{ as }t\uparrow1.
$$
Mollification at radii below $1-t$ gives density even for $s=\frac{1}{2}$.
The converse follows in $L^2(\R^N)$.

Since $p_\eps+1=2_s^*+\eps$, the Sobolev inequality alone does not control the nonlinear term when $\eps>0$.
On $\widetilde H_0^s(B_1)\cap L^{p_\eps+1}(B_1)$, with the sum norm, we set
\begin{equation}\label{intro:energy}
 J_\eps(u)=\frac{1}{2}\mathcal E_s(u,u)
 -\frac{1}{p_\eps+1}\int_{B_1}|u|^{p_\eps+1}\dd y
 -\frac{\lambda}{2}\int_{B_1}u^2\dd y.
\end{equation}
The equation $J_\eps'(u)=0$ reads
\begin{equation}\label{original-weak}
 \mathcal E_s(u,\psi)
 =\int_{B_1}|u|^{p_\eps-1}u\psi\dd y
 +\lambda\int_{B_1}u\psi\dd y
\end{equation}
for every $\psi\in\widetilde H_0^s(B_1)\cap L^{p_\eps+1}(B_1)$.
For $u>0$ in $B_1$ this is the weak formulation of \eqref{Main_equation}--\eqref{Main_equation2}.

For $w\in C_c^\infty(\R^N)$, the spherical mean
$$
 \bar w(y)=\frac{1}{|\mathbb S^{N-1}|}
 \int_{\mathbb S^{N-1}}w(|y|\omega)\dd\omega
 \qquad\forall y\in\R^N
$$
belongs to $C_c^\infty(\R^N)$ since its radial profile is smooth and even.
For radial $g\in C_c^\infty(\R^N)$, $(-\Delta)^sg$ is radial.
Hence
$$
 \mathcal E_s(w-\bar w,g)
 =\int_{\R^N}(w-\bar w)(-\Delta)^sg\dd y=0
$$
by polar integration.
Taking $g=\bar w$ gives $\|\bar w\|_{\mathcal D^{s,2}(\R^N)}\leq\|w\|_{\mathcal D^{s,2}(\R^N)}$.
By density, the Sobolev embedding, and Jensen's inequality in $L^{2_s^*}(\R^N)$, spherical averaging extends to the orthogonal projection onto $\mathcal D^{s,2}_{\mathrm{rad}}(\R^N)$.
It preserves support in $\overline B_1$, is an orthogonal projection in $L^2(B_1)$, and is a contraction in $L^{p_\eps+1}(B_1)$.
For radial $u$, testing \eqref{original-weak} with $\psi$ or $\bar\psi$ gives the same identity.
It therefore suffices to test in
$$
 \mathcal Y_\eps=\widetilde H^s_{0,\mathrm{rad}}(B_1)\cap L^{p_\eps+1}(B_1).
$$
When $N=1$, $\bar w(y)=\frac{1}{2}(w(y)+w(-y))$.
In this case $s<\frac{1}{2}$, so the Poisson and Green formulas for the ball used below still apply \cite[Theorems~2.10 and~3.1]{Bucur}.

We now adapt the radial formulation of \cite[Section~2]{DelaTorreDelPinoGonzalezWei} to the exterior Dirichlet problem.
For related formulations on the line, see \cite{AoDelaTorreGonzalez2022,AlarconBarriosQuaas2023}.
For a radial function $u=u(r)$, $r=|y|>0$, set $b=\frac{N-2s}{2}$ and
\begin{equation}\label{Emden-Fowler}
 x=-b\log r,\qquad r=e^{-\frac{x}{b}},\qquad
 v(x)=\mathbb E(u)(x)=e^{-x}u(r).
\end{equation}
The interval $0<r<1$ corresponds to $x>0$ and the exterior condition becomes $v=0$ on $(-\infty,0]$.
Under critical dilations we have
$$
 \mathbb E\!\left[\mu^{-b}u (\cdot/\mu )\right](x)
 =v(x+b\log\mu)\qquad\forall\mu>0.
$$
The two weights in \eqref{EF-equation} below follow from
$$
 e^{-px}\big(|u(r)|^{p_\eps-1}u(r)+\lambda u(r)\big)
 =e^{\eps x}|v(x)|^{p_\eps-1}v(x)+\lambda e^{-qx}v(x).
$$
It remains to express $e^{-px}(-\Delta)^su(r)$ in terms of $v$.

Write $\omega_{N-1}=|\mathbb S^{N-1}|$ and fix $\mathbf e\in\mathbb S^{N-1}$.
For $z\ne0$ define
\begin{equation}\label{kernel}
 K(z)=\frac{C_{N,s}}{b}\int_{\mathbb S^{N-1}}
 \frac{\dd\omega}{\left(2\cosh\left(\frac{z}{b}\right)
 -2\mathbf e\cdot\omega\right)^{\frac{N+2s}{2}}}.
\end{equation}
Thus $K$ is the even kernel in \cite[(2.6)]{DelaTorreDelPinoGonzalezWei} evaluated at $\frac{z}{b}$ and multiplied by $\frac{C_{N,s}}{b}$.
For $N=1$ the integral is a sum over $\mathbb S^0=\{-1,1\}$ and $\omega_0=2$.

For nonnegative quantities $f$ and $g$, we write $f\simeq g$ if $C^{-1}g\leq f\leq Cg$ for some $C\geq1$ independent of the variables under consideration.
We write $f\sim g$ when $\frac{f}{g}\to1$.

\begin{lemma}\label{lem:kernel}
The kernel $K$ in \eqref{kernel} is positive and even, and
\begin{equation}\label{kernel-estimates}
 K(z)\simeq
 \begin{cases}
 |z|^{-1-2s} &\text{if }0<|z|\leq1,\\
 e^{-p|z|} &\text{if }|z|>1,
 \end{cases}
\end{equation}
with comparison constants depending only on $N$ and $s$.
Moreover,
\begin{equation}\label{Constant}
 A:=\int_\R(\cosh z-1)K(z)\dd z\in(0,\infty).
\end{equation}
Let $v\in L^1(\R,e^{-p|y|}\dd y)$.
If $v$ is $C^{1,\beta}$ near $x$ with $0<\beta\leq1$ and $\beta>2s-1$, then
\begin{equation}\label{F_operator}
 Lv(x):=\PV\int_\R(v(x)-v(y))K(x-y)\dd y+Av(x)
\end{equation}
is well defined.
If $I\subseteq\R$ is an open interval and $v\in C^{1,\beta}_{\rm loc}(I)$ with $\beta$ as above, the integrals over $|x-y|>\rho$ converge uniformly on compact subsets of $I$ as $\rho\downarrow0$, and $Lv$ is continuous on $I$.
If $s<\frac{1}{2}$ and $v$ is Lipschitz near $x$, the integral in \eqref{F_operator} converges absolutely.
\end{lemma}
\begin{proof}
By \eqref{kernel}, $K$ is positive and even.
Uniformly in $\theta=\arccos(\mathbf e\cdot\omega)\in[0,\pi]$,
\begin{align*}
 2\cosh\left(\frac{z}{b}\right)-2\cos\theta
 &=4\sinh^2\left(\frac{z}{2b}\right)+4\sin^2\frac{\theta}{2}\\
 &\simeq\begin{cases}
 z^2+\theta^2 &\text{if }0<|z|\leq1,\\
 e^{\frac{|z|}{b}} &\text{if }|z|>1.
 \end{cases}
\end{align*}
For $|z|>1$ this gives $K(z)\simeq e^{-p|z|}$ since $2bp=N+2s$.
Let $0<|z|\leq1$.
For $N\geq2$ the contribution from $\theta\geq1$ is bounded.
Since $\sin\theta\simeq\theta$ on $(0,1)$,
$$
 K(z)\simeq\int_0^1\frac{\theta^{N-2}\dd\theta}{(z^2+\theta^2)^{\frac{N+2s}{2}}}
 =|z|^{-1-2s}\int_0^{\frac{1}{|z|}}\frac{t^{N-2}\dd t}{(1+t^2)^{\frac{N+2s}{2}}}
 \simeq|z|^{-1-2s}.
$$
The last integral lies between its positive finite values with upper limits $1$ and $\infty$.
For $N=1$ the angles $0$ and $\pi$ give $K(z)\simeq|z|^{-1-2s}+1\simeq|z|^{-1-2s}$.
This proves \eqref{kernel-estimates}.
Compare \cite[Lemma~2.6]{DelaTorreDelPinoGonzalezWei}.

Since $s<1$ and $q=p-1>0$,
$$
 (\cosh z-1)K(z)\simeq
 \begin{cases}
 |z|^{1-2s} &\text{if }0<|z|\leq1,\\
 e^{-q|z|} &\text{if }|z|>1,
 \end{cases}
 \qquad\text{and hence}\qquad 0<A<\infty.
$$

The tail condition holds if $|v(y)|\leq Ce^{a|y|}$ on $\R$ for some $0\leq a<p$, since $|v(y)|e^{-p|y|}\leq Ce^{-(p-a)|y|}$.
For $\rho,M>0$, \eqref{kernel-estimates} gives
$$
 K(x-y)\leq C_\rho e^{-p|x-y|}\leq C_{\rho,M}e^{-p|y|}
 \quad\text{if } |x|\leq M,\quad |x-y|>\rho.
$$
The truncated integral converges absolutely and is continuous wherever $v$ is, by dominated convergence in $y$ and continuity of $K$ off zero.
By evenness,
$$
 \int_{|x-y|>\rho}(v(x)-v(y))K(x-y)\dd y
 =\int_\rho^\infty\big(2v(x)-v(x+z)-v(x-z)\big)K(z)\dd z.
$$
Taylor's formula gives, locally uniformly where $v$ is $C^{1,\beta}$,
\begin{align*}
 v(x\pm z)&=v(x)\pm zv'(x)+O(z^{1+\beta}),\\
 \int_0^\rho |2v(x)-v(x+z)-v(x-z)|K(z)\dd z
 &\leq C\int_0^\rho z^{\beta-2s}\dd z
 =\frac{C\rho^{1+\beta-2s}}{1+\beta-2s}\rightarrow0.
\end{align*}
Hence the principal value converges locally uniformly and $Lv$ is continuous there.
If $s<\frac{1}{2}$ and $v$ is Lipschitz near $x$, then for small $z>0$,
\[
 |v(x)-v(x\pm z)|K(z)\leq CzK(z)\leq Cz^{-2s},
 \qquad\text{with }-2s>-1.
\qedhere
\]
\end{proof}

Let $u$ be radial, $I\subseteq\R$ an open interval, and $v=\mathbb E(u)\in C^{1,\beta}_{\rm loc}(I)$ with $\beta$ as in Lemma~\ref{lem:kernel}.
Assume
$$
 \int_\R |v(x)|e^{-p|x|}\dd x
 =b\left(\int_0^1 |u(r)|r^{N-1}\dd r
 +\int_1^\infty |u(r)|r^{-1-2s}\dd r\right)<\infty.
$$
Here $b(p+1)=N$ and $b(p-1)=2s$.
Bounded functions $u$ meet the integral condition.
For $\varphi\in C_c^\infty(I)$ extended by zero and $\psi=\mathbb E^{-1}\varphi$,
$$
 \operatorname{supp}\psi\Subset\Omega:=\{Y\in\R^N\setminus\{0\}\mid-b\log|Y|\in I\},
 \quad\text{and}\quad u\in C^{1,\beta}_{\rm loc}(\Omega).
$$
Near the diagonal, the product of increments in \eqref{original-bilinear} is $O(|Y-Z|^2)$ wherever nonzero, which suffices since $s<1$.
Elsewhere use symmetry and the tail condition with the bound
$$
 |Y-Z|^{-N-2s}\leq C_{\delta,M}(1+|Z|)^{-N-2s}
 \quad\text{if } |Y|\leq M,\quad |Y-Z|>\delta>0.
$$
Thus \eqref{original-bilinear} converges absolutely.
Set $x=-b\log r$, $y=-b\log\rho$, $z=x-y$, and $v_z(x)=v(x-z)$.
Since
$$
 |r\mathbf e-\rho\omega|^2=r\rho\left(2\cosh\left(\frac{z}{b}\right)-2\mathbf e\cdot\omega\right)
 \quad\text{and}\quad (r\rho)^b e^{2x}=e^z,
$$
polar integration with $\frac{\dd r}{r}=-\frac{\dd x}{b}$, $\frac{\dd\rho}{\rho}=-\frac{\dd y}{b}$, and \eqref{kernel} gives
$$
 \frac{b}{\omega_{N-1}}\mathcal E_s(u,\psi)
 =\frac{1}{2}\int_\R K(z)\int_\R e^z(v-e^{-z}v_z)(\varphi-e^{-z}\varphi(x-z))\dd x\dd z.
$$
At fixed $z\ne0$ each term has compact support in $x$.
Translating the $v_z\varphi(x-z)$ term in $x$ first gives
\begin{align*}
 &\int_\R e^z(v-e^{-z}v_z)(\varphi-e^{-z}\varphi(x-z))\dd x\\
 &\qquad=\int_\R\big((v-v_z)(\varphi-\varphi(x-z))
            +2(\cosh z-1)v\varphi\big)\dd x.
\end{align*}
For small $|z|$ the product of increments is $O(z^2)$ on a fixed compact set and zero elsewhere.
For $|z|>\delta$, the tail estimate in the proof of Lemma~\ref{lem:kernel} controls both terms obtained by expanding $\varphi-\varphi(x-z)$.
The change of variables $(x,z)\mapsto(x-z,-z)$ preserves this region and the measure $K(z)\dd x\dd z$, so these terms contribute equally.
Letting $\delta\downarrow0$ by locally uniform convergence gives
\begin{equation}\label{EF:weak-transform}
 \begin{aligned}
 \frac{b}{\omega_{N-1}}\mathcal E_s(u,\psi)
 &=\frac{1}{2}\iint_{\R^2}(v-v_z)(\varphi-\varphi(x-z))K(z)\dd x\dd z
     +A\int_\R v\varphi\dd x\\
 &=\int_I (Lv)\varphi\dd x.
 \end{aligned}
\end{equation}

For $(-\Delta)^su$, truncate at $|Y-Z|>\delta$.
The bound on $|Y-Z|^{-N-2s}$ gives continuity by dominated convergence.
Uniformly on compact subsets of $\Omega$, Taylor's formula yields
$$
 \int_{|h|<\delta}\frac{|2u(Y)-u(Y+h)-u(Y-h)|}{|h|^{N+2s}}\dd h
 \leq C\int_0^\delta t^{\beta-2s}\dd t\rightarrow0.
$$
Thus $(-\Delta)^su$ is continuous in $\Omega$.
Symmetrizing in $Y,Z$ before taking the limit and using $r^Ne^x=e^{-px}$ give
$$
 \frac{b}{\omega_{N-1}}\mathcal E_s(u,\psi)
 =\frac{b}{\omega_{N-1}}\int_\Omega (-\Delta)^su\,\psi\dd Y
 =\int_I e^{-px}(-\Delta)^su\big(e^{-\frac{x}{b}}\big)\varphi(x)\dd x.
$$
Since $\varphi$ is arbitrary, \eqref{EF:weak-transform} and continuity give
\begin{equation}\label{fractional-laplacian}
 (-\Delta)^su(r)=e^{px}Lv(x),
 \qquad r=e^{-\frac{x}{b}}\quad\forall x\in I.
\end{equation}
See also \cite[(2.3)--(2.5)]{DelaTorreDelPinoGonzalezWei}.

For positive radial classical solutions of \eqref{Main_equation}--\eqref{Main_equation2} satisfying these hypotheses on $I=(0,\infty)$ and bounded near zero, \eqref{Emden-Fowler} and \eqref{fractional-laplacian} give
\begin{equation}\label{EF-equation}
 \begin{cases}
 Lv=e^{\eps x}v^{p_\eps}+\lambda e^{-qx}v &\text{for }x>0,\\
 v>0 &\text{for }x>0,\\
 v=0 &\text{for }x\leq0,\\
 v(x)=O(e^{-x}) &\text{as }x\to\infty.
 \end{cases}
\end{equation}
The last line of \eqref{EF-equation} follows from $e^xv(x)=u(r)$.
In particular,
$$
 \lim_{x\to\infty}e^xv(x)=u(0)
 \qquad\text{if }u\text{ is continuous at the origin}.
$$

For the weak formulation set
$$
 \HH=H^s(\R)
 \quad\text{and}\quad
 \HH_0=\big\{v\in\HH\mid v=0\text{ a.e. on }(-\infty,0]\big\}.
$$
For $f,g\in\HH$ the form associated with $L$ in \eqref{EF:weak-transform} is
\begin{equation}\label{bilinear}
 \B(f,g)=\frac{1}{2}\iint_{\R^2}
   (f(x)-f(y))(g(x)-g(y))K(x-y)\dd x\dd y
       +A\int_\R fg\dd x.
\end{equation}
Since $\|f(\cdot+z)-f\|_2\leq2\|f\|_2$ and $K(z)+|z|^{-1-2s}$ is integrable on $|z|>1$, both tails are bounded by $C\|f\|_2^2$.
Hence \eqref{kernel-estimates} and $A>0$ give
$$
 \|f\|_{\HH}^2:=\B(f,f)
 \simeq\|f\|_{L^2(\R)}^2+
 \int_{|z|\leq1}\frac{\|f(\cdot+z)-f\|_{L^2(\R)}^2}{|z|^{1+2s}}\dd z
 \simeq\|f\|_{H^s(\R)}^2.
$$
In particular, $\HH_0$ is closed in $\HH$ by $L^2$ convergence.

For the corresponding isomorphism on the full cylinder in dimensions $N\geq2$, see \cite[Lemma~3.3 and (3.9)--(3.10)]{AoDelaTorreGonzalez2022}.
The radial isomorphism below also holds for $N=1$.

\begin{proposition}\label{prop:space-isomorphism}
The transformation \eqref{Emden-Fowler} extends to continuous linear isomorphisms
$$
 \mathbb E:\mathcal D^{s,2}_{\mathrm{rad}}(\R^N)\to\HH
 \quad\text{and}\quad
 \mathbb E:\widetilde H^s_{0,\mathrm{rad}}(B_1)\to\HH_0.
$$
For $u,\psi\in\mathcal D^{s,2}_{\mathrm{rad}}(\R^N)$, let $v=\mathbb E(u)$ and $\varphi=\mathbb E(\psi)$.
Then
\begin{equation}\label{quadratic-normalization}
 \mathcal E_s(u,\psi)=\frac{\omega_{N-1}}{b}\B(v,\varphi).
\end{equation}
If $\operatorname{supp}u\subseteq\overline B_1$, then
\begin{equation}\label{integral-transform}
 \begin{aligned}
 \int_{B_1}|u|^{p_\eps+1}\dd y
 &=\frac{\omega_{N-1}}{b}\int_0^\infty e^{\eps x}|v|^{p_\eps+1}\dd x,\\
 \text{and}\qquad\int_{B_1}u^2\dd y
 &=\frac{\omega_{N-1}}{b}\int_0^\infty e^{-qx}v^2\dd x.
 \end{aligned}
\end{equation}
Both sides of the first identity in \eqref{integral-transform} may be infinite.
\end{proposition}

\begin{proof}
By spherical averaging, we may approximate any radial $u\in\mathcal D^{s,2}(\R^N)$ in energy by radial $w\in C_c^\infty(\R^N)$.
Choose a radial $\chi\in C_c^\infty(\R^N)$ equal to one near zero.
For this cutoff argument only, let $0<\varrho<1$ and define the auxiliary functions
$$
 g_\varrho(y)=\chi(y)w(\varrho y)
 \quad\text{and}\quad
 w_\varrho(y)=w(y)-g_\varrho\left(\frac{y}{\varrho}\right)
 \qquad\forall y\in\R^N.
$$
Then $w_\varrho$ vanishes near zero.
Since $\operatorname{supp}g_\varrho\subseteq\operatorname{supp}\chi$ and $\|g_\varrho\|_{C^1}\leq C$, Plancherel's identity and \cite[Proposition~3.6]{DNPV} give
$$
 |\zeta|^{2s}\leq1+|\zeta|^2\quad\forall\zeta\in\R^N
 \quad\Rightarrow\quad
 \mathcal E_s(g_\varrho,g_\varrho)
 \leq\|g_\varrho\|_2^2+\|\nabla g_\varrho\|_2^2\leq C.
$$
Since $N>2s$, scaling yields
$$
 \mathcal E_s(w-w_\varrho,w-w_\varrho)
 =\varrho^{N-2s}\mathcal E_s(g_\varrho,g_\varrho)
 \leq C\varrho^{N-2s}\to0\quad\text{as }\varrho\downarrow0.
$$
Thus smooth radial functions supported in annuli are dense in $\mathcal D^{s,2}_{\mathrm{rad}}(\R^N)$.
By \eqref{Emden-Fowler} and \eqref{EF:weak-transform}, they map onto $C_c^\infty(\R)$ with
$$
 \|w\|_{\mathcal D^{s,2}(\R^N)}^2
 =\frac{\omega_{N-1}}{b}\|\mathbb E(w)\|_{\HH}^2
 \qquad\forall w\in\mathbb E^{-1}(C_c^\infty(\R)).
$$
Since $C_c^\infty(\R)$ is dense in $\HH$, completion gives the first isomorphism and \eqref{quadratic-normalization}.

Take $u_j\to u$ in energy with $\mathbb E(u_j)\in C_c^\infty(\R)$.
By Sobolev, \eqref{quadratic-normalization}, and $A>0$,
$$
 \|u_j-u\|_{L^{2_s^*}(\R^N)}^2+A\|\mathbb E(u_j)-v\|_{L^2(\R)}^2
 \leq C\mathcal E_s(u_j-u,u_j-u)\rightarrow0.
$$
Since $r=e^{-\frac{x}{b}}$ preserves null sets in both directions, along a common subsequence
$$
 v(x)=\lim_{j\to\infty}e^{-x}u_j\big(e^{-\frac{x}{b}}\big)
 =e^{-x}u\big(e^{-\frac{x}{b}}\big)\qquad\text{for a.e. }x\in\R.
$$
The support characterization of $\widetilde H_0^s(B_1)$ gives the second isomorphism, since
$$
 u=0\text{ a.e. on }\R^N\setminus B_1
 \quad\Leftrightarrow\quad v=0\text{ a.e. on }(-\infty,0].
$$
Finally, since $N=b(p+1)$,
$$
 r^{N-1}\dd r=-\frac{1}{b}e^{-(p+1)x}\dd x
 \quad\text{and}\quad u(r)=e^xv(x).
$$
For $m>0$, the change of variables for nonnegative functions gives
$$
 \int_{B_1}|u|^m\dd y
 =\omega_{N-1}\int_0^1|u(r)|^m r^{N-1}\dd r
 =\frac{\omega_{N-1}}{b}\int_0^\infty e^{(m-p-1)x}|v|^m\dd x.
$$
Taking $m=p_\eps+1$ and $m=2$ gives \eqref{integral-transform}.
\end{proof}

For $\eps\geq0$ set
$$
 \begin{aligned}
 \mathcal X_\eps&=\HH_0\cap L^{p_\eps+1}((0,\infty),e^{\eps x}\dd x),\\
 \|v\|_{\mathcal X_\eps}
 &=\|v\|_{\HH}+
 \left(\int_0^\infty e^{\eps x}|v|^{p_\eps+1}\dd x\right)^{\frac{1}{p_\eps+1}}.
 \end{aligned}
$$
By Proposition~\ref{prop:space-isomorphism}, $\mathbb E:\mathcal Y_\eps\to\mathcal X_\eps$ is an isomorphism.
As $p+1=2_s^*$, \eqref{integral-transform} at $\eps=0$ and the Sobolev inequality give
$$
 \left(\int_0^\infty |v|^{p+1}\dd x\right)^{\frac{2}{p+1}}
 =\left(\frac{b}{\omega_{N-1}}\right)^{\frac{2}{p+1}}
 \|\mathbb E^{-1}v\|_{L^{2_s^*}(B_1)}^2
 \leq C\|v\|_{\HH}^2\qquad\forall v\in\HH_0.
$$
Thus $\mathcal X_0=\HH_0$.
We define $I_\eps,E_\eps:\mathcal X_\eps\to\R$ by
\begin{align*}
 I_\eps(v)&=\frac{1}{2}\B(v,v)-\frac{1}{p_\eps+1}
              \int_0^\infty e^{\eps x}|v|^{p_\eps+1}\dd x,\\
 E_\eps(v)&=I_\eps(v)-\frac{\lambda}{2}
              \int_0^\infty e^{-qx}v^2\dd x.
\end{align*}

\begin{proposition}\label{prop:energy}
The functional $E_\eps$ is $C^1$ on $\mathcal X_\eps$ and, for $v,\varphi\in\mathcal X_\eps$,
\begin{equation}\label{first-variation}
 E_\eps'(v)(\varphi)=\B(v,\varphi)
 -\int_0^\infty e^{\eps x}|v|^{p_\eps-1}v\varphi\dd x
 -\lambda\int_0^\infty e^{-qx}v\varphi\dd x.
\end{equation}
For $u\in\mathcal Y_\eps$ and $v=\mathbb E(u)$, the energy \eqref{intro:energy} satisfies
\begin{equation}\label{energy-normalization}
 J_\eps(u)=\frac{\omega_{N-1}}{b}E_\eps(v).
\end{equation}
Moreover, $E_\eps'(v)=0$ if and only if $u$ is a radial weak solution of \eqref{original-weak}.
\end{proposition}
\begin{proof}
Let $m=p_\eps+1>2$ and $\Omega=(0,\infty)$ or $B_1$.
By \cite[Theorem~2.8]{deFigueiredo1989} with $f(t)=|t|^{m-2}t$,
$$
 w\mapsto\frac{1}{m}\int_\Omega |w|^m\dd y
 \quad\text{is } C^1 \text{ on } L^m(\Omega)
 \quad\text{with derivative}\quad h\mapsto\int_\Omega |w|^{m-2}wh\dd y.
$$
For $v,\varphi\in\mathcal X_\eps$, the definition of the norm and the chain rule give
\begin{align*}
 \|e^{\eps x/m}v\|_{L^m(0,\infty)}
 &=\|v\|_{L^m((0,\infty),e^{\eps x}\dd x)}\leq\|v\|_{\mathcal X_\eps},\\
 \left.\frac{\dd}{\dd t}\right|_{t=0}
 \frac{1}{m}\|e^{\eps x/m}(v+t\varphi)\|_{L^m(0,\infty)}^m
 &=\int_0^\infty e^{\eps x}|v|^{m-2}v\varphi\dd x.
\end{align*}
Since $q>0$ and $A\|v\|_{L^2(\R)}^2\leq\|v\|_{\HH}^2$,
\begin{align*}
 |\B(v,\varphi)|&\leq\|v\|_{\HH}\|\varphi\|_{\HH},\\
 \left|\int_0^\infty e^{-qx}v\varphi\dd x\right|
 &\leq\|v\|_{L^2(\R)}\|\varphi\|_{L^2(\R)}
 \leq\frac{1}{A}\|v\|_{\HH}\|\varphi\|_{\HH}.
\end{align*}
This proves $E_\eps\in C^1(\mathcal X_\eps,\R)$ and \eqref{first-variation}.

Applying \eqref{quadratic-normalization} and \eqref{integral-transform} to the three terms in \eqref{intro:energy} gives \eqref{energy-normalization}.
On $B_1$, the cited theorem and $\widetilde H_0^s(B_1)\hookrightarrow L^2(B_1)$ give $J_\eps\in C^1$ on $\widetilde H_0^s(B_1)\cap L^m(B_1)$ with the sum norm.
For each such test $\psi$, spherical averaging gives $\bar\psi\in\mathcal Y_\eps$.
By radiality of $u$ and differentiation of \eqref{energy-normalization} along $u+t\bar\psi$ at $t=0$,
$$
 J_\eps'(u)(\psi)=J_\eps'(u)(\bar\psi)
 =\frac{\omega_{N-1}}{b}E_\eps'(v)(\mathbb E(\bar\psi)).
$$
Since every radial test equals its mean and $\mathbb E(\mathcal Y_\eps)=\mathcal X_\eps$,
\[
 E_\eps'(v)=0\quad\Leftrightarrow\quad J_\eps'(u)=0
 \quad\Leftrightarrow\quad u\text{ solves }\eqref{original-weak}.
\qedhere
\]
\end{proof}

For $v\in\mathcal X_\eps$ positive on $(0,\infty)$, $E_\eps'(v)=0$ is the weak form of the first equation in \eqref{EF-equation} by Proposition~\ref{prop:energy}.
Membership in $\mathcal X_\eps$ alone does not imply $v(x)=O(e^{-x})$.
Indeed, $w(x)=\max\{x,0\}e^{-x}$ lies in $H^1(\R)\cap\HH_0$ and
$$
 e^{\eps x}w^{p_\eps+1}=x^{p_\eps+1}e^{-(p+1)x}\in L^1(0,\infty),
 \quad\text{but}\quad e^xw(x)=x\quad\forall x>0.
$$
For the solutions constructed below, we obtain $v(x)=O(e^{-x})$ by iterating a convolution estimate in the proof of Proposition~\ref{red:critical}.

For $v\in\HH_0$, the contributions of $y<0<x$ and $x<0<y$ to the double integral in \eqref{bilinear} with $f=g=v$ are equal by evenness of $K$ and cancel the factor $\frac{1}{2}$.
Since $v=0$ a.e. on $(-\infty,0]$ and $A,K>0$,
$$
 \B(v,v)\geq\int_0^1 |v(x)|^2\left(\int_x^\infty K(z)\dd z\right)\dd x
 \geq c\int_0^1\frac{|v(x)|^2}{x^{2s}}\dd x,
$$
where we used $\int_{-\infty}^0 K(x-y)\dd y=\int_x^\infty K(z)\dd z \simeq 1+\int_x^1 z^{-1-2s}\dd z\simeq x^{-2s}$ for $0<x\leq1$ by \eqref{kernel-estimates}.
In particular,
$$
 \int_0^1\frac{|v(x)|^2}{x}\dd x\leq C\B(v,v)
 \qquad\forall\,v\in\HH_0\quad\text{when }s=\frac{1}{2}.
$$

\subsection{Projected bubbles}\label{sec:projected-bubbles}

For every $\mu>0$, the bubble \eqref{bubbles} attains the sharp Sobolev constant \cite{CotsiolisTavoularis,Lieb1983}
$$
 S_{N,s}=\inf_{0\ne v\in\mathcal D^{s,2}(\R^N)}
 \frac{\mathcal E_s(v,v)}{\|v\|_{L^{2_s^*}(\R^N)}^2}
 =\frac{\mathcal E_s(w_\mu,w_\mu)}{\|w_\mu\|_{L^{2_s^*}(\R^N)}^2}.
$$
Since $w_\mu(r)\sim\alpha_{N,s}\mu^b r^{-2b}$ as $r\to\infty$,
$$
 w_\mu\in L^2(\R^N)\quad\Leftrightarrow\quad 4b>N
 \quad\Leftrightarrow\quad N>4s.
$$

Since $p+1=2_s^*$, we have $w_\mu^p\in L^{(2_s^*)'}(\R^N)$.
H\"older's and Sobolev's inequalities allow us to extend the weak equation for $w_\mu$ by density from $C_c^\infty(\R^N)$ to all test functions in $\mathcal D^{s,2}(\R^N)$.
By Lax--Milgram, the $\mathcal E_s$-orthogonal projection $Pw_\mu$ onto $\widetilde H_0^s(B_1)$ satisfies
\begin{equation}\label{original-projection}
 \mathcal E_s(Pw_\mu,\psi)=\mathcal E_s(w_\mu,\psi)
 =\int_{B_1}w_\mu^p\psi\dd y
 \quad\forall\psi\in\widetilde H_0^s(B_1).
\end{equation}
Set $\pi_\mu=Pw_\mu-w_\mu$.
For $N\geq3$, the local bubble obtained by setting $s=1$ in \eqref{bubbles} has constant harmonic correction $-w_\mu(1)$ in $B_1$ (cf.\ \cite[(2.7)]{DDM2003}).

For fixed $\mu>0$, $w_\mu^p\in C^\infty(\overline B_1)$.
By \cite[Propositions~1.1 and~1.4]{RosOtonSerra} with $\beta=2-s$,
$$
 Pw_\mu\in C^s(\R^N)\cap C^{2+s}_{\rm loc}(B_1)
 \quad\text{and}\quad \pi_\mu=-w_\mu\quad\text{on }\R^N\setminus B_1.
$$
Taylor's formula and boundedness give locally uniform convergence of symmetric truncations.
By \eqref{original-projection},
$$
 \int_{B_1}(-\Delta)^s\pi_\mu\,\psi\dd y=\mathcal E_s(\pi_\mu,\psi)=0
 \quad\forall\psi\in C_c^\infty(B_1).
$$
Hence $(-\Delta)^s\pi_\mu=0$ pointwise in $B_1$.
By uniqueness in \cite[Theorem~2.10]{Bucur},
\begin{equation}\label{poisson-projection}
 \pi_\mu(y)=-\int_{|z|>1}\mathcal{P}_s(y,z)w_\mu(z)\dd z
 \qquad\forall y\in B_1.
\end{equation}
For $|y|<1<|z|$, we have \cite[Definition~1.8, (1.22), and Lemma~A.5]{Bucur}
$$
 \mathcal{P}_s(y,z)=\frac{\Gamma(\frac{N}{2})\sin(\pi s)}{\pi^{\frac{N}{2}+1}}
 \frac{(1-|y|^2)^s}{(|z|^2-1)^s|y-z|^N}>0.
$$
Indeed, by the classical Poisson formula, for \(|y|<1<\rho\),
$$
 \int_{\mathbb S^{N-1}}\frac{\dd\omega}{|y-\rho\omega|^N}
 =\frac{\omega_{N-1}\rho^{2-N}}{\rho^2-|y|^2},
$$
which also holds for \(N=1\) by direct summation.
Hence, using polar coordinates and setting \(t=(\rho^2-1)/(1-|y|^2)\), we obtain
$$
 \int_{|z|>1}\mathcal P_s(y,z)\dd z
 =\frac{\sin(\pi s)}{\pi}\int_0^\infty\frac{t^{-s}}{1+t}\dd t
 =1.
$$
The maximum principle and \eqref{poisson-projection} yield
\begin{equation}\label{projection-sign}
 0<Pw_\mu(y)<w_\mu(y),\quad
 0<-\pi_\mu(y)\leq w_\mu(1)\leq\alpha_{N,s}\mu^b
 \quad\forall y\in B_1.
\end{equation}
By uniqueness $Pw_\mu$ is radial, so $Pw_\mu\in\mathcal Y_\eps$ for every $\eps\geq0$.

For $|z|\geq1$, normalizing the bubble in \eqref{bubbles} gives
$$
 \frac{w_\mu(z)}{\alpha_{N,s}\mu^b}
 =(\mu^2+|z|^2)^{-b}\rightarrow |z|^{-2b}
 \quad\text{as }\mu\downarrow0.
$$
To apply \cite[Theorem~2.10]{Bucur}, extend the exterior datum $|z|^{-2b}$ by one in $B_1$ to obtain a bounded continuous function on $\R^N$.
The unique continuous solution of the $s$-harmonic Dirichlet problem is
$$
 h(y)=
 \begin{cases}
 \displaystyle\int_{|z|>1}\mathcal{P}_s(y,z)|z|^{-2b}\dd z &\text{if }|y|<1,\\
 |y|^{-2b} &\text{if }|y|\geq1.
 \end{cases}
$$
By uniqueness, $h$ is radial.
We also write $h$ and $\pi_\mu$ for their radial profiles.

The Poisson formulas give, for every $\mu>0$,
$$
 h,\pi_\mu\in C(\overline B_1),\qquad
 h(1)=1\quad\text{and}\quad\pi_\mu(1)=-w_\mu(1).
$$
Positivity and unit mass give $0<h<1$ in $B_1$, so $h$ is nonconstant.

For $0<R<1$, $|y|\leq R$, and $|z|>1$,
$$
 \frac{\mathcal{P}_s(y,z)}{\mathcal{P}_s(0,z)}
 =(1-|y|^2)^s\frac{|z|^N}{|y-z|^N}
 \quad\text{and}\quad |y-z|\geq(1-R)|z|.
$$
By homogeneity and the product rule, for every integer $j\geq0$,
\begin{align*}
 |D_y^j(|y-z|^{-N})|
 &\leq C_j |y-z|^{-N-j}\leq C_{R,j}|z|^{-N-j},\\
 \|\mathcal{P}_s(\cdot,z)\|_{C^j(\overline B_R)}
 &\leq C_{R,j}\mathcal{P}_s(0,z)\sum_{m=0}^j |z|^{-m}
 \leq C_{R,j}\mathcal{P}_s(0,z).
\end{align*}
Bounded data and unit mass justify differentiation under the integrals, so $h,\pi_\mu\in C^\infty(B_1)$.

In the variables \eqref{Emden-Fowler}, the bubble $w_1$ becomes
$$
 U(x):=\mathbb E(w_1)(x)
 =\alpha_{N,s}\left(2\cosh\frac{x}{b}\right)^{-b}
 \qquad\forall x\in\R.
$$
For $\xi>0$, set $\mu=e^{-\frac{\xi}{b}}$.
With $r=e^{-\frac{x}{b}}$, \eqref{bubbles} gives
$$
 \begin{aligned}
 U_\xi(x)&:=\mathbb E(w_\mu)(x)
 =\alpha_{N,s}\left(\frac{r}{\mu}+\frac{\mu}{r}\right)^{-b}
 =U(x-\xi),\\
 \Pi_\xi(x)&:=\mathbb E(\pi_\mu)(x)=e^{-x}\pi_\mu(r),\\
 V_\xi(x)&:=\mathbb E(Pw_\mu)(x)=U_\xi(x)+\Pi_\xi(x).
 \end{aligned}
$$
For every $\xi>0$ the exterior condition reads
$$
 \Pi_\xi(x)=-U_\xi(x)\quad\text{and}\quad V_\xi(x)=0\qquad\forall x\leq0.
$$
We differentiate in $\xi$ at fixed $x$.
For centers $\xi_i>0$ we write
$$
 \mu_i=e^{-\frac{\xi_i}{b}},\qquad
 (U_i,\Pi_i,V_i)=(U_{\xi_i},\Pi_{\xi_i},V_{\xi_i}).
$$

\begin{lemma}\label{lemmacotas}
For every $\xi>0$ and $x\in\R$,
\begin{equation}\label{profile-bounds}
 \begin{aligned}
 |\partial_\xi U_\xi|&=|U_\xi'|\leq U_\xi\leq\alpha_{N,s}e^{-|x-\xi|},\\
 |\partial_\xi\Pi_\xi|&\leq-\Pi_\xi\leq Ce^{-\xi-|x|},\\
 |\partial_\xi V_\xi|&\leq pV_\xi,\qquad 0\leq V_\xi\leq U_\xi.
 \end{aligned}
\end{equation}
Moreover, $V_\xi>0$ on $(0,\infty)$.
For each integer $n\geq1$, the following bounds hold on $\R$ with $C_n=C_n(N,s)$.
\begin{equation}\label{profile:higher-derivatives}
 |\partial_\xi^n U_\xi|\leq C_n U_\xi,\quad
 |\partial_\xi^n\Pi_\xi|\leq C_n(-\Pi_\xi),\quad
 |\partial_\xi^n V_\xi|\leq C_n V_\xi.
\end{equation}
The profiles $U_\xi,\Pi_\xi\in\HH$ and $V_\xi\in\HH_0$ satisfy
$$
 LU_\xi=U_\xi^p\quad\text{on }\R,\qquad
 L\Pi_\xi=0\quad\text{and}\quad LV_\xi=U_\xi^p\quad\text{on }(0,\infty).
$$
For every $\varphi\in\HH_0$,
\begin{equation}\label{weak-projection}
 \B(V_\xi,\varphi)=\int_0^\infty U_\xi^p\varphi\dd x
 \quad\text{and}\quad \B(\Pi_\xi,\varphi)=0.
\end{equation}
In particular, for any two centers $\xi_i,\xi_j>0$,
\begin{equation}\label{interaction-symmetry}
 \int_0^\infty U_i^p V_j\dd x
 =\B(V_i,V_j)=\int_0^\infty U_j^p V_i\dd x.
\end{equation}
For each $\eps\geq0$, the map $\xi\mapsto V_\xi$ is of class $C^1$ from $(0,\infty)$ into $\mathcal X_\eps$.
All its derivatives exist in $\HH_0$ and satisfy
$$
 \sup_{\xi>0}\|\partial_\xi^n V_\xi\|_{\HH}\leq C_n
 \qquad\forall n\geq1.
$$
\end{lemma}

\begin{proof}
By Proposition~\ref{prop:space-isomorphism}, $U_\xi,\Pi_\xi\in\HH$ and $V_\xi\in\HH_0$.
For $\varphi\in\HH$ set $\psi=\mathbb E^{-1}\varphi$.
Using \eqref{quadratic-normalization}, the weak equation for $w_\mu$, and $N=b(p+1)$, we obtain
\begin{align*}
 \B(U_\xi,\varphi)
 &=\frac{b}{\omega_{N-1}}\int_{\R^N}w_\mu^p\psi\dd y\\
 &=\int_\R e^{(p+1-\frac{N}{b})x}U_\xi^p\varphi\dd x
 =\int_\R U_\xi^p\varphi\dd x.
\end{align*}
If $\varphi\in\HH_0$, then $\psi\in\widetilde H_0^s(B_1)$ and \eqref{original-projection} yields
$$
 \B(V_\xi,\varphi)=\B(U_\xi,\varphi)
 =\int_0^\infty U_\xi^p\varphi\dd x.
$$
This proves \eqref{weak-projection}.
Taking $\xi=\xi_i$ and $\varphi=V_j$ gives \eqref{interaction-symmetry} by symmetry.

For fixed $\mu>0$, both $w_\mu$ and $\pi_\mu$ are bounded on $\R^N$.
They are smooth on $\R^N$ and in $B_1$, respectively.
Applying \eqref{fractional-laplacian} with $I=\R$ and $I=(0,\infty)$, respectively, gives
$$
 \begin{aligned}
 LU_\xi(x)&=e^{-px}w_\mu(r)^p=U_\xi(x)^p &&\quad\forall x\in\R,\\
 L\Pi_\xi(x)&=e^{-px}(-\Delta)^s\pi_\mu(r)=0 &&\quad\forall x>0.
 \end{aligned}
$$
Hence $LV_\xi=U_\xi^p$ on $(0,\infty)$.

Direct differentiation gives
\begin{equation}\label{bubble-derivative}
 U'(z)=-\tanh\left(\frac{z}{b}\right)U(z),\qquad
 \partial_\xi w_\mu(r)=\frac{\mu^2-r^2}{\mu^2+r^2}w_\mu(r).
\end{equation}
Since $\partial_\xi U_\xi=-U_\xi'$ and $2\cosh t\geq e^{|t|}$, the first bound in \eqref{profile-bounds} follows.
By \eqref{projection-sign}, $0<V_\xi<U_\xi$ on $(0,\infty)$.
Moreover,
$$
 \begin{aligned}
 -\Pi_\xi(x)&\leq\alpha_{N,s}\mu^b e^{-x}
 =\alpha_{N,s}e^{-\xi-x} &&\quad\text{if }x>0,\\
 -\Pi_\xi(x)&=U_\xi(x)\leq\alpha_{N,s}e^{-\xi+x} &&\quad\text{if }x\leq0.
 \end{aligned}
$$

For $m\in\{1,p\}$ and $T_\mu(r)=(\mu^2-r^2)/(\mu^2+r^2)$, we have
$$
 \partial_\xi T_\mu=-\frac{1-T_\mu^2}{b}
 \quad\text{and}\quad \partial_\xi(w_\mu^m)=mT_\mu w_\mu^m.
$$
Thus $\partial_\xi^n(w_\mu^m)/w_\mu^m$ is a polynomial in $T_\mu$.
Indeed, starting from $1$ at $n=0$, each differentiation replaces the polynomial $P(t)$ by $mtP(t)-(1-t^2)P'(t)/b$.
Since $|T_\mu|\leq1$ and $U_\xi(x)=e^{-x}w_\mu(r)$ at fixed $x$,
$$
 |\partial_\xi^n(w_\mu^m)|\leq C_n w_\mu^m
 \quad\text{and}\quad |\partial_\xi^n(U_\xi^m)|\leq C_n U_\xi^m
 \quad\forall n\geq1,
$$
with $C_1=m$.

Fix $0<R<1$ and an integer $n\geq1$.
For $\xi>0$, the Poisson kernel bound and $|\partial_\xi^n w_\mu|\leq C_n w_\mu\leq C_n\alpha_{N,s}$ outside $B_1$ give
$$
 \sup_{|y|\leq R}\mathcal{P}_s(y,z)|\partial_\xi^n w_\mu(z)|
 \leq C_{R,n}\mathcal{P}_s(0,z)\qquad\forall\,|z|>1.
$$
Thus we may differentiate \eqref{poisson-projection} in $\xi$ under the integral.
Dominated convergence also gives continuity in $y\in B_1$, and
$$
 |\partial_\xi^n\pi_\mu(y)|
 \leq C_n\int_{|z|>1}\mathcal{P}_s(y,z)w_\mu(z)\dd z
 =C_n(-\pi_\mu(y))\qquad\forall y\in B_1.
$$

The case $m=1$ and the identity $\Pi_\xi=-U_\xi$ for $x\leq0$ thus give
$$
 |\partial_\xi^n\Pi_\xi|\leq C_n(-\Pi_\xi)
 \quad\text{and}\quad |\partial_\xi\Pi_\xi|\leq-\Pi_\xi\quad\text{on }\R.
$$

Since $0\leq-\Pi_\xi\leq U_\xi$ and $U$ is bounded, for $x,\xi>0$ and $n\geq0$,
$$
 |\partial_\xi^n V_\xi(x)|+|\partial_\xi^n(U_\xi^p)(x)|
 \leq C_n U_\xi(x)\leq C_n e^{\xi-x}.
$$
On compact $\xi$-intervals, the mean value theorem and the estimate at order $n+1$ bound the difference quotients of the $n$th derivatives by $Ce^{-x}$.
Since $p_\eps=p+\eps$,
$$
 \int_0^\infty e^{\eps x}(e^{-x})^{p_\eps+1}\dd x
 =\int_0^\infty e^{-(p+1)x}\dd x=\frac{1}{p+1}.
$$
Thus dominated convergence gives, with the pointwise derivatives,
$$
 \xi\mapsto(V_\xi,U_\xi^p)\ \text{is }C^\infty\text{ in }L^2(0,\infty)^2,
 \qquad \xi\mapsto V_\xi\ \text{is }C^1\text{ in }L^{p_\eps+1}((0,\infty),e^{\eps x}\dd x).
$$
By \eqref{bilinear}, $\|\varphi\|_{L^2(0,\infty)}\leq A^{-1/2}\|\varphi\|_{\HH}$.
Thus Lax--Milgram gives a Dirichlet inverse $L^2(0,\infty)\to\HH_0$ of norm at most $A^{-1/2}$.
Applying it to $U_\xi^p$ in \eqref{weak-projection} yields smooth dependence of $V_\xi$ in $\HH_0$ and, for $n\geq1$,
\begin{align*}
 \B(\partial_\xi^n V_\xi,\varphi)
 &=\int_0^\infty\partial_\xi^n(U_\xi^p)\varphi\dd x
 \qquad\forall\varphi\in\HH_0,\\
 \|\partial_\xi^n V_\xi\|_{\HH}^2
 &\leq \frac{1}{A}\int_0^\infty|\partial_\xi^n(U_\xi^p)|^2\dd x\\
 &\leq \frac{C_n^2}{A}\int_{-\xi}^\infty U(z)^{2p}\dd z
 \leq \frac{C_n^2}{A}\|U^p\|_{L^2(\R)}^2.
\end{align*}
The embedding $\HH_0\hookrightarrow L^2(0,\infty)$ identifies these derivatives with the pointwise ones almost everywhere.
The sum norm then gives $C^1$ dependence in $\mathcal X_\eps$.

We now need a bound that captures the vanishing of $V_\xi$ at the boundary.
To estimate the derivatives in terms of $V_\xi$ itself, fix $n\geq1$ and choose $C_n$ so that $|\partial_\xi^n(U_\xi^p)|\leq C_nU_\xi^p$, with $C_1=p$.
For either choice of sign, set
$$
 w=C_nV_\xi\pm\partial_\xi^n V_\xi.
$$
By truncation, $w_+=\max\{w,0\}$ and $w_-=\max\{-w,0\}$ lie in $\HH_0$, and \eqref{bilinear} gives
$$
 \B(w_+,w_-)=-\iint_{\R^2}w_+(x)w_-(y)K(x-y)\dd x\dd y\leq0.
$$
By the choice of $C_n$, testing the equation for $w$ with $w_-$ yields
\begin{align*}
 0&\leq\int_0^\infty\bigl(C_nU_\xi^p
 \pm\partial_\xi^n(U_\xi^p)\bigr)w_-\dd x\\
 &=\B(w,w_-)\leq-\|w_-\|_{\HH}^2.
\end{align*}
Hence $w\geq0$ almost everywhere and, by interior continuity, throughout $(0,\infty)$.
Since $V_\xi=0$ on $(-\infty,0]$, we conclude that
\[
 |\partial_\xi^n V_\xi|\leq C_nV_\xi
 \quad\text{and}\quad |\partial_\xi V_\xi|\leq pV_\xi\quad\text{on }\R.
\qedhere
\]
\end{proof}

\Needspace{12\baselineskip}
\begin{lemma}\label{lem:boundary-profile}
As $\mu=e^{-\frac{\xi}{b}}\to0$, uniformly for $y\in B_1$,
\begin{equation}\label{pi-expansion}
 \begin{aligned}
 \pi_\mu(y)&=-\alpha_{N,s}\mu^b h(y)+O(\mu^{b+2}),\\
 \partial_\xi\pi_\mu(y)&=\alpha_{N,s}\mu^b h(y)+O(\mu^{b+2}).
 \end{aligned}
\end{equation}
The radial profile $h$ is strictly increasing on $[0,1]$ and satisfies
$$
 0\leq h(r)-h(0)\leq Cr^2\qquad\forall r\in[0,1].
$$
At the origin,
$$
 h(0)=\frac{\Gamma\left(\frac{N}{2}\right)}{\Gamma(s)\Gamma(b+1)}
 \quad\text{and}\quad g_0(0)=\gamma_{N,s}h(0),
$$
where $g_0$ is the Robin function of $(-\Delta)^s$ in $B_1$.

As $\xi\to\infty$, locally uniformly in $z\in\R$,
\begin{equation}\label{Pi-local}
 \begin{aligned}
 e^{2\xi}\Pi_\xi(\xi+z)&\rightarrow-\alpha_{N,s}h(0)e^{-z},\\
 e^{2\xi}(\partial_\xi\Pi_\xi)(\xi+z)&\rightarrow\alpha_{N,s}h(0)e^{-z}.
 \end{aligned}
\end{equation}
Here we differentiate at fixed $x$ before setting $x=\xi+z$.
\end{lemma}

\begin{proof}
For $|z|\geq1$, the bound $0\leq1-(1+t)^{-b}\leq bt$ for $t\geq0$ and \eqref{bubble-derivative} give
$$
 \begin{aligned}
 0&\leq\frac{\alpha_{N,s}\mu^b}{|z|^{2b}}-w_\mu(z)
 \leq\frac{b\alpha_{N,s}\mu^{b+2}}{|z|^{2b+2}},\\
 0&\leq\partial_\xi w_\mu(z)+w_\mu(z)
 =\frac{2\mu^2 w_\mu(z)}{\mu^2+|z|^2}\leq2\alpha_{N,s}\mu^{b+2}.
 \end{aligned}
$$
By \eqref{poisson-projection} and its derivative in Lemma~\ref{lemmacotas}, integration against the probability measure $\mathcal P_s(y,z)\dd z$ gives
$$
 0\leq\pi_\mu+\alpha_{N,s}\mu^b h\leq b\alpha_{N,s}\mu^{b+2},
 \quad 0\leq-\partial_\xi\pi_\mu-\pi_\mu\leq2\alpha_{N,s}\mu^{b+2}
 \quad\text{in }B_1.
$$
This proves \eqref{pi-expansion} uniformly in $y$.

For $0<r=|y|<1$, the Poisson formula for $h$ and \cite[(3.3)]{Bucur} give the first equality below.
The second follows from \cite[Theorems~3.1 and~3.3]{Bucur}.
$$
 r^{-2b}-h(r)=\frac{G_0(y,0)}{\gamma_{N,s}}
 =\frac{r^{-2b}}{\mathrm B(b,s)}
 \int_0^{\frac{1-r^2}{r^2}}\frac{u^{s-1}}{(1+u)^{\frac N2}}\dd u.
$$
Thus $H_0(y,0)=\gamma_{N,s}h(r)$, so $g_0(0)=\gamma_{N,s}h(0)$ by continuity.
Since $b+s=\frac{N}{2}$, the integral over $(0,\infty)$ is $\mathrm B(b,s)$.
Subtracting and setting $(1+u)^{-1}=r^2t$, we obtain
\begin{equation}\label{boundary:h-beta}
 \begin{split}
 h(r)&=\frac{r^{-2b}}{\mathrm B(b,s)}
 \int_{\frac{1-r^2}{r^2}}^\infty\frac{u^{s-1}}{(1+u)^{\frac{N}{2}}}\dd u\\
 &=\frac{1}{\mathrm B(b,s)}\int_0^1 t^{b-1}(1-r^2t)^{s-1}\dd t.
 \end{split}
\end{equation}
Dominated convergence with majorant $t^{b-1}(1-t)^{s-1}$ extends the last integral to $r=0,1$.
In particular,
$$
 h(0)=\frac{1}{b\,\mathrm B(b,s)}
 =\frac{\Gamma\left(\frac{N}{2}\right)}{\Gamma(s)\Gamma(b+1)}.
$$
Since $s<1$, $(1-r^2t)^{s-1}$ increases strictly with $r$ on $[0,1]$ for each $t\in(0,1)$.
Thus \eqref{boundary:h-beta} gives strict monotonicity of $h$.
By radiality $\nabla h(0)=0$, so Taylor's formula on $\overline B_{1/2}$ gives the quadratic bound there.
For $\frac{1}{2}\leq r\leq1$, we have $h(r)-h(0)\leq1\leq4r^2$.

Finally, differentiate at fixed $x$ before setting $x=\xi+z$.
For $|z|\leq M<\xi$,
$$
 r=\mu e^{-\frac{z}{b}}
 \quad\text{and}\quad
 0\leq h(r)-h(0)\leq C\mu^2e^{-\frac{2z}{b}}=O_M(\mu^2).
$$
Thus \eqref{pi-expansion} and $\mu^b=e^{-\xi}$ give \eqref{Pi-local}, since
\[
\begin{aligned}[b]
 e^{2\xi}(\Pi_\xi,\partial_\xi\Pi_\xi)(\xi+z)
 &=e^{-z}\mu^{-b}(\pi_\mu,\partial_\xi\pi_\mu)(r)\\
 &=\alpha_{N,s}e^{-z}h(0)(-1,1)+O_M(\mu^2).
\end{aligned}
\qedhere
\]
\end{proof}

\subsection{The scale parameters}

Fix an integer $k\geq1$, $0<\delta<1$ and $0<\eps<\delta^2$.
For $\boldsymbol\Lambda=(\Lambda_1,\ldots,\Lambda_k)\in\Q:=[\delta,\delta^{-1}]^k$, we use the centers of \cite[(2.8)]{DDM2003}.
With $\mu_i^b=e^{-\xi_i}$,
\begin{equation}\label{xi}
 \begin{alignedat}{2}
 \xi_1&=\frac{\ell_\eps}{2}+\log\Lambda_1,
 &\qquad \mu_1^b&=\frac{\sqrt\eps}{\Lambda_1},\\
 \xi_j-\xi_{j-1}&=\ell_\eps-\log\Lambda_j,
 &\qquad \left(\frac{\mu_j}{\mu_{j-1}}\right)^b&=\eps\Lambda_j
 \quad\forall\,2\leq j\leq k.
 \end{alignedat}
\end{equation}
The bound $\ell_\eps>2|\log\delta|$ gives $0<\xi_1<\cdots<\xi_k$.
Set
\begin{equation}\label{tower-profile}
 V=\sum_{i=1}^k V_i,\qquad
 d_{ij}:=|\xi_i-\xi_j|\quad\forall\,1\leq i,j\leq k,\ i\ne j.
\end{equation}
Summing the gaps in \eqref{xi} gives, uniformly on $\Q$,
$$
 \xi_i=\left(i-\frac{1}{2}\right)\ell_\eps+\log\Lambda_1-\sum_{m=2}^i\log\Lambda_m
 =\left(i-\frac{1}{2}\right)\ell_\eps+O(1)
 \quad\forall\,1\leq i\leq k.
$$
For $1\leq i\leq k$, the boundary and interaction factors are
\begin{equation}\label{orders}
 e^{-2\xi_i}=\frac{\eps^{2i-1}}{\Lambda_1^2}\prod_{m=2}^i\Lambda_m^2
 \quad\text{and}\quad
 e^{-d_{ij}}=\eps^{j-i}\prod_{m=i+1}^j\Lambda_m\quad\forall\,i<j\leq k.
\end{equation}
Empty sums and products equal zero and one, respectively.

We first vary the centers independently at fixed $x$.
By \eqref{xi},
\begin{equation}\label{center-derivatives}
 \Lambda_j\,\partial_{\Lambda_j}\xi_i=
 \begin{cases}
  1 &\text{if }j=1,\\
  -1 &\text{if }2\leq j\leq i,\\
  0 &\text{if }j>i,
 \end{cases}
 \qquad |\partial_{\Lambda_j}\xi_i|\leq\frac{1}{\delta}
 \quad\forall\,1\leq i,j\leq k.
\end{equation}
The common shifts in Section~\ref{sec:energy} are independent of $\boldsymbol\Lambda$.
They preserve the gaps, scale ratios and \eqref{center-derivatives}, while rescaling the boundary factors in \eqref{orders}.

Unless stated otherwise, estimates are uniform on $\Q$ as $\eps\downarrow0$.
For $O_{C^1(\Q)}$ and $o_{C^1(\Q)}$ this includes all first derivatives in $\boldsymbol\Lambda$.
Constants may depend on $N,s,k,\delta$ and on the chosen compact ranges of the fixed mass $\lambda$ or the parameters $\eta,\nu$.

\section{Energy of the projected family}\label{sec:energy}

By \eqref{orders} and the exponential decay of $U$, only adjacent bubbles interact at order $\eps$, as in the local case \cite[Section~2]{DDM2003}.
To choose the outer scale, we compare the mass and boundary terms.

With $h$ as in Lemma~\ref{lem:boundary-profile}, the energy of one bubble and the coefficients of the exponent, interaction and boundary terms are
\begin{equation}\label{constants}
 \begin{gathered}
 (a_1,a_2)=\left(\frac{s}{N},\frac{1}{p+1}\right)
              \int_\R U^{p+1}\dd z,\\
 a_3=\alpha_{N,s}\int_\R e^zU^p\dd z,\qquad
 a_4=\frac{h(0)}{2}a_3.
 \end{gathered}
\end{equation}
These constants are positive and finite since $p>1$ and $U(z)\leq Ce^{-|z|}$.
For the mass term we have
$$
 e^{-qz}U(z)^2\sim\alpha_{N,s}^2e^{(2-q)z}
 \quad\text{as }z\to-\infty,\qquad q-2=\frac{4s-N}{b}.
$$
Thus for $N>4s$ we set
\begin{equation}\label{high-mass-constant}
 a_5=\frac{1}{2}\int_\R e^{-qz}U^2\dd z.
\end{equation}
For every $N>2s$, the substitution $r=e^{\frac{2z}{b}}$ and the beta integral give
\begin{equation}\label{a3-closed}
 a_3=\frac{b\alpha_{N,s}^{p+1}}{2}
 \int_0^\infty\frac{r^{\frac{N}{2}-1}}{(1+r)^{\frac{N}{2}+s}}\dd r
 =\frac{b\alpha_{N,s}^2}{\omega_{N-1}\gamma_{N,s}}.
\end{equation}
For $2s<N<4s$ the leading mass term involves the projection.
Set
\begin{equation}\label{low-mass-constant}
 \begin{gathered}
 G_*(x)=e^x-e^{-x}h(e^{-\frac{x}{b}})\quad\forall x>0,\\
 d_{N,s}=\frac{\alpha_{N,s}^2}{2}
 \int_0^\infty e^{-qx}G_*(x)^2\dd x.
 \end{gathered}
\end{equation}
Since $q>2$ and $0<G_*(x)\leq e^x$ for $x>0$, we have $0<d_{N,s}<\infty$.
Also, $a_4=\frac{a_3}{2\gamma_{N,s}}g_0(0)$ by Lemma~\ref{lem:boundary-profile}.

In Theorem~\ref{Mainresult}\textup{(i)--(ii)}, each pair of outer scales corresponds to two critical points of a function of $t=\Lambda_1^{-1}$ (Proposition~\ref{prop:critical-points}).
For $N>4s$ and $\eta>0$, set
\begin{equation}\label{threshold:power}
 \begin{aligned}
 \mathfrak f_\eta(t)&=ka_2\log t+a_4t^2-\eta a_5t^q
 \quad\forall t>0,\\
 \eta_k^*&=\frac{4a_4}{a_5q^2}
 \left(\frac{ka_2q}{2a_4(2-q)}\right)^{\frac{2-q}{2}}.
 \end{aligned}
\end{equation}
For $N=4s$, Lemma~\ref{lem:critical-mass-refinement} gives the finite part
\begin{equation}\label{critical:mass-constant-intro}
 c_0=\lim_{\mu\downarrow0}\left(
 \frac{b}{\omega_{N-1}\mu^{2b}}\int_{B_1}(Pw_\mu)^2\dd y
 -b\alpha_{N,s}^2\log\frac{1}{\mu}\right)<0.
\end{equation}
For $N=4s$, we use the formula in \eqref{critical:tuned-mass} for every fixed $\nu\in\R$.
The condition $\nu>\nu_k^*$ in Theorem~\ref{Mainresult}\textup{(ii)} singles out the range in which $\mathfrak g_\nu$ has two nondegenerate critical points (Proposition~\ref{prop:critical-points}).
Set
\begin{equation}\label{critical:tuned-constants}
 \begin{gathered}
 \eta_0=\frac{4a_4}{\alpha_{N,s}^2},\qquad
 \nu_k^*=\eta_0\bigg(2+\log\frac{ka_2}{2a_4}
                         -\frac{2c_0}{\alpha_{N,s}^2}\bigg),\\
 \mathfrak g_\nu(t)=ka_2\log t+
 a_4t^2\bigg(2\log t-\frac{\nu}{\eta_0}-\frac{2c_0}{\alpha_{N,s}^2}\bigg)
 \quad\forall t>0.
 \end{gathered}
\end{equation}

To vary the outer scale while keeping the gaps in \eqref{xi} fixed, take $\varsigma_\eps>|\log\delta|$ independent of $\boldsymbol\Lambda$ and set
\begin{equation}\label{energy:common-centers}
 \xi_1=\varsigma_\eps+\log\Lambda_1
 \quad\text{and}\quad
 \xi_j-\xi_{j-1}=\ell_\eps-\log\Lambda_j
 \quad\forall\,2\leq j\leq k.
\end{equation}
This shifts each center in \eqref{xi} by $\varsigma_\eps-\frac{\ell_\eps}{2}$ and preserves \eqref{center-derivatives}.
Throughout the rest of this section we use the centers in \eqref{energy:common-centers}.
As in \eqref{tower-profile}, we write $V=\sum_{i=1}^k V_i$ with $V_i=V_{\xi_i}$.

\Needspace{5\baselineskip}
\begin{theorem}[Energy of the projected families]\label{thm:projected-energy}
Fix an integer $k\geq1$, $0<s<1$, $N>2s$ and $0<\delta<1$.
For each pair $(\lambda,\varsigma_\eps)$ in the table below, we have
\begin{equation}\label{energy:unified-expansion}
 E_\eps(V)
 =C_\eps+\eps\Psi_{\rm proj}(\boldsymbol\Lambda)+o_{C^1(\Q)}(\eps),
\end{equation}
where
\begin{equation}\label{energy:constant}
 \begin{aligned}
 C_\eps&=ka_1+\eps k\left[b_{\rm exp}
           -a_2\left(\varsigma_\eps+\frac{k-1}{2}\ell_\eps\right)\right],\\
 b_{\rm exp}&=\frac{1}{p+1}\int_\R U^{p+1}
                \left(\frac{1}{p+1}-\log U\right)\dd z.
 \end{aligned}
\end{equation}
The function $\Psi_{\rm proj}$ splits as
\begin{equation}\label{energy:common-function}
 \Psi_{\rm proj}(\boldsymbol\Lambda)
 =f(t)+\sum_{i=2}^k\bigl((k-i+1)a_2\log\Lambda_i-a_3\Lambda_i\bigr).
\end{equation}
In \eqref{energy:common-function} only $f$ depends on the mass.
We fix $\eta>0$ and $\nu\in\R$.
\begin{center}
\normalfont
\renewcommand{\arraystretch}{1.75}
\setlength{\tabcolsep}{4.5pt}
\begin{tabular}{@{}ccccl@{}}
\toprule
Case & Dimension & Mass $\lambda$ & $\varsigma_\eps$ & $f(t)$, \quad $t=\Lambda_1^{-1}$\\
\midrule
(Hv) & $N>4s$ & $\eta\eps^{1-\frac{q}{2}}$ & $\frac{\ell_\eps}{2}$
 & $\mathfrak f_\eta(t)$\\
(Hf) & $N>4s$ & fixed $\lambda>0$ & $\frac{\ell_\eps}{q}$
 & $ka_2\log t-\lambda a_5t^q$\\
(Cv) & $N=4s$ & $\frac{\eta}{\ell_\eps}$ & $\frac{\ell_\eps}{2}$
 & $ka_2\log t+a_4\left(1-\frac{\eta}{\eta_0}\right)t^2$\\
(Cf) & $N=4s$ & fixed $\lambda>0$ & $\frac{\ell_\eps+\log\ell_\eps}{2}$
 & $ka_2\log t-\frac{\lambda\alpha_{N,s}^2}{4}t^2$\\
(Ct) & $N=4s$ & \eqref{critical:tuned-mass} & $\frac{\ell_\eps-\log\ell_\eps}{2}$
 & $\mathfrak g_\nu(t)$\\
(L) & $2s<N<4s$ & fixed $\lambda\geq0$ & $\frac{\ell_\eps}{2}$
 & $ka_2\log t+(a_4-\lambda d_{N,s})t^2$\\
\bottomrule
\end{tabular}
\end{center}
Here \textup{v}, \textup{f} and \textup{t} stand for vanishing, fixed and logarithmically tuned masses.
\end{theorem}

Assume $0\leq\lambda\leq\lambda_*<\lambda_1$.
For $N\geq4s$, the reduced energy has the same expansion by Proposition~\ref{red:energy-transfer}.
In (L), Theorem~\ref{thm:robin-energy} gives the single replacement
$$
 (a_4-\lambda d_{N,s})t^2\quad\longmapsto\quad \frac{a_3}{2\gamma_{N,s}}g_\lambda(0)t^2.
$$

\subsection{Single bubble, interactions and exponent}\label{sec:single-bubble}

In this subsection we assume $\frac{\ell_\eps}{2}-\log\ell_\eps\leq\varsigma_\eps\leq C\ell_\eps$.
Since $t=\Lambda_1^{-1}$, \eqref{energy:common-centers} gives
$$
 e^{-2\xi_1}=e^{-2\varsigma_\eps}t^2,\qquad
 e^{-2\varsigma_\eps}\leq\eps\ell_\eps^2,\qquad
 e^{-(\xi_1+\xi_2)}=\eps\Lambda_2 e^{-2\xi_1}\quad\text{if }k\geq2.
$$
Only case (Ct) of Theorem~\ref{thm:projected-energy} requires the sharper boundary estimate in Lemma~\ref{lem:critical-boundary-rate}.
The symbols $O_{C^1_\xi}$ and $o_{C^1_\xi}$ control both the remainder and its first derivative as $\xi\to\infty$.

\begin{lemma}\label{lem:single}
With $a_1,a_4$ as in \eqref{constants},
\begin{equation}\label{single-expansion}
 I_0(V_\xi)=a_1+a_4e^{-2\xi}+o_{C^1_\xi}(e^{-2\xi}).
\end{equation}
Consequently,
\begin{equation}\label{single-sum}
 \sum_{i=1}^k I_0(V_i)=ka_1+a_4e^{-2\xi_1}
 +o_{C^1(\Q)}(e^{-2\varsigma_\eps}).
\end{equation}
\end{lemma}

\begin{proof}
Testing \eqref{weak-projection} with $V_\xi\in\HH_0$ gives
\begin{equation}\label{single-identity}
 I_0(V_\xi)=\frac{1}{2}\int_0^\infty U_\xi^p V_\xi\dd x
            -\frac{1}{p+1}\int_0^\infty V_\xi^{p+1}\dd x.
\end{equation}
For $X\geq0$ and $Y\geq-X$, set
$$
 \Theta(X,Y)=(X+Y)^{p+1}-X^{p+1}-(p+1)X^pY.
$$
Since $\Theta(X,0)=\Theta_Y(X,0)=0$ and $\Theta_{YY}=p(p+1)(X+Y)^q$, Taylor's formula in $Y$ and the homogeneity identity $X\Theta_X=(p+1)\Theta-Y\Theta_Y$ give
$$
 |\Theta|+X|\Theta_X|+|Y\Theta_Y|\leq C\max\{X,X+Y\}^qY^2.
$$
For $(X,Y)=(U_\xi,\Pi_\xi)$ we have $X+Y=V_\xi\leq X$, so \eqref{profile-bounds} gives
$$
 |\Theta_\xi|+|\partial_\xi\Theta_\xi|\leq CU_\xi^q\Pi_\xi^2,
 \qquad \Theta_\xi=\Theta(U_\xi,\Pi_\xi).
$$
With $z=x-\xi$ and $q+2=p+1>2$, we obtain
\begin{equation}\label{single-remainder}
 \begin{aligned}
 \int_0^\infty (|\Theta_\xi|+|\partial_\xi\Theta_\xi|)\dd x
 &\leq Ce^{-4\xi}\int_{-\xi}^\infty e^{-q|z|-2z}\dd z\\
 &=Ce^{-4\xi}\bigg(\int_0^\xi e^{(2-q)z}\dd z+\frac{1}{p+1}\bigg)\\
 &\leq C(1+\xi)e^{-\min\{p+1,4\}\xi}=o(e^{-2\xi}).
 \end{aligned}
\end{equation}

By \eqref{profile-bounds}, $\int_{-\infty}^0 U_\xi^{p+1}\dd x=O_{C^1_\xi}(e^{-(p+1)\xi})$.
Substituting $V_\xi=U_\xi+\Pi_\xi$ in \eqref{single-identity} and using \eqref{single-remainder}, we obtain
\begin{align*}
 I_0(V_\xi)
 &=\frac{s}{N}\int_0^\infty U_\xi^{p+1}\dd x
   -\frac{1}{2}\int_0^\infty U_\xi^p\Pi_\xi\dd x
   -\frac{1}{p+1}\int_0^\infty\Theta_\xi\dd x\\
 &=a_1-\frac{1}{2}\int_0^\infty U_\xi^p\Pi_\xi\dd x
   +O_{C^1_\xi}\bigl((1+\xi)e^{-\min\{p+1,4\}\xi}\bigr).
\end{align*}

At fixed $x>0$,
$$
 \partial_\xi(U_\xi^p\Pi_\xi)
 =-pU_\xi^q U_\xi'\Pi_\xi+U_\xi^p\partial_\xi\Pi_\xi.
$$
By \eqref{profile-bounds}, $Ce^{-\xi-x}U_\xi^p$ bounds the integrand and its derivative, justifying differentiation under the integral.
After rescaling by $e^{2\xi}$ and setting $z=x-\xi$, the common bound is $Ce^{-z}U(z)^p\in L^1(\R)$.
Extending by zero for $z\leq-\xi$, we obtain by \eqref{Pi-local} and dominated convergence
$$
 \begin{aligned}
 &e^{2\xi}\int_0^\infty
 \bigl(U_\xi^p\Pi_\xi,\partial_\xi(U_\xi^p\Pi_\xi)\bigr)\dd x\\
 &\quad\rightarrow\alpha_{N,s}h(0)
 \int_\R e^{-z}\bigl(-U^p,(U^p)'+U^p\bigr)\dd z
 =h(0)a_3(-1,2).
 \end{aligned}
$$
Since $e^{-z}U^p\to0$ at both ends, integration by parts and evenness give
$$
 \int_\R e^{-z}(U^p)'\dd z=\int_\R e^{-z}U^p\dd z
 =\int_\R e^zU^p\dd z=\frac{a_3}{\alpha_{N,s}}.
$$
This proves \eqref{single-expansion} since $2a_4=h(0)a_3$ by \eqref{constants}.
Finally, by \eqref{energy:common-centers} and \eqref{center-derivatives},
$$
 e^{-2\xi_i}=e^{-2\xi_1}\eps^{2(i-1)}\prod_{j=2}^i\Lambda_j^2
 =O_{C^1(\Q)}\bigl(e^{-2\varsigma_\eps}\eps^{2(i-1)}\bigr)
 \quad\forall\,1\leq i\leq k.
$$
Summing \eqref{single-expansion} yields \eqref{single-sum}.
\end{proof}

\begin{lemma}[Boundary remainder in the critical dimension]
\label{lem:critical-boundary-rate}
If $N=4s$, then
\begin{equation}\label{critical:boundary-rate}
 I_0(V_\xi)=a_1+a_4e^{-2\xi}
                +O_{C^1_\xi}((1+\xi)e^{-4\xi}).
\end{equation}
\end{lemma}

\begin{proof}
Here $b=s<1$ and $p=3$.
By Lemma~\ref{lem:boundary-profile}, $0\leq h(r)-h(0)\leq Cr^2$ on $[0,1]$.
With $r=e^{-x/b}$, we differentiate at fixed $x$.
The leading terms in \eqref{pi-expansion} cancel in the derivative, and we obtain, uniformly for $x>0$,
\begin{align*}
 e^{\xi+x}\Pi_\xi(x)&=e^\xi\pi_\mu(r)=-\alpha_{N,s}h(0)+O(e^{-2x/b}+e^{-2\xi/b}),\\
 \partial_\xi\bigl(e^{\xi+x}\Pi_\xi(x)\bigr)
 &=e^\xi(\pi_\mu+\partial_\xi\pi_\mu)(r)=O(e^{-2\xi/b}).
\end{align*}
Since $|\partial_\xi(U_\xi^3)|\leq3U_\xi^3$ by \eqref{profile-bounds}, the two error terms in $\int_0^\infty U_\xi^3\Pi_\xi\dd x$ and their $\xi$-derivatives are controlled by
\begin{align*}
 e^{-\xi}\int_0^\infty U_\xi^3 e^{-(1+\frac{2}{b})x}\dd x
 &\leq Ce^{-4\xi}\int_0^\infty e^{-2(\frac{1}{b}-1)x}\dd x
 \leq Ce^{-4\xi},\\
 e^{-(1+\frac{2}{b})\xi}\int_0^\infty e^{-x}U_\xi^3\dd x
 &\leq e^{-(2+\frac{2}{b})\xi}\int_\R e^{-z}U^3\dd z
 =o(e^{-4\xi}).
\end{align*}
The first bound uses $U_\xi(x)\leq Ce^{x-\xi}$ and $b<1$.
Since $U(z)\leq Ce^z$ for $z\leq0$,
$$
 \int_{-\infty}^{-\xi}e^{-z}U^3\dd z\leq Ce^{-2\xi},\quad
 \frac{\dd}{\dd\xi}\int_{-\xi}^\infty e^{-z}U^3\dd z
 =e^\xi U(-\xi)^3\leq Ce^{-2\xi}.
$$
Setting $z=x-\xi$ and using \eqref{constants}, we obtain
\begin{align*}
 \int_0^\infty U_\xi^3\Pi_\xi\dd x
 &=-\alpha_{N,s}h(0)e^{-2\xi}\int_{-\xi}^\infty e^{-z}U^3\dd z
   +O_{C^1_\xi}(e^{-4\xi})\\
 &=-h(0)a_3e^{-2\xi}+O_{C^1_\xi}(e^{-4\xi}).
\end{align*}
Substitution in \eqref{single-identity}, together with \eqref{single-remainder}, gives \eqref{critical:boundary-rate}.

In \textup{(Ct)}, \eqref{single-expansion} alone gives an $o_{C^1(\Q)}(\eps\ell_\eps)$ error at $\xi_1$.
By \eqref{critical:boundary-rate} this improves to $O_{C^1(\Q)}(\eps^2\ell_\eps^3)=o_{C^1(\Q)}(\eps)$.
\end{proof}

\begin{lemma}\label{lem:interaction}
The interaction energy satisfies
\begin{equation}\label{interaction-energy}
 I_0(V)-\sum_{i=1}^k I_0(V_i)
 =-\eps a_3\sum_{i=2}^k\Lambda_i+o_{C^1(\Q)}(\eps).
\end{equation}
For $k=1$ the remainder vanishes identically.
\end{lemma}
\begin{proof}
Assume $k\geq2$.
We first show that
\begin{equation}\label{nonlinear-cross}
 \begin{aligned}
 &\int_0^\infty\bigg(V^{p+1}-\sum_{j=1}^k
 \bigl[V_j^{p+1}+(p+1)V_j^p(V-V_j)\bigr]\bigg)\dd x\\
 &\qquad=O_{C^1(\Q)}\big((1+\ell_\eps)\eps^{\min\{2,\frac{p+1}{2}\}}\big)
 =o_{C^1(\Q)}(\eps).
 \end{aligned}
\end{equation}
As in \cite[proof of Lemma~1, (2.14)--(2.15)]{DDM2003}, we partition $(0,\infty)$, up to endpoints, at the midpoints of consecutive centers.
Let $D_i$ denote the interval containing $\xi_i$ for $1\leq i\leq k$.
By the definition of $\Theta$ in the proof of Lemma~\ref{lem:single}, the integrand in \eqref{nonlinear-cross} equals
$$
 \Theta(V_i,V-V_i)
 -\sum_{\substack{1\leq j\leq k\\j\ne i}}
 \bigl[V_j^{p+1}+(p+1)V_j^p(V-V_j)\bigr].
$$
By \eqref{profile-bounds} and \eqref{center-derivatives}, $|\nabla_{\!\boldsymbol\Lambda}V_j|\leq CV_j$ for all $j$.
For fixed $\eps$, the centers in \eqref{energy:common-centers} are bounded on $\Q$, so $V_j(x)\leq C(\eps)e^{-x}$.
Thus $C(\eps)e^{-(p+1)x}$ bounds the integrand in \eqref{nonlinear-cross} and its $\boldsymbol\Lambda$-gradient uniformly on $\Q$.
We differentiate under the integral over $(0,\infty)$ at fixed $x$ before restricting to $D_i$.
Apply the bound for $\Theta$ from the proof of Lemma~\ref{lem:single} with $X=V_i$ and $Y=V-V_i\geq0$.
On $D_i$, $V_j\leq U_j\leq U_i$ and $X+Y=V\leq kU_i$.
Thus the integrand and its $\boldsymbol\Lambda$-gradient are bounded in absolute value by
$$
 C\Bigg(U_i^q(V-V_i)^2+U_i\sum_{\substack{1\leq j\leq k\\j\ne i}}U_j^p\Bigg)
 \leq C\sum_{\substack{1\leq j\leq k\\j\ne i}}
 \bigl(U_i^qU_j^2+U_j^pU_i\bigr).
$$
For $j\ne i$, set $y=\operatorname{sgn}(\xi_j-\xi_i)(x-\xi_i)$.
On $D_i$, $y\leq\frac{d_{ij}}{2}$ and $|x-\xi_j|=d_{ij}-y$.
As in \eqref{single-remainder},
\begin{align*}
 \int_{D_i}U_i^qU_j^2\dd x
 &\leq Ce^{-2d_{ij}}\int_{-\infty}^{\frac{d_{ij}}{2}}e^{2y-q|y|}\dd y
 \leq C(1+d_{ij})e^{-\min\{2,\frac{p+1}{2}\}d_{ij}},\\
 \int_{D_i}U_j^pU_i\dd x
 &\leq Ce^{-d_{ij}}\int_{-\infty}^{\frac{d_{ij}}{2}}e^{-q(d_{ij}-y)}\dd y
 \leq Ce^{-\frac{p+1}{2}d_{ij}}.
\end{align*}
Since $d_{ij}=|j-i|\ell_\eps+O(1)$ and $p>1$, summing over $D_i$ gives \eqref{nonlinear-cross}.

For the projection errors, \eqref{profile-bounds} gives
\begin{align}
 \int_0^\infty U_i^p|\Pi_j|\dd x
 &\leq Ce^{-\xi_j}\int_0^\infty U_i^p e^{-x}\dd x
 \leq Ce^{-(\xi_i+\xi_j)},\label{projection-cross-1}\\
 \int_0^\infty U_i^q|\Pi_i|U_j\dd x
 &\leq Ce^{-(\xi_i+\xi_j)}\int_0^\infty U_i^q\dd x
 \leq Ce^{-(\xi_i+\xi_j)}.\label{projection-cross-2}
\end{align}
For $r=\frac{\Pi_i}{U_i}\in[-1,0]$ we have $|\partial_{\xi_i}r|\leq2|r|$.
Hence
$$
 V_i^p-U_i^p=U_i^p\bigl[(1+r)^p-1\bigr],\quad
 |V_i^p-U_i^p|+|\partial_{\xi_i}(V_i^p-U_i^p)|\leq CU_i^q|\Pi_i|.
$$
For $i\ne j$, the ordering of the centers gives $e^{-(\xi_i+\xi_j)}\leq e^{-(\xi_1+\xi_2)}=O(\eps e^{-2\varsigma_\eps})$.
To extend the integral to $\R$, we use $U_m(x)\leq Ce^{x-\xi_m}$ for $m=i,j$ and $x\leq0$.
By \eqref{profile-bounds} and \eqref{center-derivatives},
$$
 \int_{-\infty}^0 U_i^pU_j\dd x
 =O_{C^1(\Q)}(e^{-p\xi_i-\xi_j})
 =O_{C^1(\Q)}(\eps e^{-2\varsigma_\eps}).
$$
Combining this estimate with \eqref{profile-bounds} and \eqref{projection-cross-1}--\eqref{projection-cross-2}, we obtain
\begin{align*}
 \int_0^\infty V_i^pV_j\dd x
 &=\int_0^\infty U_i^pV_j\dd x+O_{C^1(\Q)}(\eps e^{-2\varsigma_\eps})\\
 &=\int_\R U_i^pU_j\dd x+O_{C^1(\Q)}(\eps e^{-2\varsigma_\eps}).
\end{align*}
By translation and the evenness of $U$,
$$
 \int_\R U_i^pU_j\dd x=\int_\R U_j^pU_i\dd x
 =\int_\R U(z)^pU(z-d_{ij})\dd z.
$$
Each unordered pair occurs once in the quadratic sum and twice in the nonlinear sum.
Thus \eqref{weak-projection}, \eqref{interaction-symmetry}, and \eqref{nonlinear-cross} yield
\begin{align*}
 I_0(V)-\sum_{i=1}^k I_0(V_i)
 &=\sum_{1\leq i<j\leq k}\int_0^\infty U_i^pV_j\dd x
 -\sum_{\substack{1\leq i,j\leq k\\i\ne j}}\int_0^\infty V_i^pV_j\dd x
 +o_{C^1(\Q)}(\eps)\\
 &=-\sum_{1\leq i<j\leq k}\int_\R U_i^pU_j\dd x+o_{C^1(\Q)}(\eps).
\end{align*}

The asymptotics $U(z)\sim U'(z)\sim\alpha_{N,s}e^z$ as $z\to-\infty$ give, for each fixed $z\in\R$ as $d\to\infty$,
$$
 e^dU(z-d)\rightarrow\alpha_{N,s}e^z
 \quad\text{and}\quad
 \partial_d\big(e^dU(z-d)\big)=e^d(U-U')(z-d)\rightarrow0.
$$
By \eqref{profile-bounds},
$$
 e^dU(z)^p\big(U(z-d)+|U'(z-d)|\big)
 \leq 2\alpha_{N,s}e^zU(z)^p\in L^1(\R).
$$
Since $d_{ij}\to\infty$ uniformly on $\Q$ and $\nabla_{\!\boldsymbol\Lambda}d_{ij}$ is bounded by \eqref{center-derivatives}, dominated convergence and \eqref{constants} give
$$
 e^{d_{ij}}\int_\R U_i^pU_j\dd x
 =\alpha_{N,s}\int_\R e^zU(z)^p\dd z+o_{C^1(\Q)}(1)
 =a_3+o_{C^1(\Q)}(1).
$$
By \eqref{orders}, $e^{-d_{ij}}=\eps\Lambda_j$ for $j=i+1$ and $e^{-d_{ij}}=O_{C^1(\Q)}(\eps^2)$ for $j\geq i+2$.
Thus only adjacent pairs contribute at order $\eps$, giving \eqref{interaction-energy}.
\end{proof}

\begin{lemma}\label{lem:moments}
For $m=0,1$,
\begin{equation}\label{moments}
 \begin{aligned}
 \int_0^\infty x^mV^{p+1}\dd x
 &=(p+1)a_2\sum_{i=1}^k\xi_i^m+O_{C^1(\Q)}\bigl((\eps+e^{-2\varsigma_\eps})(1+\ell_\eps)^m\bigr),\\
 \int_0^\infty V^{p+1}\log V\dd x
 &=k\int_\R U^{p+1}\log U\dd z+O_{C^1(\Q)}(\eps+e^{-2\varsigma_\eps}).
 \end{aligned}
\end{equation}
\end{lemma}
\begin{proof}
See \cite[proof of Lemma~1, (2.12)--(2.13)]{DDM2003} for the local moments.
For $F(t)=t^{p+1}$ or $F(t)=t^{p+1}\log t$, set $F(0)=0$.
Since $q>0$,
$$
 |F(t)|+t|F'(t)|+t^2|F''(t)|\leq Ct^{2+q/2}
 \quad\text{for }0<t\leq k\|U\|_\infty.
$$
Differentiate at fixed $x\in\R$, then choose $i$ maximizing $U_i(x)$.
For $j\ne i$, \eqref{orders} gives $e^{-d_{ij}}\leq C\eps$ and $U_j(x)\leq Ce^{-d_{ij}+|x-\xi_i|}$.
By \eqref{profile-bounds} and \eqref{center-derivatives},
$$
 |V-U_i|+|\nabla_{\!\boldsymbol\Lambda}(V-U_i)|
 \leq C\biggl(|\Pi_i|+\sum_{1\leq j\leq k,\,j\ne i}U_j\biggr)
 \leq C(\eps+e^{-2\varsigma_\eps})e^{|x-\xi_i|}.
$$
Since $0\leq V\leq kU_i$, the mean value theorem and the chain rule give
\begin{gather*}
 |F'(V)-F'(U_i)|\leq CU_i^{q/2}|V-U_i|,\\
 \nabla_{\!\boldsymbol\Lambda}\bigl(F(V)-F(U_i)\bigr)
 =F'(V)\nabla_{\!\boldsymbol\Lambda}(V-U_i)
 +\bigl(F'(V)-F'(U_i)\bigr)\nabla_{\!\boldsymbol\Lambda}U_i.
\end{gather*}
Using $|F(U_j)|+|\nabla_{\!\boldsymbol\Lambda}F(U_j)|\leq CU_i^{1+q/2}U_j$ for $j\ne i$, we obtain
$$
 \bigg|F(V)-\sum_{j=1}^kF(U_j) \bigg|
 + \bigg|\nabla_{\!\boldsymbol\Lambda}
  \bigg(F(V)-\sum_{j=1}^k F(U_j) \bigg) \bigg|
 \leq C(\eps+e^{-2\varsigma_\eps})\sum_{j=1}^k e^{-\frac q2|x-\xi_j|}.
$$
As $V=0$ on $(-\infty,0]$ and $\xi_k=O(\ell_\eps)$, for $m=0,1$,
$$
 \int_0^\infty x^m F(V)\dd x
 =\sum_{i=1}^k\int_\R (z+\xi_i)^m F(U)\dd z
 +O_{C^1(\Q)}\bigl((\eps+e^{-2\varsigma_\eps})(1+\ell_\eps)^m\bigr).
$$
Taking $m=0$ for the logarithmic moment, we obtain \eqref{moments} by \eqref{constants} and parity.
\end{proof}

\begin{lemma}\label{lem:exponent}
With $b_{\rm exp}$ as in \eqref{energy:constant}, we have
\begin{equation}\label{exponent-expansion}
 I_\eps(V)-I_0(V)
 =\eps \bigg(kb_{\rm exp}-a_2\sum_{i=1}^k\xi_i \bigg)+o_{C^1(\Q)}(\eps).
\end{equation}
\end{lemma}
\begin{proof}
As in \cite[(2.12)--(2.13)]{DDM2003}, we vary the exponent with $V$ fixed.
Set $w=x+\log V$ for $x>0$.
Then
$$
 I_\eps(V)-I_0(V)=\int_0^\infty V^{p+1}
 \left(\frac{1}{p+1}-\frac{e^{\eps w}}{p+1+\eps}\right)\dd x.
$$
By \eqref{profile-bounds} and \eqref{center-derivatives}, for $x>0$,
$$
 e^w\leq Ce^{\xi_k},\quad Vw_-^2\leq V(\log V)_-^2\leq C,
 \quad\text{and}\quad |\nabla_{\!\boldsymbol\Lambda}w|\leq C.
$$
Since $\xi_k=O(\ell_\eps)$, we have $e^{\eps w}\leq C$.
Thus Taylor's formula and $\int_0^\infty V^p\dd x\leq k^p\int_\R U^p\dd z$ give
$$
 |e^{\eps w}-1-\eps w|\leq C\eps^2w^2
 \quad\text{and}\quad
 \int_0^\infty V^{p+1}(1+w^2)\dd x\leq C(1+\ell_\eps^2).
$$
The parameter derivatives satisfy
$$
 \nabla_{\!\boldsymbol\Lambda}\left[
 V^{p+1}\left(\frac{1}{p+1}-\frac{e^{\eps w}}{p+1+\eps}\right)\right]
 =V^{p+1}(1-e^{\eps w})\nabla_{\!\boldsymbol\Lambda}w.
$$
Subtracting the term linear in $\eps$ leaves a remainder $O(\eps^2 V^{p+1}(1+w^2))$ with gradient $V^{p+1}(1-e^{\eps w}+\eps w)\nabla_{\!\boldsymbol\Lambda}w =O(\eps^2 V^{p+1}w^2)$.
Integration gives
\begin{equation}\label{exponent-Taylor}
 I_\eps(V)-I_0(V)=\frac{\eps}{p+1}\int_0^\infty V^{p+1}
 \left(\frac{1}{p+1}-w\right)\dd x+O_{C^1(\Q)}(\eps^2\ell_\eps^2).
\end{equation}
Substituting \eqref{moments} into \eqref{exponent-Taylor} gives \eqref{exponent-expansion} by \eqref{constants} and \eqref{energy:constant}.
Since $e^{-2\varsigma_\eps}\leq\eps\ell_\eps^2$, the total remainder is
\[
 O_{C^1(\Q)}\bigl(\eps^2\ell_\eps^2+\eps(\eps+e^{-2\varsigma_\eps})(1+\ell_\eps)\bigr)
 =O_{C^1(\Q)}(\eps^2\ell_\eps^3)=o_{C^1(\Q)}(\eps).
\qedhere
\]
\end{proof}

\subsection{The mass term}

For $r=|y|>0$, \eqref{bubbles} gives
$$
 r^{N-1}w_\mu(y)^2
 =\alpha_{N,s}^2\mu^{2b}r^{4s-N-1}
 \left(1+\frac{\mu^2}{r^2}\right)^{-2b}.
$$
The leading term comes from the scale $r\simeq\mu$ for $N>4s$ and from the Green function $G_0(\cdot,0)\in L^2(B_1)$ for $2s<N<4s$.
At $N=4s$ the annulus $\mu\ll r\ll1$ yields a logarithm.
In (Ct) the finite part $c_0$ in \eqref{critical:mass-constant-intro} enters the energy at order $\eps$.

For $\xi>0$ and $1\leq i,j\leq k$, set
$$
 \mathfrak m(\xi)=\int_0^\infty e^{-qx}V_\xi^2\dd x,\qquad
 \mathfrak m_{ij}=\int_0^\infty e^{-qx}V_iV_j\dd x.
$$
By \eqref{profile-bounds} and \eqref{center-derivatives}, $|\nabla_{\!\boldsymbol\Lambda}(V_iV_j)|\leq CV_iV_j$.
Thus, for $i\ne j$, Cauchy--Schwarz gives
\begin{equation}\label{cross-mass}
 |\mathfrak m_{ij}|+|\nabla_{\!\boldsymbol\Lambda}\mathfrak m_{ij}|
 \leq C\mathfrak m_{ij}
 \leq C\sqrt{\mathfrak m(\xi_i)\mathfrak m(\xi_j)}.
\end{equation}

Suppose $N>4s$, so $0<q<2$.
Since $V_\xi=0$ on $(-\infty,0]$, a translation in \eqref{high-mass-constant} gives
$$
 2a_5e^{-q\xi}-\mathfrak m(\xi)
 =\int_\R e^{-qx}(U_\xi^2-V_\xi^2)\dd x.
$$
Using $U_\xi^2-V_\xi^2=-\Pi_\xi(U_\xi+V_\xi)$ and \eqref{profile-bounds}, we obtain for $j=0,1$
$$
 e^{-qx}\bigl|\partial_\xi^j(U_\xi^2-V_\xi^2)\bigr|
 \leq Ce^{-qx}U_\xi|\Pi_\xi|
 \leq Ce^{-2\xi}e^{(1-q)x-|x|}.
$$
The weight $e^{(1-q)x-|x|}$ belongs to $L^1(\R)$.
Hence
\begin{equation}\label{high-single-mass-rate}
 \mathfrak m(\xi)=2a_5e^{-q\xi}+O_{C^1_\xi}(e^{-2\xi}).
\end{equation}

\begin{proposition}\label{prop:other-dimensions}
Suppose $2s<N<4s$ and let $G_*$ and $d_{N,s}>0$ be as in \eqref{low-mass-constant}.
As $\xi\to\infty$,
\begin{align}
 e^\xi(V_\xi(x),\partial_\xi V_\xi(x))
 &\rightarrow\alpha_{N,s}G_*(x)(1,-1)\quad\text{for each fixed }x>0,\notag\\
 \mathfrak m(\xi)&=2d_{N,s}e^{-2\xi}+o_{C^1_\xi}(e^{-2\xi}).
 \label{lower-dimensional-mass}
\end{align}
\end{proposition}
\begin{proof}
For fixed $x>0$, the formula for $U$ and \eqref{bubble-derivative}--\eqref{pi-expansion} give
\begin{align*}
 e^\xi(U_\xi,\partial_\xi U_\xi)
 &\rightarrow \alpha_{N,s}e^x(1,-1),\\
 e^\xi(\Pi_\xi,\partial_\xi\Pi_\xi)
 &\rightarrow -\alpha_{N,s}e^{-x}h(e^{-x/b})(1,-1).
\end{align*}
Adding these limits proves the first assertion.
Since $q>2$, \eqref{profile-bounds} yields
$$
 e^{2\xi-qx}\bigl(V_\xi^2+2V_\xi|\partial_\xi V_\xi|\bigr)
 \leq Ce^{-(q-2)x}\in L^1(0,\infty).
$$
Differentiation under the integral sign and dominated convergence give
\[
\begin{aligned}[b]
 e^{2\xi}\bigl(\mathfrak m(\xi),\mathfrak m'(\xi)\bigr)
 &=\int_0^\infty e^{2\xi-qx}
 \bigl(V_\xi^2,2V_\xi\partial_\xi V_\xi\bigr)\dd x\\
 &\rightarrow \alpha_{N,s}^2(1,-2)
 \int_0^\infty e^{-qx}G_*(x)^2\dd x=2d_{N,s}(1,-2).
\end{aligned}
\qedhere
\]
\end{proof}

\begin{lemma}[The constant term in the critical mass]
\label{lem:critical-mass-refinement}
Suppose $N=4s$.
The limit $c_0$ in \eqref{critical:mass-constant-intro} exists and is strictly negative.
As $\xi\to\infty$,
\begin{equation}\label{critical:mass-refinement}
 \mathfrak m(\xi)=e^{-2\xi}(\alpha_{N,s}^2\xi+c_0)
                       +O_{C^1_\xi}(e^{-4\xi}).
\end{equation}
In particular,
\begin{equation}\label{critical-mass}
 \mathfrak m(\xi)=\alpha_{N,s}^2\xi e^{-2\xi}+O_{C^1_\xi}(e^{-2\xi}).
\end{equation}
With $r=e^{-\frac{x}{s}}$,
\begin{equation}\label{critical:mass-constant}
 \begin{split}
 c_0={}&\int_{-\infty}^0\bigl(e^{-2z}U(z)^2-\alpha_{N,s}^2\bigr)\dd z
       +\int_0^\infty e^{-2z}U(z)^2\dd z\\
 &-\alpha_{N,s}^2\int_0^\infty e^{-2x}h(r)\bigl(2-e^{-2x}h(r)\bigr)\dd x.
 \end{split}
\end{equation}
\end{lemma}
\begin{proof}
Here $b=s$, $q=2$, and $\mu=e^{-\frac{\xi}{s}}$.
By \eqref{integral-transform},
$$
 \frac{s}{\omega_{N-1}\mu^{2s}}\int_{B_1}(Pw_\mu)^2\dd y
 -s\alpha_{N,s}^2\log\frac{1}{\mu}
 =e^{2\xi}\mathfrak m(\xi)-\alpha_{N,s}^2\xi.
$$

For $z\in\R$, the normalized profile satisfies
$$
 F(z):=\frac{e^{-z}U(z)}{\alpha_{N,s}}
 =\bigl(1+e^{\frac{2z}{s}}\bigr)^{-s}
 \enspace\text{and}\enspace
 |1-F(z)|+|F'(z)|\leq C\min\{1,e^{\frac{2z}{s}}\}.
$$
With $z=x-\xi$ we obtain
$$
 \frac{1}{\alpha_{N,s}^2}\int_0^\infty e^{2(\xi-x)}U_\xi^2\dd x-\xi
 =\int_{-\xi}^0(F^2-1)\dd z+\int_0^\infty F^2\dd z.
$$
The tail over $(-\infty,-\xi)$ is $O(e^{-\frac{2\xi}{s}})$, as is its derivative,
$$
 \frac{\mathrm d}{\mathrm d\xi}\int_{-\infty}^{-\xi}(F^2-1)\dd z
 =1-F(-\xi)^2=O\bigl(e^{-\frac{2\xi}{s}}\bigr).
$$

For $x>0$, \eqref{pi-expansion} gives
$$
 \frac{e^{\xi-x}V_\xi}{\alpha_{N,s}}
 =F(x-\xi)-e^{-2x}h(r)+O_{C^1_\xi}\bigl(e^{-2x-\frac{2\xi}{s}}\bigr).
$$
On squaring, we write the cross term as
$$
 -2e^{-2x}h(r)F(x-\xi)
 =-2e^{-2x}h(r)+2e^{-2x}h(r)\bigl(1-F(x-\xi)\bigr).
$$
At fixed $x$, the $\xi$-derivative of the last term is $2e^{-2x}h(r)F'(x-\xi)$.
Since $F,F'$ and $h$ are bounded, all terms involving the preceding remainder are $O_{C^1_\xi}(e^{-2x-\frac{2\xi}{s}})$.
The bounds on $1-F$ and $F'$ and the inequality $e^{-\frac{2\xi}{s}}\leq\min\{1,e^{\frac{2(x-\xi)}{s}}\}$ now give
\begin{align*}
 \frac{e^{2(\xi-x)}}{\alpha_{N,s}^2}(V_\xi^2-U_\xi^2)
 &=-e^{-2x}h(r)\bigl(2-e^{-2x}h(r)\bigr)\\
 &\quad+O_{C^1_\xi}\bigl(e^{-2x}\min\{1,e^{\frac{2(x-\xi)}{s}}\}\bigr).
\end{align*}
Since $s<1$,
$$
 \int_0^\infty e^{-2x}\min\{1,e^{\frac{2(x-\xi)}{s}}\}\dd x
 \leq e^{-2\xi}\left(\int_{-\infty}^0 e^{(\frac{2}{s}-2)z}\dd z
                   +\int_0^\infty e^{-2z}\dd z\right)=\frac{e^{-2\xi}}{2(1-s)}.
$$
Combining these estimates, we obtain $e^{2\xi}\mathfrak m(\xi)-\alpha_{N,s}^2\xi=c_0+O_{C^1_\xi}(e^{-2\xi})$, with $c_0$ given by \eqref{critical:mass-constant}.
This proves \eqref{critical:mass-refinement} and \eqref{critical-mass}.

By \eqref{boundary:h-beta} and symmetry, $h(0)^{-1}=s\,\mathrm B(s,s)=2s\,\mathrm B(s,s+1)<2s\,\mathrm B(s,1)=2$.
By \eqref{profile-bounds}, $0<F(z)\leq\min\{1,e^{-2z}\}$.
Since $h(0)\leq h(r)\leq1$, \eqref{critical:mass-constant} gives
\[
 \frac{c_0}{\alpha_{N,s}^2}
 \leq\frac{1}{4}-h(0)\int_0^\infty(2e^{-2x}-e^{-4x})\dd x
 =\frac{1}{4}-\frac{3}{4}h(0)<-\frac{1}{8}.
\qedhere
\]
\end{proof}

The full exterior profile affects the threshold.
Indeed, $h(0)<h(r)\leq1$ for $0<r<1$ by \eqref{boundary:h-beta}, and $u\mapsto -2e^{-2x}u+e^{-4x}u^2$ is strictly decreasing on $[0,1]$ for $x>0$.
Replacing $h$ by $h(0)$ in \eqref{critical:mass-constant} would overestimate $c_0$ and underestimate $\nu_k^*$ in \eqref{critical:tuned-constants}.

\subsection{Energy expansion and critical points}

\begin{proof}[Proof of Theorem~\ref{thm:projected-energy}]
By \eqref{energy:common-centers}, with $t=\Lambda_1^{-1}$,
$$
 \xi_1=\varsigma_\eps-\log t\quad\text{and}\quad
 e^{-\xi_i}=e^{-\xi_1}\eps^{i-1}\prod_{j=2}^i\Lambda_j
 \quad\forall\,1\leq i\leq k.
$$
In all six cases, $\frac{\ell_\eps}{2}-\log\ell_\eps\leq\varsigma_\eps\leq C\ell_\eps$.
By \eqref{center-derivatives}, all estimates hold in $C^1(\Q)$.

\emph{Mass-free energy.}
In all six cases,
$$
 \sum_{i=1}^k I_0(V_i)=ka_1+a_4e^{-2\xi_1}+o_{C^1(\Q)}(\eps).
$$
Except in (Ct), this follows from \eqref{single-sum} since $e^{-2\varsigma_\eps}=O(\eps)$.
In (Ct), $e^{-2\xi_1}=\eps\ell_\eps t^2$ and $\xi_1=O(\ell_\eps)$, so
$$
 (1+\xi_1)e^{-4\xi_1}=O(\eps^2\ell_\eps^3)
 \quad\text{and}\quad
 \sum_{i=2}^k e^{-2\xi_i}=O(\eps^3\ell_\eps).
$$
Both terms are $o(\eps)$, so the claim follows from \eqref{critical:boundary-rate} for the first bubble and \eqref{single-expansion} for the others.
By \eqref{energy:common-centers}, each gap $\xi_i-\xi_{i-1}$ contributes to $k-i+1$ centers for $2\leq i\leq k$.
Hence
$$
 \begin{aligned}
 \sum_{i=1}^k\xi_i
 &=k\xi_1+\sum_{i=2}^k(k-i+1)(\xi_i-\xi_{i-1})\\
 &=k\left(\varsigma_\eps+\frac{k-1}{2}\ell_\eps\right)
   -k\log t-\sum_{i=2}^k(k-i+1)\log\Lambda_i.
 \end{aligned}
$$
We substitute this sum into \eqref{exponent-expansion} and add \eqref{interaction-energy} and the single-bubble energies.
Collecting the terms independent of $\boldsymbol\Lambda$ as in \eqref{energy:constant} gives
\begin{equation}\label{mass-free-expansion}
 \begin{split}
 I_\eps(V)={}&C_\eps+a_4e^{-2\xi_1}+\eps ka_2\log t\\
 &+\eps\sum_{i=2}^k\bigl((k-i+1)a_2\log\Lambda_i-a_3\Lambda_i\bigr)
       +o_{C^1(\Q)}(\eps).
 \end{split}
\end{equation}

\emph{The mass term.}
Use \eqref{high-single-mass-rate}, \eqref{lower-dimensional-mass} and \eqref{critical-mass} for $\mathfrak m_{ii}=\mathfrak m(\xi_i)$ and the geometric mean bound \eqref{cross-mass} for $i\ne j$.
Since $e^{-\xi_i}\leq Ce^{-\varsigma_\eps}\eps^{i-1}$ and $\xi_k=O(\ell_\eps)$, for $N=4s$ we obtain $\|\mathfrak m_{ij}\|_{C^1(\Q)}\leq C\ell_\eps e^{-2\varsigma_\eps}\eps^{i+j-2}$ for all $i,j$.
Substituting the masses and shifts from Theorem~\ref{thm:projected-energy} gives
$$
 \lambda\|\mathfrak m_{ij}\|_{C^1(\Q)}
 \leq C\begin{cases}
 \eps^{1+\frac{q}{2}(i+j-2)}&\text{in (Hv) and (Hf)},\\
 \eps^{i+j-1}&\text{in (Cv), (Cf), and (L)},\\
 \ell_\eps\eps^{i+j-1}&\text{in (Ct)}
 \end{cases}
 \quad\forall\,1\leq i,j\leq k.
$$
Since $i+j\geq3$ unless $i=j=1$,
$$
 \frac{\lambda}{2}\int_0^\infty e^{-qx}V^2\dd x
 =\frac{\lambda}{2}\sum_{i,j=1}^k\mathfrak m_{ij}
 =\frac{\lambda}{2}\mathfrak m(\xi_1)+o_{C^1(\Q)}(\eps).
$$
In view of \eqref{mass-free-expansion}, it remains to show that
$$
 a_4e^{-2\xi_1}-\frac{\lambda}{2}\mathfrak m(\xi_1)
 =\eps\bigl(f(t)-ka_2\log t\bigr)+o_{C^1(\Q)}(\eps).
$$

For $N>4s$ we have $0<q<2$ and
$$
 \bigl(e^{-2\xi_1},\lambda e^{-q\xi_1}\bigr)
 =\begin{cases}
 (\eps t^2,\eta\eps t^q)&\text{in (Hv)},\\
 (\eps^{\frac{2}{q}}t^2,\lambda\eps t^q)&\text{in (Hf)}.
 \end{cases}
$$
By \eqref{high-single-mass-rate}, $\frac{\lambda}{2}\mathfrak m(\xi_1)=\lambda a_5e^{-q\xi_1}+O_{C^1(\Q)}(\lambda e^{-2\varsigma_\eps})$.
Here $\lambda e^{-2\varsigma_\eps}$ equals $\eta\eps^{2-\frac{q}{2}}$ in (Hv) and $\lambda\eps^{\frac{2}{q}}$ in (Hf).
Since both exponents exceed one, the stated expansions follow, with the boundary term contributing at order $\eps$ only in (Hv).

We have $2\varsigma_\eps=\ell_\eps$ in (Cv) and $2\varsigma_\eps=\ell_\eps+\log\ell_\eps$ in (Cf).
Since $\xi_1=\varsigma_\eps-\log t$ and $\log t=O_{C^1(\Q)}(1)$, \eqref{critical-mass} and $\eta_0\alpha_{N,s}^2=4a_4$ give
\begin{align*}
 a_4e^{-2\xi_1}-\frac{\lambda}{2}\mathfrak m(\xi_1)
 &=e^{-2\varsigma_\eps}t^2\bigg(a_4-\frac{\lambda\alpha_{N,s}^2}{2}\varsigma_\eps+O_{C^1(\Q)}(\lambda)\bigg)\\
 &=\eps t^2
 \begin{cases}
 a_4\left(1-\frac{\eta}{\eta_0}\right)+O\left(\frac{1}{\ell_\eps}\right)&\text{in (Cv)},\\
 -\frac{\lambda\alpha_{N,s}^2}{4}+O\left(\frac{\log\ell_\eps}{\ell_\eps}\right)&\text{in (Cf)}.
 \end{cases}
\end{align*}

In (L), $e^{-2\xi_1}=\eps t^2$.
By \eqref{lower-dimensional-mass}, uniformly down to $\lambda=0$,
$$
 a_4e^{-2\xi_1}-\frac{\lambda}{2}\mathfrak m(\xi_1)
 =\eps(a_4-\lambda d_{N,s})t^2+o(\eps).
$$

\emph{The tuned mass.}
In (Ct), $e^{-2\xi_1}=\eps\ell_\eps t^2$ and $2\xi_1=\ell_\eps-\log\ell_\eps-2\log t$.
For any fixed $\nu\in\R$, the mass law in \eqref{critical:tuned-mass} gives
\begin{align*}
 2\lambda\ell_\eps\xi_1
 &=\left(\eta_0+\frac{\eta_0\log\ell_\eps+\nu}{\ell_\eps}\right)
   (\ell_\eps-\log\ell_\eps-2\log t)\\
 &=\eta_0\ell_\eps+\nu-2\eta_0\log t
   -\frac{(\eta_0\log\ell_\eps+\nu)(\log\ell_\eps+2\log t)}{\ell_\eps}.
\end{align*}
The terms of order $\log\ell_\eps$ cancel.
Since $t$ and $\log t$ are bounded in $C^1(\Q)$, the last fraction is $O_{C^1(\Q)}((\log\ell_\eps)^2/\ell_\eps)$.
Moreover,
$$
 \lambda\ell_\eps=\eta_0+O\left(\frac{\log\ell_\eps}{\ell_\eps}\right)
 \quad\text{and}\quad
 \lambda e^{-4\xi_1}=\lambda\eps^2\ell_\eps^2t^4=O_{C^1(\Q)}(\eps^2\ell_\eps).
$$
Hence \eqref{critical:mass-refinement} and \eqref{critical:tuned-constants} give
\begin{align*}
 \frac{\lambda}{2}\mathfrak m(\xi_1)
 &=\frac{\eps t^2}{2}
   \bigl(\alpha_{N,s}^2\lambda\ell_\eps\xi_1+\lambda\ell_\eps c_0\bigr)
   +O(\eps^2\ell_\eps)\\
 &=a_4\eps\ell_\eps t^2
  +a_4\eps t^2\bigg(\frac{\nu}{\eta_0}+\frac{2c_0}{\alpha_{N,s}^2}-2\log t\bigg)
  +O\left(\eps\frac{(\log\ell_\eps)^2}{\ell_\eps}\right).
\end{align*}
The leading term cancels the boundary contribution $a_4e^{-2\xi_1}$.
Thus
$$
 a_4e^{-2\xi_1}-\frac{\lambda}{2}\mathfrak m(\xi_1)
 =\eps\bigl(\mathfrak g_\nu(t)-ka_2\log t\bigr)+o_{C^1(\Q)}(\eps).
$$
This proves \eqref{energy:unified-expansion} and \eqref{energy:common-function} in all six cases.
\end{proof}

For the mass in \eqref{critical:tuned-mass}, the cancellation in \textup{(Ct)} gives $2\lambda\xi_1=\eta_0+O(\ell_\eps^{-1})$.
Since $\lambda\sim\eta_0/\ell_\eps$ and $e^{-2\xi_1}=\eps\ell_\eps t^2$, it follows that
$$
 \frac{\eta_0}{\lambda}=2\xi_1+O(1)
 \quad\text{and hence}\quad
 \lambda e^{-\eta_0/\lambda}\simeq\lambda e^{-2\xi_1}\simeq\eps.
$$
This suggests comparing \eqref{critical:tuned-mass} with the implicit mass $\eta_0/y$.
For fixed $M>0$, the parameter $y>0$ is determined uniquely by
$$
 \frac{\eta_0}{y}e^{-y}=M\eps
 \quad\Leftrightarrow\quad
 y+\log y=\ell_\eps-\log\frac{M}{\eta_0}.
$$
As $y\to\infty$, the last identity gives first $y\sim\ell_\eps$ and then $y=\ell_\eps+O(\log\ell_\eps)$.
Substituting this estimate into $\log y$, we obtain
$$
 y=\ell_\eps-\log\ell_\eps-\log\frac{M}{\eta_0}
   +O\left(\frac{\log\ell_\eps}{\ell_\eps}\right).
$$
Expanding the reciprocal yields
$$
 \frac{\eta_0}{y}
 =\frac{\eta_0}{\ell_\eps}
 +\frac{\eta_0\log\ell_\eps+\eta_0\log(M/\eta_0)}{\ell_\eps^2}
 +O\left(\frac{(\log\ell_\eps)^2}{\ell_\eps^3}\right).
$$
Thus the implicit mass $\eta_0/y$ has the form \eqref{critical:tuned-mass} with parameter
$$
 \ell_\eps^2\left(\frac{\eta_0}{y}-\frac{\eta_0}{\ell_\eps}\right)
 -\eta_0\log\ell_\eps
 =\eta_0\log\frac{M}{\eta_0}
 +O\left(\frac{(\log\ell_\eps)^2}{\ell_\eps}\right).
$$
If $M>\eta_0 e^{\nu_k^*/\eta_0}$, this parameter stays in a compact subinterval of $(\nu_k^*,\infty)$ for all sufficiently small $\eps$.
By the uniformity stated after Theorem~\ref{Mainresult}, part~\textup{(ii)} therefore gives two distinct positive radial $k$-bubble solutions also for the implicit mass.

\Needspace{15\baselineskip}
\begin{proposition}\label{prop:critical-points}
Set
\begin{equation}\label{remaining-parameters}
 \Lambda_i^*=\frac{(k-i+1)a_2}{a_3}\qquad\forall i\in\{2,\ldots,k\}.
\end{equation}
Consider the following two cases in \eqref{energy:common-function}.
\begin{enumerate}
\item[\textup{(i)}] In \textup{(Hv)}, $N>4s$ and $f=\mathfrak f_\eta$ with $\eta>0$ as in \eqref{threshold:power}.
\item[\textup{(ii)}] In \textup{(Ct)}, $N=4s$ and $f=\mathfrak g_\nu$ with $\nu\in\R$ as in \eqref{critical:tuned-constants}.
\end{enumerate}
If $\eta>\eta_k^*$ in \textup{(i)} or $\nu>\nu_k^*$ in \textup{(ii)}, then $f$ has exactly two critical points $0<t_-<t_+$, with $f(t_-)>f(t_+)$.
In this case, the only critical points of $\Psi_{\rm proj}$ in $(0,\infty)^k$ are
$$
 \boldsymbol\Lambda^{\rm M}=(t_-^{-1},\Lambda_2^*,\ldots,\Lambda_k^*),
 \qquad
 \boldsymbol\Lambda^{\rm S}=(t_+^{-1},\Lambda_2^*,\ldots,\Lambda_k^*).
$$
Both are nondegenerate, of Morse indices $k$ and $k-1$, respectively.
The first is a local maximum.
The second is a local minimum if $k=1$ and a saddle if $k\geq2$.

At the corresponding threshold, the two points coalesce into a single degenerate critical point of $\Psi_{\rm proj}$.
Below that threshold, $\Psi_{\rm proj}$ has none.
\end{proposition}
\begin{proof}
We use the separation of variables in \eqref{energy:common-function}, as in \cite[Lemma~2]{DDM2003}.
Setting $t=\Lambda_1^{-1}$ and \mbox{$F(t)=tf'(t)$}, we obtain
$$
 \partial_{\Lambda_1}\Psi_{\rm proj}=-tF(t),\qquad
 \partial_{\Lambda_i}\Psi_{\rm proj}
 =\frac{(k-i+1)a_2}{\Lambda_i}-a_3
 \quad\forall i\in\{2,\ldots,k\}.
$$
At a critical point $F(t)=0$, \eqref{remaining-parameters} holds and the Hessian is diagonal, with
$$
 \partial_{\Lambda_1}^2\Psi_{\rm proj}=t^4f''(t)=t^3F'(t),\qquad
 \partial_{\Lambda_i}^2\Psi_{\rm proj}=-\frac{a_3}{\Lambda_i^*}<0
 \quad\forall i\in\{2,\ldots,k\}.
$$

\begin{enumerate}
\item[\textup{(i)}] For $f=\mathfrak f_\eta$,
\begin{align*}
 F(t)&=ka_2+2a_4t^2-\eta a_5qt^q,\\
 F'(t)&=t^{q-1}\bigl(4a_4t^{2-q}-\eta a_5q^2\bigr).
\end{align*}
Since $0<q<2$, $F$ has a unique minimum.
By \eqref{threshold:power},
\begin{align*}
 t_*&=\left(\frac{\eta a_5q^2}{4a_4}\right)^{\frac{1}{2-q}},\\
 F(t_*)&=ka_2-\frac{2a_4(2-q)}{q}t_*^2
 =ka_2\bigg[1-\left(\frac{\eta}{\eta_k^*}\right)^{\frac{2}{2-q}}\bigg].
\end{align*}

\Needspace{11\baselineskip}
\item[\textup{(ii)}] For $f=\mathfrak g_\nu$, set $t_*=\exp\left(\frac{\nu}{2\eta_0}+\frac{c_0}{\alpha_{N,s}^2}-1\right)$.
By \eqref{critical:tuned-constants},
$$
 F(t)=ka_2+2a_4t^2\left(2\log\frac{t}{t_*}-1\right)
 \quad\text{and}\quad
 F'(t)=8a_4t\log\frac{t}{t_*}.
$$
Thus $F$ attains its unique minimum at $t_*$, with
$$
 F(t_*)=ka_2-2a_4t_*^2
 =ka_2\left[1-\exp\left(\frac{\nu-\nu_k^*}{\eta_0}\right)\right].
$$
\end{enumerate}

In both cases $F$ decreases on $(0,t_*)$ and increases on $(t_*,\infty)$.
Above threshold $F(0^+)=ka_2>0$, $F(t_*)<0$ and $F(+\infty)=+\infty$.
Thus there are exactly two zeros,
$$
 0<t_-<t_*<t_+,\qquad F'(t_-)<0<F'(t_+).
$$
This gives the stated indices.
Since $F<0$ on $(t_-,t_+)$,
$$
 f(t_-)-f(t_+)=-\int_{t_-}^{t_+}\frac{F(t)}{t}\dd t>0.
$$
At threshold $F(t_*)=F'(t_*)=0$, so the sole critical point is degenerate.
Below it $F(t)\geq F(t_*)>0$ for all $t>0$.
\end{proof}

\begin{lemma}\label{lem:power-critical}
Let $m>0$, $\varkappa\in\R$ and $f(t)=ka_2\log t-\varkappa t^m$ for $t>0$.
The function in \eqref{energy:common-function} has a critical point in $(0,\infty)^k$ if and only if $\varkappa>0$.
It is then unique and is a nondegenerate maximum, with
$$
 \Lambda_1^*=\left(\frac{m\varkappa}{ka_2}\right)^{\frac{1}{m}}
 \quad\text{and}\quad
 \Lambda_i^*\ \text{as in \eqref{remaining-parameters}}
 \quad\forall i\in\{2,\ldots,k\}.
$$
\end{lemma}
\begin{proof}
For $t>0$, set $F(t)=tf'(t)=ka_2-m\varkappa t^m$.
If $\varkappa\leq0$, then $F>0$, so there is no critical point.
Otherwise $F$ decreases strictly through zero at $t^m=ka_2/(m\varkappa)$, where $f$ attains its strict global maximum and
$$
 t^3F'(t)=-m^2\varkappa t^{m+2}=-mka_2t^2<0.
$$
The remaining terms are strictly concave with maxima at \eqref{remaining-parameters}.
Thus the Hessian is negative definite by the calculation at the start of the proof of Proposition~\ref{prop:critical-points}.
\end{proof}

For admissible masses, Theorem~\ref{thm:projected-energy} and Proposition~\ref{red:energy-transfer} give the same pairs $(m,\varkappa)$ for the projected and reduced energies,
$$
 (q,\lambda a_5)\ \text{in (Hf)},\quad
 \bigg(2,\frac{\lambda\alpha_{N,s}^2}{4}\bigg)\ \text{in (Cf)},\quad
 \bigg(2,\frac{\alpha_{N,s}^2}{4}(\eta-\eta_0)\bigg)\ \text{in (Cv)}.
$$
The common limiting function $\Psi=\Psi_{\rm proj}$ has a unique nondegenerate maximum in \textup{(Hf)} and \textup{(Cf)} for every admissible mass, and in \textup{(Cv)} if and only if $\eta>\eta_0$.

In \textup{(L)}, $m=2$.
For $0\leq\lambda<\lambda_1$, Theorem~\ref{thm:robin-energy} and Lemma~\ref{lem:robin-resolvent} give
$$
 \begin{alignedat}{2}
 \Psi_{\rm proj}\colon\quad &\varkappa=\lambda d_{N,s}-a_4>0
 &&\quad\Leftrightarrow\quad \lambda>\lambda_{\rm lin}
 =\frac{a_4}{d_{N,s}},\\
 \Psi\colon\quad &\varkappa=-\frac{a_3}{2\gamma_{N,s}}g_\lambda(0)>0
 &&\quad\Leftrightarrow\quad \lambda>\lambda_{\rm crit}.
 \end{alignedat}
$$
Thus $\Psi$ has a critical point while $\Psi_{\rm proj}$ has none precisely for
$$
 \lambda\in(\lambda_{\rm crit},\lambda_1)\cap(0,\lambda_{\rm lin}].
$$
This is all of $(\lambda_{\rm crit},\lambda_1)$ if $\lambda_{\rm lin}\geq\lambda_1$.
The absence of a critical point for $\Psi_{\rm proj}$ alone does not rule out solutions of the equation.

\section{The Lyapunov--Schmidt reduction}\label{sec:linear}

Fix $k\geq1$.
We vary $\boldsymbol\xi=(\xi_1,\ldots,\xi_k)$, with $0<\xi_1<\cdots<\xi_k$, keeping $\eps$ and $\lambda$ fixed.
Set
$$
 V=\sum_{i=1}^k V_i,\qquad
 Z_i=-\partial_{\xi_i}V\quad\forall i\in\{1,\ldots,k\}.
$$
Throughout this section, $\partial_j$ denotes differentiation with respect to $\xi_j$, $1\leq j\leq k$.
We follow the local reduction in \cite[Section~3]{DDM2003}, using the odd extension of the nonlinearity in \eqref{first-variation}.
We seek $(\phi,c)\in\mathcal X_\eps\times\R^k$ such that $v=V+\phi$ is a weak solution of
$$
 \begin{cases}
 Lv-\lambda e^{-qx}v-e^{\eps x}|v|^{q+\eps}v
 =\displaystyle\sum_{i=1}^k c_iZ_i &\text{in }(0,\infty),\\
 v=0 &\text{in }(-\infty,0],\\
 \displaystyle\int_0^\infty\phi Z_j\dd x=0 &\forall j\in\{1,\ldots,k\}.
 \end{cases}
$$
On the branch of Theorem~\ref{red:correction}, $c(\boldsymbol\xi)=0$ precisely at critical points of the reduced energy (Proposition~\ref{red:critical}).

The linearization at $V$ is
$$
 L_\eps=L-\lambda e^{-qx}-p_\eps e^{\eps x}V^{q+\eps}.
$$
For related weighted estimates see \cite[Lemma~2.5]{DavilaDelPinoWei2014} on $\R^N$ and \cite[Lemma~6.2]{DavilaDelPinoDipierroValdinoci2015} with zero exterior data.
For $N\geq2$, Alarc\'on, Del Pezzo, and Quaas \cite[Lemmas~2.3(iii)--(iv) and~2.6]{AlarconDelPezzoQuaas2026} proved the kernel formula, bounds, and $L^2$ representation in Lemma~\ref{red:resolvent-kernel} and the nondegeneracy in Lemma~\ref{red:kernel}.
For completeness, we give proofs that also cover $N=1$.
The projected scheme in \cite[Propositions~3.3 and~4.3]{AlarconDelPezzoQuaas2026} is set on $\R$.
Here a mass-dependent barrier gives uniform estimates on the half-line under \eqref{red:mass}.

\subsection{Weights and barriers}

Fix $0<\sigma<\min\{1,\frac{q}{2}\}$ and $0<\eps<\frac{\sigma q}{2}$.
To measure decay away from the centers, set
$$
 W_{\boldsymbol\xi}(x)=\sum_{i=1}^k e^{-\sigma|x-\xi_i|}\quad\forall x\in\R,
 \qquad
 \|f\|_*=\left\|\frac{f}{W_{\boldsymbol\xi}}\right\|_{L^\infty(0,\infty)}.
$$
Set $L^\infty_{\boldsymbol\xi}:=W_{\boldsymbol\xi} L^\infty(0,\infty)$ and extend its elements by zero to $(-\infty,0]$.
Then
$$
 \|f\|_2\leq\|W_{\boldsymbol\xi}\|_2\|f\|_*
 \leq\frac{k}{\sqrt{\sigma}}\|f\|_*\qquad\forall f\in L^\infty_{\boldsymbol\xi}.
$$

Throughout this section we allow $\lambda=\lambda(\eps)$ with
\begin{equation}\label{red:mass}
 0\leq\lambda\leq\lambda_*<\lambda_1.
\end{equation}
For $u,v\in\HH$ set
$$
 \B_\lambda(u,v)=\B(u,v)-\lambda\int_0^\infty e^{-qx}uv\dd x.
$$
By \eqref{quadratic-normalization}--\eqref{integral-transform} and the Rayleigh quotient,
\begin{equation}\label{red:coercivity}
 \B_\lambda(v,v)\geq
 \left(1-\frac{\lambda_*}{\lambda_1}\right)\|v\|_{\HH}^2
 \qquad\forall v\in\HH_0.
\end{equation}
By the projection properties proved after \eqref{original-weak}, the spherical mean of a nonnegative first eigenfunction is a radial first eigenfunction $u_1$ with the same positive integral.
For $v_1=\mathbb E(u_1)\in\HH_0$, \eqref{bilinear}--\eqref{integral-transform} and $q>0$ give
$$
 \lambda_1\int_0^\infty e^{-qx}v_1^2\dd x
 =\B(v_1,v_1)
 \geq A\int_0^\infty v_1^2\dd x
 >A\int_0^\infty e^{-qx}v_1^2\dd x.
$$
Thus $A<\lambda_1$.
To cover $A\leq\lambda<\lambda_1$, we use \eqref{red:coercivity} to correct $W_{\boldsymbol\xi}$ near zero.

\smallskip
\par\phantomsection\label{red:comparison}
\noindent\textbf{Weak comparison.}
Let $g\in\HH$ satisfy $g\leq0$ a.e. on $(-\infty,0]$.
Then $g_+\in\HH_0$ by truncation.
Since
$$
 gg_+=g_+^2
 \quad\text{and}\quad
 (u-r)(u_+-r_+)\geq|u_+-r_+|^2\qquad\forall u,r\in\R,
$$
\eqref{bilinear} and \eqref{red:coercivity} give
\begin{equation}\label{red:comparison-estimate}
 A\left(1-\frac{\lambda_*}{\lambda_1}\right)\|g_+\|_2^2
 \leq\B_\lambda(g_+,g_+)\leq\B_\lambda(g,g_+).
\end{equation}
In particular,
$$
 \B_\lambda(g,g_+)\leq0
 \quad\Rightarrow\quad g\leq0\quad\text{a.e. on }\R.
$$
This gives positivity of the Dirichlet inverse of $L-\lambda e^{-qx}$, uniformly bounded from $\HH_0'$ to $\HH_0$ by \eqref{red:coercivity}.

\smallskip
With $d_{ij}=|\xi_i-\xi_j|$ as above, we assume, uniformly as $\eps\to0$, that
\begin{equation}\label{red:separation}
 \xi_1\to\infty,\qquad
 d:=\min_{1\leq i<j\leq k}d_{ij}\to\infty,\qquad
 \eps\xi_k\to0,
\end{equation}
where $d=+\infty$ for $k=1$.
The families in Section~\ref{sec:energy} satisfy \eqref{red:separation} even after bounded shifts.
Constants may depend on $N,s,k,\sigma,\lambda_*$ and, on $\Q$, also on $\delta$.
Fix any family of centers satisfying \eqref{red:separation} uniformly.
Subject to the restrictions in each result, all estimates, little-$o$ terms, and smallness conditions on $\eps$ are uniform over this family and for $\lambda$ in \eqref{red:mass}.
The threshold for $\eps$ may depend on the rates of convergence in \eqref{red:separation}.

\begin{lemma}[Full-line inverse kernel]\label{red:resolvent-kernel}
For every $f\in L^2(\R)$, $L^{-1}f=\mathcal G_L*f$, where
$$
 \mathcal G_L(z)=\frac{\gamma_{N,s}}{b}
 \int_{\mathbb S^{N-1}}
 \frac{\dd\omega}
 {\left(2\cosh\left(\frac{z}{b}\right)-2\mathbf e\cdot\omega\right)^b}
 \qquad\forall z\ne0.
$$
The kernel is positive, $\|\mathcal G_L\|_1=\frac{1}{A}$, and
$$
 \mathcal G_L(z)\leq C
 \begin{cases}
 |z|^{2s-1} &\text{if }0<|z|\leq1,\ 2s<1,\\
 1+|\log|z|| &\text{if }0<|z|\leq1,\ 2s=1,\\
 1 &\text{if }0<|z|\leq1,\ 2s>1,\\
 e^{-|z|} &\text{if }|z|>1.
 \end{cases}
$$
\end{lemma}
\begin{proof}
For $f\in C_c^\infty(\R)$ take the Riesz potential \cite[Chapter~I]{Landkof1972}
$$
 u=\Phi*F,\qquad F(\rho)=\rho^{-bp}f(-b\log\rho)\quad\forall\rho>0.
$$
In polar coordinates put $x=-b\log r$ and $\rho=re^{\frac{z}{b}}$.
Since $N=b(p+1)$,
$$
 \frac{|r\mathbf e-\rho\omega|^2}{r\rho}
 =2\cosh\left(\frac{z}{b}\right)-2\mathbf e\cdot\omega,
 \qquad F(\rho)\rho^{N-1}\dd\rho
 =\rho^bf(x-z)\frac{\dd z}{b}.
$$
Thus
\begin{align*}
 r^b u(r)
 &=\gamma_{N,s}\int_0^\infty\!\int_{\mathbb S^{N-1}}
 \frac{r^bF(\rho)\rho^{N-1}}{|r\mathbf e-\rho\omega|^{2b}}
 \dd\omega\dd\rho\\
 &=\int_\R\mathcal G_L(z)f(x-z)\dd z.
\end{align*}
For $N\geq2$ write $\mathbf e\cdot\omega=\cos t$, $0\leq t\leq\pi$.
For $0<|z|\leq1$ and $t\leq1$ we have $\cosh(\frac{z}{b})-\cos t\simeq z^2+t^2$.
Splitting at $t=|z|$ gives
\begin{align*}
 \int_0^1\frac{(\sin t)^{N-2}}{(z^2+t^2)^b}\dd t
 &\leq |z|^{-2b}\int_0^{|z|}t^{N-2}\dd t+\int_{|z|}^1 t^{2s-2}\dd t\\
 &=\frac{|z|^{2s-1}}{N-1}+\int_{|z|}^1 t^{2s-2}\dd t.
\end{align*}
The integral over $t\geq1$ is bounded.
For $N=1$ only $\omega=\mathbf e$ contributes a singular term, of order $|z|^{-2b}=|z|^{2s-1}$.
For $|z|\geq1$ the integrand is $O(e^{-|z|})$.
Thus $\mathcal G_L\in L^1(\R)$.
Since $f,f'\in L^2(\R)$, Young's inequality gives $\mathcal G_L*f\in H^1(\R)\subset\HH$ with derivative $\mathcal G_L*f'$.
Thus Proposition~\ref{prop:space-isomorphism} gives $u=\mathbb E^{-1}(\mathcal G_L*f)\in\mathcal D^{s,2}_{\rm rad}(\R^N)$.

We use the convention $\widehat F(\zeta)=\int_{\R^N}e^{-iy\cdot\zeta}F(y)\dd y$.
Since $F\in C_c^\infty(\R^N)$ and $N>2s$, the Riesz potential satisfies
$$
 |\zeta|^s\widehat u(\zeta)=|\zeta|^{-s}\widehat F(\zeta)\in L^2(\R^N).
$$
Testing first against smooth compactly supported radial functions and using Plancherel's identity, we obtain by density and \eqref{quadratic-normalization}
$$
 \B(\mathcal G_L*f,v)
 =\frac{b}{\omega_{N-1}}\int_{\R^N}F\,\mathbb E^{-1}(v)\dd y
 =\int_\R fv\dd x\qquad\forall v\in\HH.
$$
Young's inequality and Lax--Milgram for \eqref{bilinear} give bounded maps
$$
 \mathcal G_L*(\cdot):L^2(\R)\to L^2(\R)
 \quad\text{and}\quad L^{-1}:L^2(\R)\to\HH\hookrightarrow L^2(\R).
$$
They agree on $C_c^\infty(\R)$, hence on $L^2(\R)$ by density.

For $\varphi\in C_c^\infty(\R)$ and $r=1,2$, Taylor's formula and translation invariance give
$$
 \|2\varphi-\varphi(\cdot+z)-\varphi(\cdot-z)\|_{L^r(\R)}
 \leq z^2\|\varphi''\|_{L^r(\R)}
 \qquad\forall z\in\R.
$$
Each second difference has integral zero, and $z^2K(z)\in L^1(\R)$ by \eqref{kernel-estimates}.
Applying Minkowski and Fubini to the symmetrized formula in the proof of Lemma~\ref{lem:kernel} gives
$$
 L\varphi\in L^1(\R)\cap L^2(\R)
 \quad\text{and}\quad
 \int_\R L\varphi\dd x=A\int_\R\varphi\dd x.
$$
By \eqref{EF:weak-transform} and density,
$$
 \B(\varphi,v)=\int_\R (L\varphi)v\dd x\quad\forall v\in\HH,
 \qquad\text{so}\qquad
 \mathcal G_L*(L\varphi)=\varphi.
$$
Now choose $\varphi$ with $\int_\R\varphi\dd x=1$.
Fubini and $\mathcal G_L\geq0$ give
\[
 1=\int_\R\big(\mathcal G_L*(L\varphi)\big)(x)\dd x
 =\|\mathcal G_L\|_1\int_\R L\varphi\dd x
 =A\|\mathcal G_L\|_1.
\qedhere
\]
\end{proof}

\begin{lemma}[Comparison and boundedness]\label{red:bootstrap}
Let $F\in L^2(0,\infty)$ and let $w\in\HH_0$ satisfy
$$
 \B(w,v)=\int_0^\infty Fv\dd x\qquad\forall v\in\HH_0.
$$
If $F=aw+f$ with $a\in L^\infty(0,\infty)$ and $f\in L^2(0,\infty)\cap L^\infty(0,\infty)$, then
\begin{equation}\label{red:Linfty}
 \|w\|_\infty\leq C(\|w\|_2+\|f\|_2+\|f\|_\infty),
\end{equation}
where $C$ depends only on $N,s$, and an upper bound for $\|a\|_\infty$.
The same estimate holds on the full line, with $(0,\infty)$ and $\HH_0$ replaced throughout by $\R$ and $\HH$, respectively.

For general $F\in L^2(0,\infty)$, extend $F$ by zero to $(-\infty,0]$.
Then
\begin{equation}\label{red:Green-domination}
 |w|\leq\mathcal G_L*|F|\quad\text{a.e. on }\R.
\end{equation}
If $F\in L^\infty_{\rm loc}(0,\infty)$ and $w$ is bounded, then $w\in C^\beta_{\rm loc}(0,\infty)$ for every $0<\beta<\min\{2s,1\}$.
\end{lemma}
\begin{proof}
By Lemma~\ref{red:resolvent-kernel},
$$
 0\leq\widetilde w:=\mathcal G_L*|F|\in\HH
 \quad\text{and}\quad L\widetilde w=|F|\quad\text{in }\R.
$$
For either sign, $\pm w-\widetilde w\leq0$ a.e. on $(-\infty,0]$, so
$$
 v=(\pm w-\widetilde w)_+\in\HH_0\quad\text{and}\quad
 \B(\pm w-\widetilde w,v)=\int_0^\infty(\pm F-|F|)v\dd x\leq0.
$$
This proves \eqref{red:Green-domination} by \hyperref[red:comparison]{weak comparison} ($\lambda=0$).
On $\R$, use $w=\mathcal G_L*F$ and $\mathcal G_L\geq0$.

For $F=aw+f$, extend $a$ and $f$ by zero in the half-line case.
Take the least integer $m\geq1$ with $4ms>1$.
By Lemma~\ref{red:resolvent-kernel},
$$
 \frac{1}{2m}<2s\quad\Rightarrow\quad\mathcal G_L\in L^{\frac{2m}{2m-1}}(\R).
$$
Set
$$
 \frac{1}{r_j}=\frac{m-j}{2m}\quad\forall\,0\leq j\leq m,
 \qquad\text{so}\qquad 1+\frac{1}{r_{j+1}}=\frac{2m-1}{2m}+\frac{1}{r_j}
 \quad\forall\,0\leq j<m.
$$
In both cases, Young's inequality applied to \eqref{red:Green-domination} and interpolation of $f$ give
\begin{align*}
 \|w\|_{r_{j+1}}
 &\leq\|\mathcal G_L\|_{\frac{2m}{2m-1}}
 \big(\|a\|_\infty\|w\|_{r_j}+\|f\|_{r_j}\big)\\
 &\leq C\big(\|w\|_{r_j}+\|f\|_2+\|f\|_\infty\big)\quad\forall\,0\leq j<m.
\end{align*}
Iterating from $r_0=2$ to $r_m=\infty$ proves \eqref{red:Linfty}.

For interior regularity on the half-line, let $u=\mathbb E^{-1}(w)$.
By \eqref{quadratic-normalization}, $N=b(p+1)$, and spherical averaging of the test functions,
\begin{align*}
 (-\Delta)^s u(y)&=|y|^{-bp}F(-b\log|y|)
 \quad\text{in }\mathcal D'(B_1\setminus\{0\}),\\
 \|u\|_{L^1(\R^N)}
 &\leq\|w\|_\infty\int_{B_1}|y|^{-b}\dd y<\infty.
\end{align*}
Fix $B_{3R}(y_0)\Subset B_1\setminus\{0\}$.
For a radial $0\leq\jmath\in C_c^\infty(B_1)$ of unit mass, set
$$
 \jmath_\rho(y):=\frac{1}{\rho^N}\jmath\left(\frac{y}{\rho}\right)
 \quad\text{and}\quad u_\rho:=u*\jmath_\rho\in C_c^\infty(\R^N)\quad\forall\,0<\rho<R.
$$
For $y\in B_{2R}(y_0)$, $\jmath_\rho(y-\cdot)$ is supported in $B_{3R}(y_0)$, where $u$ and $(-\Delta)^su$ are bounded.
Thus, uniformly in $\rho$,
\begin{gather*}
 (-\Delta)^su_\rho(y)=\langle(-\Delta)^su,\jmath_\rho(y-\cdot)\rangle,\qquad
 |u_\rho(y)|+|(-\Delta)^su_\rho(y)|\leq C,\\
 \int_{\R^N}\frac{|u_\rho(y_0+Rz)|}{(1+|z|)^{N+2s}}\dd z
 \leq R^{-N}\|u_\rho\|_{L^1(\R^N)}\leq R^{-N}\|u\|_{L^1(\R^N)}.
\end{gather*}
Applying \cite[Corollary~2.5]{RosOtonSerra} to $z\mapsto u_\rho(y_0+Rz)$ gives
$$
 \|u_\rho\|_{C^\beta(\overline{B_{\frac{R}{2}}(y_0)})}\leq C_{y_0,R,\beta}
 \qquad\forall\,0<\beta<\min\{2s,1\}.
$$
By Arzel\'a--Ascoli and $u_\rho\to u$ in $L^1(\R^N)$, a subsequence converges uniformly on this ball to a representative of $u$ with the same bound.
By \eqref{Emden-Fowler},
\[
 u\in C^\beta_{\rm loc}(B_1\setminus\{0\})
 \quad\Rightarrow\quad w=\mathbb E(u)\in C^\beta_{\rm loc}(0,\infty).
\qedhere
\]
\end{proof}

\begin{lemma}[Barriers in the spectral range]\label{red:barrier}
Set
$$
 c_\sigma:=\int_\R\big(\cosh z-\cosh(\sigma z)\big)K(z)\dd z.
$$
Then $0<c_\sigma<A$ and $LW_{\boldsymbol\xi}\geq c_\sigma W_{\boldsymbol\xi}$ weakly on $\R$.
For every $\lambda$ in \eqref{red:mass} there exists a positive $\mathcal W_{\lambda,\boldsymbol\xi}\in\HH$ such that on $(0,\infty)$
\begin{equation}\label{red:improved-barrier}
 W_{\boldsymbol\xi}\leq\mathcal W_{\lambda,\boldsymbol\xi}\leq CW_{\boldsymbol\xi},\qquad
 (L-\lambda e^{-qx})\mathcal W_{\lambda,\boldsymbol\xi}\geq c_\sigma W_{\boldsymbol\xi}.
\end{equation}
The bounds on $\mathcal W_{\lambda,\boldsymbol\xi}$ hold pointwise.
The operator inequality holds weakly against every nonnegative $v\in\HH_0$.
In particular, for every $g\in L^\infty_{\boldsymbol\xi}$,
$$
 w\in\HH_0,\quad (L-\lambda e^{-qx})w=g\quad\text{weakly in }(0,\infty)
 \quad\Rightarrow\quad \|w\|_*\leq C\|g\|_*.
$$
\end{lemma}
\begin{proof}
Since $0<\sigma<1$,
$$
 0<\cosh z-\cosh(\sigma z)<\cosh z-1\qquad\forall z\ne0.
$$
Thus $0<c_\sigma<A$ by \eqref{Constant}.
The inequality $|t\pm z|\geq|t|\pm z\operatorname{sgn}t$ for all $t,z\in\R$ gives
$$
 W_{\boldsymbol\xi}(x+z)+W_{\boldsymbol\xi}(x-z)\leq2\cosh(\sigma z)W_{\boldsymbol\xi}(x)
 \qquad\forall x,z\in\R.
$$
For $0\leq v\in\HH$ and $z\in\R$, translation in $x$ yields
\begin{align*}
 &\int_\R\big(W_{\boldsymbol\xi}(x+z)-W_{\boldsymbol\xi}(x)\big)\big(v(x+z)-v(x)\big)\dd x\\
 &\quad=\int_\R\big(2W_{\boldsymbol\xi}(x)-W_{\boldsymbol\xi}(x+z)-W_{\boldsymbol\xi}(x-z)\big)v(x)\dd x\\
 &\quad\geq2(1-\cosh(\sigma z))\int_\R W_{\boldsymbol\xi} v\dd x.
\end{align*}
Since $W_{\boldsymbol\xi}\in H^1(\R)$, Cauchy--Schwarz in \eqref{bilinear} justifies integration against $\frac{1}{2}K(z)\dd z$.
By \eqref{Constant},
$$
 \B(W_{\boldsymbol\xi},v)\geq
 \left(A+\int_\R(1-\cosh(\sigma z))K(z)\dd z\right)\int_\R W_{\boldsymbol\xi} v\dd x
 =c_\sigma\int_\R W_{\boldsymbol\xi} v\dd x.
$$

To compensate for the mass near zero, let $\Upsilon\in\HH_0$ solve
$$
 (L-\lambda_* e^{-qx})\Upsilon=e^{-\sigma x}\quad\text{in }(0,\infty).
$$
By \eqref{red:coercivity}, weak comparison, and Lemma~\ref{red:bootstrap},
$$
 \Upsilon\geq0,\qquad
 \|\Upsilon\|_{\HH}+\|\Upsilon\|_\infty\leq C.
$$
Choose $R>0$ and $M>0$ so that
$$
 \lambda_*e^{-qR}\leq\frac{c_\sigma}{2},\qquad
 M\geq\max\left\{\frac{2}{c_\sigma},e^{\sigma R}\|\Upsilon\|_\infty\right\}.
$$
For every $0\leq v\in\HH_0$ vanishing a.e. on $(0,R]$, the equation for $\Upsilon$ and the barrier inequality for a single center at zero give
\begin{align*}
 &\B_{\lambda_*}\big(\Upsilon-Me^{-\sigma|\cdot|},v\big)\\
 &\quad\leq\int_R^\infty\big[1-M(c_\sigma-\lambda_*e^{-qx})\big]
 e^{-\sigma x}v\dd x\\
 &\quad\leq\left(1-\frac{Mc_\sigma}{2}\right)
 \int_R^\infty e^{-\sigma x}v\dd x\leq0.
\end{align*}
Since $\Upsilon\in\HH_0$, $e^{-\sigma|\cdot|}\in H^1(\R)\subset\HH$, and
$$
 \Upsilon(x)\leq\|\Upsilon\|_\infty
 \leq Me^{-\sigma R}\leq Me^{-\sigma x}\quad\text{for a.e. }x\in(0,R],
$$
we may take $v=(\Upsilon-Me^{-\sigma|\cdot|})_+$ by truncation.
Thus \hyperref[red:comparison]{weak comparison} gives $\Upsilon(x)\leq Me^{-\sigma x}$ for a.e. $x>0$.
Since $L\Upsilon=\lambda_*e^{-qx}\Upsilon+e^{-\sigma x}$ is bounded on $(0,\infty)$, Lemma~\ref{red:bootstrap} gives interior continuity.
Hence
$$
 0\leq \Upsilon(x)\leq Me^{-\sigma x}\qquad\forall x>0.
$$

The triangle inequality gives
$$
 W_{\boldsymbol\xi}(0)e^{-\sigma x}\leq W_{\boldsymbol\xi}(x)\leq W_{\boldsymbol\xi}(0)e^{\sigma x}
 \qquad\forall x>0.
$$
Since $2\sigma<q$ and $\lambda\leq\lambda_*$, we have on $(0,\infty)$
\begin{align*}
 e^{-qx}W_{\boldsymbol\xi}&\leq W_{\boldsymbol\xi}(0)e^{-(q-\sigma)x}\leq W_{\boldsymbol\xi}(0)e^{-\sigma x},\\
 (L-\lambda e^{-qx})\Upsilon&=e^{-\sigma x}+(\lambda_*-\lambda)e^{-qx}\Upsilon\geq e^{-\sigma x}.
\end{align*}
It follows that
$$
 W_{\boldsymbol\xi}\leq\mathcal W_{\lambda,\boldsymbol\xi}:=W_{\boldsymbol\xi}+\lambda W_{\boldsymbol\xi}(0)\Upsilon
 \leq(1+\lambda_* M)W_{\boldsymbol\xi}
$$
and
$$
 (L-\lambda e^{-qx})\mathcal W_{\lambda,\boldsymbol\xi}
 \geq c_\sigma W_{\boldsymbol\xi}
 +\lambda\big(W_{\boldsymbol\xi}(0)e^{-\sigma x}-e^{-qx}W_{\boldsymbol\xi}\big)
 \geq c_\sigma W_{\boldsymbol\xi}.
$$
Finally, $|g|\leq\|g\|_*W_{\boldsymbol\xi}$.
Since $w=0$ and $\mathcal W_{\lambda,\boldsymbol\xi}\geq0$ a.e. on $(-\infty,0]$, for either sign $v=\big(\pm w-\frac{\|g\|_*}{c_\sigma}\mathcal W_{\lambda,\boldsymbol\xi}\big)_+$ belongs to $\HH_0$ by truncation.
Testing the equation for $w$ and \eqref{red:improved-barrier} with $v$, we obtain from \eqref{red:comparison-estimate}
\[
 |w|\leq\frac{\|g\|_*}{c_\sigma}\mathcal W_{\lambda,\boldsymbol\xi}
 \leq C\|g\|_*W_{\boldsymbol\xi}\quad\text{in }(0,\infty).
\qedhere
\]
\end{proof}

\subsection{Inverse estimates}

We first estimate $Z_i$ and $L_\eps Z_i$ under \eqref{red:mass} and \eqref{red:separation}.
Differentiating \eqref{weak-projection} at fixed $\eps$ and $\lambda$ gives, for $1\leq i\leq k$,
\begin{equation}\label{red:Zidentity}
 Z_i=U_i'-\partial_{\xi_i}\Pi_i,\qquad
 LZ_i=pU_i^qU_i'\quad\text{weakly in }(0,\infty).
\end{equation}
By Lemma~\ref{lemmacotas},
\begin{equation}\label{red:Zbounds}
 |Z_i|+|\partial_{\xi_i}Z_i|\leq CV_i\leq Ce^{-|x-\xi_i|}
 \qquad\forall x\in\R.
\end{equation}
For the norm estimates below, we extend the restriction of $L_\eps Z_i$ to $(0,\infty)$ by zero to $(-\infty,0]$.
We claim that, uniformly for $1\leq i,j\leq k$,
\begin{equation}\label{red:gram}
 \mathsf G_{ij}:=\int_0^\infty Z_iZ_j\dd x
 =\|U'\|_{L^2(\R)}^2\,\delta_{ij}+o(1),\qquad
 \|L_\eps Z_i\|_2=o(1).
\end{equation}
Indeed, $Z_i=0$ on $(-\infty,0]$ and \eqref{profile-bounds} gives
\begin{align*}
 \|Z_i-U_i'\|_{L^2(\R)}
 &=\|\partial_{\xi_i}\Pi_i\|_{L^2(\R)}\leq Ce^{-\xi_i},\\
 \int_\R|U_i'U_j'|\dd x
 &\leq C\int_\R e^{-|x-\xi_i|-|x-\xi_j|}\dd x\\
 &=C(1+d_{ij})e^{-d_{ij}}\qquad\text{for }i\ne j.
\end{align*}
The first estimate in \eqref{red:gram} follows by \eqref{red:separation}.

For the second, write
$$
 L_\eps Z_i=pU_i^qU_i'-(p_\eps e^{\eps x}V^{q+\eps}+\lambda e^{-qx})Z_i
 \qquad\text{in }(0,\infty).
$$
By \eqref{profile-bounds}--\eqref{profile:higher-derivatives}, for $x>0$ and $1\leq j,l\leq k$,
\begin{align*}
 |\partial_{\xi_j}V|+|\partial_{\xi_j}\partial_{\xi_l}V|&\leq CV,\\
 e^{\eps x}V^{q+\eps}&\leq C\sum_{i=1}^k e^{\eps x-(q+\eps)|x-\xi_i|}
 \leq Ce^{\eps\xi_k}\sum_{i=1}^k e^{-q|x-\xi_i|}.
\end{align*}
Since $V>0$ and $\eps\xi_k\to0$, differentiation with respect to the centers gives
\begin{equation}\label{red:potential-localization}
 \begin{aligned}
 &p_\eps e^{\eps x}\big(V^{q+\eps}
 +|\partial_{\xi_j}(V^{q+\eps})|
 +|\partial_{\xi_j}\partial_{\xi_l}(V^{q+\eps})|\big)\\
 &\quad\leq Cp_\eps e^{\eps x}V^{q+\eps}
 \leq C\sum_{i=1}^k e^{-q|x-\xi_i|}\qquad\forall x>0.
 \end{aligned}
\end{equation}
By \eqref{profile-bounds} and \eqref{red:separation}, locally uniformly in $t\in\R$,
\begin{align*}
 (V,Z_i)(\xi_i+t)&\rightarrow(U,U')(t),\\
 p_\eps e^{\eps(\xi_i+t)}V(\xi_i+t)^{q+\eps}&\rightarrow pU(t)^q,
 \quad\text{and}\quad
 \lambda e^{-q(\xi_i+t)}\rightarrow0.
\end{align*}
Then
$$
 (L_\eps Z_i)(\xi_i+t)\rightarrow0,\qquad
 |(L_\eps Z_i)(\xi_i+t)|\leq Ce^{-|t|}\qquad\forall t\in\R.
$$
Dominated convergence in $L^2$ gives the second estimate in \eqref{red:gram}.

Finally, $\partial_{\xi_j}Z_i=0$ for $j\ne i$.
Differentiation gives
\begin{align*}
 L\partial_{\xi_i}Z_i&=-pU_i^{q-1}\big(q(U_i')^2+U_iU_i''\big),\\
 \partial_{\xi_j}(L_\eps Z_i)
 &=L_\eps\partial_{\xi_j}Z_i-p_\eps e^{\eps x}\partial_{\xi_j}(V^{q+\eps})Z_i.
\end{align*}
By Lemma~\ref{lemmacotas}, \eqref{red:Zbounds}, and \eqref{red:potential-localization}, for $1\leq i,j\leq k$,
\begin{equation}\label{red:mode-derivatives}
 \begin{aligned}
 \|Z_i\|_{\HH}+\|\partial_{\xi_j}Z_i\|_{\HH}&\leq C,\\
 |L_\eps Z_i|+|\partial_{\xi_j}(L_\eps Z_i)|&\leq Ce^{-|x-\xi_i|}
 \qquad\forall x>0.
 \end{aligned}
\end{equation}
Since $e^{-|x-\xi_i|}\leq W_{\boldsymbol\xi}(x)$, the second line gives uniform bounds in $L^2(0,\infty)\cap L^\infty_{\boldsymbol\xi}$.

\begin{lemma}[Radial nondegeneracy]\label{red:kernel}
Every bounded weak solution of $L\theta=pU^q\theta$ on $\R$ is a multiple of $U'$.
\end{lemma}
\begin{proof}
\addtolength{\abovedisplayskip}{0pt minus 0.7pt}
\addtolength{\belowdisplayskip}{0pt minus 0.7pt}
Set $f=pU^q\theta\in L^2(\R)\cap L^\infty(\R)$.
Here the weak equation means
$$
 \int_\R\theta L\varphi\dd x=\int_\R f\varphi\dd x
 \qquad\forall\varphi\in C_c^\infty(\R).
$$
For every $\varphi\in C_c^\infty(\R)$, the proof of Lemma~\ref{red:resolvent-kernel} gives
$$
 L\varphi\in L^1(\R)\cap L^2(\R)
 \quad\text{and}\quad \mathcal G_L*(L\varphi)=\varphi.
$$
For $x\in\R$, set $\varphi_x:=\varphi(x-\cdot)$.
By evenness of $K$ and the weak equation,
\begin{align*}
 L\varphi_x&=(L\varphi)(x-\cdot),\\
 (\theta*(L\varphi))(x)&=\int_\R\theta L\varphi_x\dd y
 =\int_\R f\varphi_x\dd y=(f*\varphi)(x).
\end{align*}
As $\theta,f\in L^\infty(\R)$ and $\mathcal G_L,L\varphi,\varphi\in L^1(\R)$, Fubini's theorem gives
$$
 \theta*\varphi
 =\theta*\big(\mathcal G_L*(L\varphi)\big)
 =\mathcal G_L*\big(\theta*(L\varphi)\big)
 =(\mathcal G_L*f)*\varphi.
$$
Letting $\varphi$ run through a smooth approximate identity, we obtain almost everywhere
\begin{equation}\label{red:kernel-representation}
 \theta=\mathcal G_L*(pU^q\theta).
\end{equation}
Since $f\in L^2(\R)$, Lemma~\ref{red:resolvent-kernel} gives $\theta=L^{-1}f\in\HH$.
This representative is continuous, since
$$
 \|\theta(\cdot+h)-\theta\|_\infty
 \leq\|f\|_\infty\|\mathcal G_L(\cdot+h)-\mathcal G_L\|_1\to0
 \qquad\text{as }h\to0.
$$

\emph{Exponential decay.}
For $\beta>0$ and $x\geq0$, Lemma~\ref{red:resolvent-kernel} gives
\begin{align*}
 \int_{|x-y|\leq1}\mathcal G_L(x-y)e^{-\beta|y|}\dd y
 &\leq e^{\beta-\beta x}\|\mathcal G_L\|_1,\\
 \int_{|x-y|>1}\mathcal G_L(x-y)e^{-\beta|y|}\dd y
 &\leq C\int_\R e^{-|x-y|-\beta|y|}\dd y\\
 &=C\left(\frac{e^{-x}+e^{-\beta x}}{1+\beta}
 +e^{-x}\int_0^x e^{(1-\beta)y}\dd y\right).
\end{align*}
By evenness,
\begin{equation}\label{red:convolution-decay}
 (\mathcal G_L*e^{-\beta|\cdot|})(x)\leq C_\beta
 \begin{cases}
 e^{-\beta|x|} &\text{if }\beta<1,\\
 (1+|x|)e^{-|x|} &\text{if }\beta=1,\\
 e^{-|x|} &\text{if }\beta>1,
 \end{cases}
 \quad\forall x\in\R.
\end{equation}
For $a>0$ and $\beta\geq0$, positivity and \eqref{red:convolution-decay} yield the following a.e. bounds on $\R$.
$$
 \left.\begin{aligned}
 |w|&\leq\mathcal G_L*|F|\\
 |F(x)|&\leq Ce^{-2a|x|}|w(x)|\\
 |w(x)|&\leq Ce^{-\beta|x|}
 \end{aligned}\right\}
 \quad\Rightarrow\quad
 \begin{aligned}
 |w(x)|&\leq C(\mathcal G_L*e^{-(\beta+2a)|\cdot|})(x)\\
 &\leq C_{a,\beta}e^{-\min\{\beta+a,1\}|x|}.
 \end{aligned}
$$
At $\beta+2a=1$ we use $(1+|x|)e^{-|x|}\leq C_a e^{-(\beta+a)|x|}$.
By \eqref{profile-bounds} and \eqref{red:kernel-representation}, take $(w,F)=(\theta,f)$, $2a=q$, and $\beta=0$.
Finite iteration and continuity give
$$
 |\theta(x)|\leq Ce^{-|x|}\qquad\forall x\in\R.
$$

\emph{Return to the original variables.}
Let $\psi=\mathbb E^{-1}\theta$.
For $r=|y|>0$,
$$
 \begin{aligned}
 |\psi(y)|&=r^{-b}|\theta(-b\log r)|\leq C\min\{1,r^{-2b}\},\\
 r^{-bp}f(-b\log r)&=p\big(r^{-b}U(-b\log r)\big)^q\psi(y)
 =pw_1(y)^q\psi(y).
 \end{aligned}
$$
The bound $(\mathcal G_L*|f|)(x)\leq\|\mathcal G_L\|_1\|f\|_\infty$ ensures absolute convergence.
Reversing the change of variables of Lemma~\ref{red:resolvent-kernel} in \eqref{red:kernel-representation} gives
$$
 \psi(y)=\gamma_{N,s}\int_{\R^N}
 \frac{pw_1(z)^q\psi(z)}{|y-z|^{2b}}\dd z
 \qquad\forall y\ne0.
$$
Replace $z$ by $y-z$.
For $|y|\leq1$ and almost every $z$, since $2bp=N+2s$,
$$
 \frac{w_1(y-z)^q|\psi(y-z)|}{|z|^{2b}}
 \leq\frac{C}{|z|^{2b}(1+|z|)^{N+2s}}\in L^1(\R^N).
$$
Continuity off the origin and dominated convergence extend the identity to $y=0$.

Thus $\psi$ is a bounded solution of the integral equation \cite[(2.1)]{DavilaDelPinoSire}.
The classification in the proof of \cite[Theorem~1.1]{DavilaDelPinoSire} gives
$$
 \psi\in\operatorname{span}\{bw_1+y\cdot\nabla w_1,
 \partial_{y_1}w_1,\ldots,\partial_{y_N}w_1\}.
$$
The spectral formula \cite[(2.9)]{DavilaDelPinoSire} includes $N=1$.
Radial symmetry excludes translations, by parity when $N=1$.
By \eqref{Emden-Fowler},
\[
 \mathbb E(bw_1+r\partial_r w_1)=-bU',\qquad
 \theta\in\operatorname{span}\{U'\}.
\qedhere
\]
\end{proof}

\begin{proposition}\label{red:inverse}
Assume \eqref{red:mass} and \eqref{red:separation}.
For all sufficiently small $\eps>0$ and every $f\in L^2(0,\infty)$ there is a unique pair $(\phi,c)\in\HH_0\times\R^k$ satisfying, in the weak sense,
\begin{equation}\label{red:linear}
 L_\eps\phi=f+\sum_{i=1}^k c_iZ_i\quad\text{in }(0,\infty),\qquad
 \int_0^\infty\phi Z_j\dd x=0\quad\forall j\in\{1,\ldots,k\}.
\end{equation}
Write $\phi=T_\eps(\boldsymbol\xi)f$, suppressing the dependence on $\lambda$.
Uniformly under \eqref{red:mass} and \eqref{red:separation}, we have
$$
 \begin{alignedat}{2}
 \|\phi\|_{\HH}+|c|&\leq C\|f\|_2
 &&\quad\forall f\in L^2(0,\infty),\\
 \|\phi\|_*+|c|&\leq C\|f\|_*
 &&\quad\forall f\in L^\infty_{\boldsymbol\xi}.
 \end{alignedat}
$$
For $f\in L^\infty_{\boldsymbol\xi}$, $\phi$ is continuous in $(0,\infty)$.
\end{proposition}
\begin{proof}
We follow the approach of \cite[Proposition~1 and Lemma~3]{DDM2003} for the local problem.

\emph{Energy estimate.}
Testing \eqref{red:linear} with the modes and using symmetry and \eqref{red:gram}, we obtain
\begin{equation}\label{red:c-system}
 \begin{aligned}
 \mathsf Gc&=\left(\int_0^\infty(\phi L_\eps Z_j-fZ_j)\dd x\right)_{j=1}^k,\\
 |c|&\leq C\|f\|_2+o(1)\|\phi\|_2.
 \end{aligned}
\end{equation}
If the uniform energy estimate fails, \eqref{red:c-system} allows us to normalize a sequence of solutions, indexed by $n\geq1$, with masses $\lambda^{(n)}\in[0,\lambda_*]$ and centers from the chosen family, so that
$$
 \eps_n\to0,\qquad \|\phi_n\|_{\HH}=1,\qquad
 \|f_n\|_2\to0,\quad\text{and}\quad |c_n|\to0.
$$
Write $c_n=(c_{j,n})_{j=1}^k$, $V=\sum_{j=1}^k V_{\xi_{j,n}}$, and $Z_{j,n}=-\partial_j V$.
By \eqref{red:Zbounds},
$$
 \bigg\|f_n+\sum_{j=1}^k c_{j,n}Z_{j,n}\bigg\|_2
 \leq\|f_n\|_2+C|c_n|\to0.
$$
For each $1\leq i\leq k$, translation invariance and local compactness give, along a common subsequence relabeled by $n\geq1$,
$$
 v_{i,n}:=\phi_n(\xi_{i,n}+\cdot)\rightharpoonup\theta_i\quad\text{in }\HH
 \quad\text{and}\quad v_{i,n}\to\theta_i\quad\text{in }L^2_{\rm loc}(\R).
$$
For $\psi\in C_c^\infty(\R)$, \eqref{red:separation} gives $\psi(\cdot-\xi_{i,n})\in\HH_0$ for large $n$.
Testing \eqref{red:linear} with this translate and using the locally uniform coefficient limits in the proof of \eqref{red:gram} yields
$$
 \B(v_{i,n},\psi)=\int_\R pU^q v_{i,n}\psi\dd x+o(1)
 \rightarrow\int_\R pU^q\theta_i\psi\dd x.
$$
Since $pU^q\in L^\infty(\R)$, weak convergence and density give
$$
 \B(\theta_i,\psi)=\int_\R pU^q\theta_i\psi\dd x\qquad\forall\psi\in\HH.
$$
By the mode estimate in the proof of \eqref{red:gram}, weak $L^2(\R)$ convergence, and \eqref{red:linear},
\begin{align*}
 Z_{i,n}(\xi_{i,n}+\cdot)&\to U'\quad\text{strongly in }L^2(\R),\\
 \int_\R\theta_i U'\dd x
 &=\lim_{n\to\infty}\int_\R v_{i,n} Z_{i,n}(\xi_{i,n}+x)\dd x=0.
\end{align*}
Lemma~\ref{red:bootstrap} on $\R$ gives $\theta_i\in L^\infty(\R)$.
Lemma~\ref{red:kernel} and orthogonality then give $\theta_i=0$.

For $R>0$, split the integral at distance $R$ from the centers.
By \eqref{red:potential-localization},
\begin{align*}
 &\int_0^\infty p_{\eps_n}e^{\eps_n x}V^{q+\eps_n}\phi_n^2\dd x\\
 &\qquad\leq C\sum_{i=1}^k\int_{-R}^R\phi_n(\xi_{i,n}+x)^2\dd x
       +Ce^{-qR}\|\phi_n\|_2^2.
\end{align*}
Since each translated sequence converges to zero in $L^2(-R,R)$,
$$
 \limsup_{n\to\infty}\int_0^\infty p_{\eps_n}e^{\eps_n x}V^{q+\eps_n}\phi_n^2\dd x
 \leq Ce^{-qR}\rightarrow0\qquad\text{as }R\to\infty.
$$
Testing \eqref{red:linear} with $\phi_n$ and using \eqref{red:coercivity} now gives the contradiction
\begin{align*}
 0<1-\frac{\lambda_*}{\lambda_1}
 &\leq\B_{\lambda^{(n)}}(\phi_n,\phi_n)\\
 &=\int_0^\infty\big(p_{\eps_n}e^{\eps_n x}V^{q+\eps_n}\phi_n^2+f_n\phi_n\big)\dd x
 \rightarrow0.
\end{align*}
This proves the energy estimate.

\emph{Solvability.}
By \eqref{red:coercivity}, $\B_\lambda$ induces an equivalent norm on the closed subspace
$$
 \mathcal M=\left\{v\in\HH_0\ \middle|\ \int_0^\infty vZ_j\dd x=0
       \quad\forall j\in\{1,\ldots,k\}\right\}.
$$
Riesz representation gives a self-adjoint operator $\mathcal K:\mathcal M\to\mathcal M$ satisfying
$$
 \B_\lambda(\mathcal K v,w)=\int_0^\infty p_\eps e^{\eps x}V^{q+\eps} vw\dd x
 \qquad\forall v,w\in \mathcal M.
$$
Fix the centers.
If $v_n\rightharpoonup0$ in $\mathcal M$, take $w=\mathcal K v_n$.
By \eqref{red:coercivity} and \eqref{red:potential-localization}, for $R>\xi_k$,
$$
 \|\mathcal K v_n\|_{\HH}\leq C\|p_\eps e^{\eps x}V^{q+\eps}v_n\|_2
 \leq C\Big(\|v_n\|_{L^2(0,R)}+e^{-q(R-\xi_k)}\sup_{m\geq1}\|v_m\|_2\Big).
$$
By local compactness, $\mathcal K$ is compact ($n\to\infty$, then $R\to\infty$).
For $\phi\in\mathcal M$, consider
$$
 \B_\lambda((\mathrm{Id}-\mathcal K)\phi,v)=\int_0^\infty fv\dd x
 \qquad\forall v\in\mathcal M.
$$
By \eqref{red:gram}, $\HH_0=\mathcal M\oplus\operatorname{span}\{Z_1,\ldots,Z_k\}$.
For any solution, choose $c$ by \eqref{red:c-system}.
Then
$$
 L_\eps\phi-f=\sum_{j=1}^k c_jZ_j\quad\text{in }\HH_0'.
$$
Indeed, both sides vanish on $\mathcal M$ and agree on each $Z_i$.
For $f=0$, the energy estimate gives $\ker(\mathrm{Id}-\mathcal K)=\{0\}$.
Fredholm's alternative now yields a unique $\phi\in\mathcal M$ for each $f$, and \eqref{red:c-system} determines $c$ uniquely.

\emph{Weighted estimate.}
Let $f\in L^\infty_{\boldsymbol\xi}$.
By \eqref{red:Zbounds} and the energy estimate,
$$
 \widetilde f:=f+\sum_{i=1}^k c_iZ_i,\qquad
 \|\widetilde f\|_*+\|\phi\|_2+|c|\leq C(\|f\|_*+\|f\|_2)\leq C\|f\|_*.
$$
Since $L^\infty_{\boldsymbol\xi}\hookrightarrow L^2(0,\infty)\cap L^\infty(0,\infty)$ and $\lambda e^{-qx}+p_\eps e^{\eps x}V^{q+\eps}$ is uniformly bounded by \eqref{red:mass} and \eqref{red:potential-localization}, Lemma~\ref{red:bootstrap} gives
\begin{equation}\label{red:unweighted}
 \|\phi\|_\infty\leq C(\|\phi\|_2+\|\widetilde f\|_2+\|\widetilde f\|_\infty)
 \leq C\|f\|_*.
\end{equation}
Since $\sigma<q$, \eqref{red:potential-localization}, \eqref{red:linear}, and \eqref{red:unweighted} give
\begin{align*}
 p_\eps e^{\eps x}V(x)^{q+\eps}&\leq CW_{\boldsymbol\xi}(x)\qquad\forall x>0,\\
 (L-\lambda e^{-qx})\phi&=\widetilde f+p_\eps e^{\eps x}V^{q+\eps}\phi\quad\text{weakly in }(0,\infty),\\
 \|\widetilde f+p_\eps e^{\eps x}V^{q+\eps}\phi\|_*
 &\leq\|\widetilde f\|_*+C\|\phi\|_\infty\leq C\|f\|_*.
\end{align*}
By Lemma~\ref{red:barrier} and the bound on $c$, $\|\phi\|_*+|c|\leq C\|f\|_*$.
The equation also gives $L\phi\in L^2(0,\infty)\cap L^\infty(0,\infty)$, so Lemma~\ref{red:bootstrap} yields interior continuity.
\end{proof}

\begin{proposition}[Parameter derivatives]\label{red:derivative}
Assume \eqref{red:mass} and let $\bar{\boldsymbol\xi}=\bar{\boldsymbol\xi}(\eps)$ satisfy \eqref{red:separation}.
For all sufficiently small $\eps>0$ and either pair
$$
 (X,Y)=(\HH_0,L^2(0,\infty))\quad\text{or}\quad
 (X,Y)=(L^\infty_{\bar{\boldsymbol\xi}},L^\infty_{\bar{\boldsymbol\xi}}),
$$
the solution operator $f\mapsto(\phi,c)$ for \eqref{red:linear} is $C^1$ in $\boldsymbol\xi$ on $|\boldsymbol\xi-\bar{\boldsymbol\xi}|_\infty<1$ with values in $\mathcal L(Y,X\times\R^k)$.
For $C^1$ data $f=f(\boldsymbol\xi)$ in $Y$, the following estimates hold uniformly on this set for every $1\leq l\leq k$.
$$
 \begin{alignedat}{2}
 \|\partial_{\xi_l}\phi\|_{\HH}+|\partial_{\xi_l}c|
 &\leq C\big(\|f\|_2+\|\partial_{\xi_l}f\|_2\big)
 &&\quad\text{for }L^2(0,\infty)\text{ data},\\
 \|\partial_{\xi_l}\phi\|_*+|\partial_{\xi_l}c|
 &\leq C\big(\|f\|_*+\|\partial_{\xi_l}f\|_*\big)
 &&\quad\text{for }L^\infty_{\bar{\boldsymbol\xi}}\text{ data}.
 \end{alignedat}
$$
\end{proposition}
\begin{proof}
Bounded shifts preserve \eqref{red:separation}.
For $|\boldsymbol\xi-\bar{\boldsymbol\xi}|_\infty<1$,
$$
 e^{-\sigma}W_{\bar{\boldsymbol\xi}}\leq W_{\boldsymbol\xi}\leq e^\sigma W_{\bar{\boldsymbol\xi}}
 \qquad\text{on }\R.
$$
For either pair in the statement, $X\hookrightarrow Y\hookrightarrow L^2(0,\infty)$.

\smallskip
\emph{Nonzero constraints.}
For $F\in Y$ and $\mathbf d\in\R^k$, seek $(v,c)\in\HH_0\times\R^k$ satisfying
$$
 L_\eps v=F+\sum_{i=1}^k c_iZ_i\quad\text{in }(0,\infty),\qquad
 \int_0^\infty vZ_j\dd x=d_j\quad\forall j\in\{1,\ldots,k\}.
$$
With $\boldsymbol\beta=\mathsf G^{-1}\mathbf d$ we have
$$
 \int_0^\infty\bigg(v-\sum_{i=1}^k\beta_iZ_i\bigg)Z_j\dd x
 =d_j-(\mathsf G\boldsymbol\beta)_j=0\quad\forall j\in\{1,\ldots,k\}.
$$
Proposition~\ref{red:inverse} thus gives a unique solution with
$$
 v=T_\eps(\boldsymbol\xi)\bigg[F-\sum_{i=1}^k\beta_i L_\eps Z_i\bigg]
 +\sum_{i=1}^k\beta_i Z_i.
$$
By \eqref{red:Zbounds}, \eqref{red:gram}, and \eqref{red:mode-derivatives},
\begin{equation}\label{red:augmented}
 \|v\|_X+|c|\leq C\big(\|F\|_Y+|\boldsymbol\beta|\big)
 \leq C\big(\|F\|_Y+|\mathbf d|\big).
\end{equation}

\Needspace{10\baselineskip}
\smallskip
\emph{Differentiated equation.}
Fix $f\in Y$ and $1\leq l\leq k$.
Write $\phi=T_\eps(\boldsymbol\xi)f$.
As in \cite[Proposition~2]{DDM2003}, the differentiated constraints determine the correction along the modes.
Since $\partial_l L_\eps=-p_\eps e^{\eps x}\partial_l(V^{q+\eps})$ and $\partial_l Z_j=0$ for $j\ne l$, let $(\dot\phi,\dot c)$ solve the preceding problem with data
\begin{align*}
 F&=p_\eps e^{\eps x}\partial_l(V^{q+\eps})\phi+c_l\partial_lZ_l,\\
 d_j&=-\int_0^\infty\phi\,\partial_lZ_j\dd x
 \quad\forall j\in\{1,\ldots,k\}.
\end{align*}
By \eqref{red:augmented}, \eqref{red:Zbounds}, \eqref{red:potential-localization}, Cauchy--Schwarz and Proposition~\ref{red:inverse},
$$
 \|\dot\phi\|_X+|\dot c|\leq C(\|F\|_Y+|\mathbf d|)
 \leq C(\|\phi\|_Y+|c|)\leq C\|f\|_Y.
$$

\smallskip
\emph{Difference quotients.}
Let $e_l$ be the $l$-th coordinate vector.
For $\boldsymbol\xi+he_l$ in the same cube, set
$$
 \delta_h u=u(\boldsymbol\xi+he_l)-u(\boldsymbol\xi),\qquad
 (\phi_h,c_h)=(\phi,c)(\boldsymbol\xi+he_l).
$$
Subtracting \eqref{red:linear} gives the problem at $\boldsymbol\xi$ for $(\delta_h\phi,\delta_h c)$ with data
\begin{align*}
 F_h&=p_\eps e^{\eps x}\delta_h(V^{q+\eps})\phi_h+(c_h)_l\delta_hZ_l,\\
 d_{j,h}&=-\int_0^\infty\phi_h\,\delta_hZ_j\dd x
 \quad\forall j\in\{1,\ldots,k\}.
\end{align*}
By \eqref{red:potential-localization} and \eqref{profile-bounds}--\eqref{profile:higher-derivatives}, along the segment we have, for $r=1,2$ and $x>0$,
$$
 p_\eps e^{\eps x}|\partial_l^r(V^{q+\eps})|\leq C,\qquad
 |\partial_l^r Z_l|=|\partial_l^{r+1}V_l|\leq CV_l\leq CW_{\bar{\boldsymbol\xi}}(x).
$$
The mean value theorem, Proposition~\ref{red:inverse} at the shifted centers and \eqref{red:augmented} give
$$
 \|\delta_h\phi\|_X+|\delta_h c|
 \leq C(\|F_h\|_Y+|\mathbf d_h|)\leq C|h|\|f\|_Y.
$$
Pointwise Taylor expansion for $x>0$ yields
$$
 \|p_\eps e^{\eps x}(\delta_h(V^{q+\eps})-h\partial_l(V^{q+\eps}))\|_\infty
 +\|\delta_hZ_l-h\partial_lZ_l\|_Y\leq Ch^2.
$$
For $z_h=z+\delta_h z$ we have
$$
 (\delta_h u)z_h-h(\partial_l u)z=(\delta_h u-h\partial_l u)z_h+h(\partial_l u)\delta_h z.
$$
Applying this identity to each product and Cauchy--Schwarz to the constraints gives
\begin{align*}
 \|F_h-hF\|_Y+|\mathbf d_h-h\mathbf d|
 &\leq Ch^2(\|\phi_h\|_Y+|c_h|)+C|h|(\|\delta_h\phi\|_Y+|\delta_h c|)\\
 &\leq Ch^2\|f\|_Y.
\end{align*}
By \eqref{red:augmented}, for $h\ne0$,
\begin{align*}
 \left\|\frac{\delta_h\phi}{h}-\dot\phi\right\|_X
 +\left|\frac{\delta_h c}{h}-\dot c\right|
 &\leq\frac{C}{|h|}(\|F_h-hF\|_Y+|\mathbf d_h-h\mathbf d|)\\
 &\leq C|h|\|f\|_Y.
\end{align*}
Taking the supremum over $\|f\|_Y\leq1$ gives locally uniform convergence of the difference quotients in $\mathcal L(Y,X\times\R^k)$.
For each fixed $h\ne0$, the coordinatewise Lipschitz estimate makes these quotients continuous in the centers.
Their limits are therefore continuous, which proves $C^1$ dependence with $(\partial_l\phi,\partial_l c)=(\dot\phi,\dot c)$.

For $C^1$ data the product rule adds the solution of \eqref{red:linear} with source $\partial_l f$.
By Proposition~\ref{red:inverse},
\[
 \|\partial_l\phi\|_X+|\partial_l c|
 \leq C\big(\|f\|_Y+\|\partial_l f\|_Y\big).
\qedhere
\]
\end{proof}

\subsection{Nonlinear correction}\label{sec:reduction}

For $x>0$, we define the residual at $V$ and the nonlinear remainder by
\begin{align*}
 R_\eps&=e^{\eps x}V^{p_\eps}+\lambda e^{-qx}V-\sum_{i=1}^k U_i^p,\\
 N_\eps(\phi)&=e^{\eps x}\big(|V+\phi|^{q+\eps}(V+\phi)-V^{p_\eps}
                -p_\eps V^{q+\eps}\phi\big).
\end{align*}
We extend both functions by zero to $(-\infty,0]$.
Since $LV=\sum_{i=1}^k U_i^p$ on $(0,\infty)$, we seek $(\phi,c)\in\HH_0\times\R^k$ with $\|\phi\|_*<\infty$ satisfying the following system in the weak sense.
\begin{equation}\label{red:nonlinear}
 \begin{aligned}
 L_\eps\phi&=R_\eps+N_\eps(\phi)+\sum_{i=1}^k c_iZ_i
             \quad\text{in }(0,\infty),\\
 \int_0^\infty\phi Z_j\dd x&=0\quad\forall j\in\{1,\ldots,k\}.
 \end{aligned}
\end{equation}
For $1\leq l\leq k$, \eqref{red:Zidentity} and $\partial_l V=-Z_l$ give
$$
 \begin{aligned}
 \partial_lR_\eps
 &=pU_l^qU_l'-(p_\eps e^{\eps x}V^{q+\eps}+\lambda e^{-qx})Z_l\\
 &=L_\eps Z_l\quad\text{in }(0,\infty).
 \end{aligned}
$$

\begin{lemma}[Nonlinear estimates]\label{red:nonlinear-estimates}
Set $q_0=\min\{p,2\}$.
With $\bar{\boldsymbol\xi}$ as in Proposition~\ref{red:derivative}, the map $(\boldsymbol\xi,\phi)\mapsto N_\eps(\phi)$ is $C^1$ from $\{|\boldsymbol\xi-\bar{\boldsymbol\xi}|_\infty<1\}\times L^\infty_{\bar{\boldsymbol\xi}}$ into $L^\infty_{\bar{\boldsymbol\xi}}$.

For $\|\phi\|_*\leq1$, $1\leq l\leq k$, and $Y=L^\infty_{\boldsymbol\xi}$ or $L^2(0,\infty)$,
\begin{align*}
 \|N_\eps(\phi)\|_Y+\|(\partial_lN_\eps)(\phi)\|_Y
 &\leq C\|\phi\|_*^{q_0-1}\|\phi\|_Y,\\
 \|D_\phi N_\eps(\phi)\|_{\mathcal L(Y)}
 &\leq C\|\phi\|_*^{q_0-1}.
\end{align*}
Here $\partial_l$ acts at fixed $\phi$.
The derivative $D_\phi N_\eps(\phi)$ in the weighted space extends to $L^2(0,\infty)$ by multiplication.
For every $C^1$ family $\boldsymbol\xi\mapsto\phi_{\boldsymbol\xi}\in L^\infty_{\bar{\boldsymbol\xi}}$ with $\|\phi_{\boldsymbol\xi}\|_*\leq1$ and each $1\leq l\leq k$,
\begin{equation}\label{red:N-total-derivative}
 \left\|\frac{\dd}{\dd\xi_l}N_\eps(\phi_{\boldsymbol\xi})\right\|_2
 \leq C\|\phi_{\boldsymbol\xi}\|_*^{q_0-1}
 \big(\|\phi_{\boldsymbol\xi}\|_2+\|\partial_l\phi_{\boldsymbol\xi}\|_2\big).
\end{equation}
\end{lemma}
\begin{proof}
Since $\eps<\sigma q/2$ and $\eps\xi_k=o(1)$, for every $x>0$,
$$
 e^{\eps x}W_{\boldsymbol\xi}^{q+\eps}
 \leq Ce^{\eps\xi_k}\sum_{i=1}^k
 e^{-[\sigma(q+\eps)-\eps]|x-\xi_i|}\leq C.
$$
As in the proof of Proposition~\ref{red:derivative}, $W_{\boldsymbol\xi}$ and $W_{\bar{\boldsymbol\xi}}$ are uniformly equivalent.

\smallskip
\emph{Variation in $\phi$.}
For $u,v$ in a bounded ball of $L^\infty_{\bar{\boldsymbol\xi}}$, subadditivity for $q+\eps\leq1$ and the mean value theorem otherwise give, after normalization by $W_{\boldsymbol\xi}$,
$$
 \frac{\big||u|^{q+\eps}-|v|^{q+\eps}\big|}{W_{\boldsymbol\xi}^{q+\eps}}
 \leq C\|u-v\|_*^{\min\{q+\eps,1\}}.
$$
Taking $u=V+\phi$ and $v=V+\psi$, we use $V\leq CW_{\boldsymbol\xi}$ and the weight bound to obtain
\begin{align*}
 m_\phi&:=p_\eps e^{\eps x}\big(|V+\phi|^{q+\eps}-V^{q+\eps}\big),\\
 \|m_\phi-m_\psi\|_\infty&\leq C\|\phi-\psi\|_*^{\min\{q+\eps,1\}}.
\end{align*}
Integrating along $\phi+th$ in a bounded ball yields
\begin{align*}
 |N_\eps(\phi+h)-N_\eps(\phi)-m_\phi h|
 &=|h|\left|\int_0^1(m_{\phi+th}-m_\phi)\dd t\right|\\
 &\leq C\|h\|_*^{\min\{q+\eps,1\}}|h|.
\end{align*}
Thus $D_\phi N_\eps(\phi)h=m_\phi h$ with weighted remainder $O(\|h\|_*^{\min\{p_\eps,2\}})$.
Since $m_0=N_\eps(0)=0$ and $q_0-1\leq\min\{q+\eps,1\}$, taking the segment from $0$ to $\phi$ gives
$$
 \sup_{0\leq t\leq1}\|m_{t\phi}\|_\infty\leq C\|\phi\|_*^{q_0-1}
 \quad\text{and}\quad |N_\eps(\phi)|\leq C\|\phi\|_*^{q_0-1}|\phi|
 \quad\text{for }\|\phi\|_*\leq1.
$$

\smallskip
\emph{Variation in the centers.}
Since $\partial_lV=-Z_l$, we have
$$
 \partial_l(V^{q+\eps})=-(q+\eps)V^{p_\eps-2}Z_l.
$$
Thus, at fixed $\phi$,
\begin{align*}
 (\partial_lN_\eps)(\phi)
 &=-m_\phi Z_l-p_\eps e^{\eps x}\partial_l(V^{q+\eps})\phi\\
 &=-p_\eps e^{\eps x}Z_l
 \big(|V+\phi|^{q+\eps}-V^{q+\eps}-(q+\eps)V^{p_\eps-2}\phi\big).
\end{align*}
On $|\phi|\leq V/2$, Taylor's formula on $[V/2,3V/2]$ and $|Z_l|\leq CV$ give
$$
 e^{-\eps x}|(\partial_lN_\eps)(\phi)|
 \leq C|Z_l|V^{p_\eps-3}|\phi|^2
 \leq CV^{p_\eps-2}|\phi|^2
 \leq CV^{p_\eps-q_0}|\phi|^{q_0}.
$$
On $|\phi|>V/2$, we use $V<2|\phi|$ to obtain
$$
 e^{-\eps x}|(\partial_lN_\eps)(\phi)|
 \leq C\big(V|V+\phi|^{q+\eps}+V^{p_\eps}+V^{q+\eps}|\phi|\big)
 \leq C|\phi|^{p_\eps}.
$$
In either case, for $\|\phi\|_*\leq1$,
\begin{align*}
 |(\partial_lN_\eps)(\phi)|
 &\leq Ce^{\eps x}(V+|\phi|)^{p_\eps-q_0}|\phi|^{q_0}\\
 &\leq Ce^{\eps x}W_{\boldsymbol\xi}^{q+\eps}\|\phi\|_*^{q_0-1}|\phi|
 \leq C\|\phi\|_*^{q_0-1}|\phi|.
\end{align*}
Taking norms gives both estimates in $Y$.

\smallskip
\emph{Joint continuity.}
As in the proof of Proposition~\ref{red:derivative}, \eqref{red:Zbounds} and \eqref{red:potential-localization} give
$$
 \frac{|\partial_j V|+|\partial_j Z_l|}{W_{\bar{\boldsymbol\xi}}}
 +p_\eps e^{\eps x}|\partial_j\partial_l(V^{q+\eps})|\leq C\quad\forall\,1\leq j,l\leq k.
$$
The mean value theorem and the power bound give joint continuity in $L^\infty(0,\infty)$ of
$$
 m_\phi\quad\text{and}\quad \frac{(\partial_lN_\eps)(\phi)}{W_{\bar{\boldsymbol\xi}}}
 =-\frac{m_\phi Z_l+p_\eps e^{\eps x}\partial_l(V^{q+\eps})\phi}{W_{\bar{\boldsymbol\xi}}}.
$$
Integrating in $\xi_l$ gives norm derivatives and joint $C^1$ regularity for the method of \cite[Proposition~3]{DDM2003}.
The $L^2(0,\infty)$ bounds yield \eqref{red:N-total-derivative} by the chain rule
\[
 \frac{\dd}{\dd\xi_l}N_\eps(\phi_{\boldsymbol\xi})
 =(\partial_lN_\eps)(\phi_{\boldsymbol\xi})+m_{\phi_{\boldsymbol\xi}}\partial_l\phi_{\boldsymbol\xi}.
\qedhere
\]
\end{proof}

\Needspace{8\baselineskip}
We use the weighted estimate for $R_\eps$ in the contraction argument of Theorem~\ref{red:correction} and the $L^2$ estimate to control the energy error in Proposition~\ref{red:energy-transfer}.

\begin{lemma}[Residual estimates]\label{red:residual}
For the centers \eqref{energy:common-centers} with the shifts $\varsigma_\eps$ of Theorem~\ref{thm:projected-energy}, set $q_\sigma=\min\{p-\sigma,2\}$.
We have uniformly on $\Q$
\begin{equation}\label{red:rho}
 \begin{gathered}
 \|R_\eps\|_*+\sum_{j=1}^k\|\partial_jR_\eps\|_*
 \leq C\rho_\eps,\\
 \rho_\eps=\eps(1+\xi_k)+e^{-q_\sigma\xi_1}
 +e^{-q_\sigma d/2}+\lambda e^{-\min\{q,1-\sigma\}\xi_1}\rightarrow0.
 \end{gathered}
\end{equation}
For each $\frac{1}{2}<\tau<\frac{q_0}{2}$, with $q_0$ as in Lemma~\ref{red:nonlinear-estimates}, we have
\begin{equation}\label{red:rho2}
 \begin{gathered}
 \|R_\eps\|_2+\sum_{j=1}^k\|\partial_jR_\eps\|_2
 \leq C_\tau\kappa_\eps,\\
 \kappa_\eps:=\eps^\tau+\lambda
 \begin{cases}
 e^{-\min\{q,1\}\xi_1}&\text{if }q\ne1,\\
 \sqrt{1+\xi_1}\,e^{-\xi_1}&\text{if }q=1.
 \end{cases}
 \end{gathered}
\end{equation}
We suppress the dependence of $\rho_\eps$ on $\xi_1,\xi_k,d$ and $\sigma$, and that of $\kappa_\eps$ on $\xi_1$ and $\tau$.
For $R_\eps-\lambda e^{-qx}V$, the estimate in \eqref{red:rho2} holds with $\eps^\tau$ in place of $\kappa_\eps$.
\end{lemma}
\begin{proof}
\addtolength{\abovedisplayskip}{0pt minus 0.7pt}
\addtolength{\belowdisplayskip}{0pt minus 0.7pt}
With $S=\sum_{i=1}^k U_i$, we write for $x>0$
$$
 R_\eps=(e^{\eps x}V^{p_\eps}-V^p)-(S^p-V^p)
 +\left(S^p-\sum_{i=1}^k U_i^p\right)+\lambda e^{-qx}V.
$$

\smallskip
\emph{Variation of the exponent.}
For $x>0$, \eqref{profile-bounds} gives
$$
 \sum_{j=1}^k|\partial_j V|\leq pV,\qquad
 e^xV\leq Ce^{\xi_k},\qquad V^q(1+|\log V|)\leq C.
$$
For $1\leq j\leq k$, integration in the exponent yields
\begin{align*}
 e^{\eps x}V^{p_\eps}-V^p
 &=\int_0^\eps e^{tx}V(x)^{p+t}\,[x+\log V(x)]\dd t,\\
 \partial_j(e^{\eps x}V^{p_\eps}-V^p)
 &=\partial_j V\int_0^\eps e^{tx}V^{q+t}
 \big[(p+t)(x+\log V(x))+1\big]\dd t.
\end{align*}
Since $(e^xV)^t\leq Ce^{\eps\xi_k}\leq C$ for $0\leq t\leq\eps$,
$$
 |e^{\eps x}V^{p_\eps}-V^p|+\sum_{j=1}^k|\partial_j(e^{\eps x}V^{p_\eps}-V^p)|
 \leq C\eps(1+x)V.
$$
Both norms are $O(\eps(1+\xi_k))$ since $\|W_{\boldsymbol\xi}\|_2\leq C$ and
$$
 (1+x)V\leq C\sum_{i=1}^k(1+\xi_k+|x-\xi_i|)e^{-|x-\xi_i|}
 \leq C(1+\xi_k)W_{\boldsymbol\xi}.
$$

\smallskip
\emph{Projection and interaction.}
We differentiate at fixed $x$.
By \eqref{profile-bounds},
$$
 \sum_{j=1}^k|\partial_jS|\leq S,\qquad
 \sum_{j=1}^k|\partial_j(S-V)|\leq S-V
 =-\sum_{i=1}^k\Pi_i\leq Ce^{-\xi_1-x}.
$$
For $1\leq j\leq k$,
$$
 \partial_j(S^p-V^p)=p(S^q-V^q)\partial_j S+pV^q\partial_j(S-V).
$$
Since $0<V\leq S$ and $|\partial_jU_j|\leq U_j$,
\begin{align*}
 \sum_{j=1}^k|\partial_j(S^p-V^p)|
 &\leq p\big[(S^q-V^q)S+V^q(S-V)\big]=p(S^p-V^p),\\
 \sum_{j=1}^k\bigg|\partial_j\bigg(S^p-\sum_{i=1}^k U_i^p\bigg)\bigg|
 &\leq p\sum_{j=1}^k(S^q-U_j^q)U_j
 =p\bigg(S^p-\sum_{i=1}^k U_i^p\bigg).
\end{align*}
As in Lemma~\ref{lem:interaction}, for $1\leq i\leq k$ set
$$
 D_i=\Big\{x>0\ \Big|\ |x-\xi_i|=\min_{1\leq j\leq k}|x-\xi_j|\Big\}.
$$
Since $U$ is even and decreasing on $(0,\infty)$, $S\leq kU_i$ on $D_i$.
Thus
\begin{align*}
 0\leq S^p-V^p&\leq pS^q(S-V)\leq Ce^{-\xi_1-x-q|x-\xi_i|},\\
 0\leq S^p-\sum_{j=1}^k U_j^p&\leq pS^q(S-U_i)
 \leq C\sum_{\substack{1\leq j\leq k\\j\ne i}}U_i^qU_j.
\end{align*}

\smallskip
\emph{Weighted estimate.}
For $x\in D_i$,
$$
 W_{\boldsymbol\xi}\geq e^{-\sigma|x-\xi_i|}\quad\text{and}\quad
 x+|x-\xi_i|\geq\xi_i.
$$
Using $q_\sigma-1=\min\{q-\sigma,1\}$, we obtain
\begin{align*}
 \frac{S^p-V^p}{W_{\boldsymbol\xi}}
 &\leq Ce^{-\xi_1-x-(q-\sigma)|x-\xi_i|}
 \leq Ce^{-q_\sigma\xi_1},\\
 \frac{e^{-qx}V}{W_{\boldsymbol\xi}}
 &\leq Ce^{-qx-(1-\sigma)|x-\xi_i|}
 \leq Ce^{-\min\{q,1-\sigma\}\xi_1}.
\end{align*}
For $k=1$ the interaction vanishes and $d=+\infty$.
For distinct indices $i,j$, set
$$
 y=\operatorname{sgn}(\xi_j-\xi_i)(x-\xi_i).
$$
Since $y\leq d_{ij}/2$ and $|x-\xi_j|=d_{ij}-y$ on $D_i$,
$$
 \frac{U_i^qU_j}{W_{\boldsymbol\xi}}
 \leq Ce^{-d_{ij}+y-(q-\sigma)|y|}
 \leq C\max\{e^{-d_{ij}},e^{-(p-\sigma)d_{ij}/2}\}
 \leq Ce^{-q_\sigma d/2}.
$$
This proves \eqref{red:rho}, with $\rho_\eps\to0$ by \eqref{red:mass} and \eqref{red:separation}.

\Needspace{14\baselineskip}
\smallskip
\emph{The $L^2$ estimate.}
On $D_i$, square the bounds for $e^{\xi_1}(S^p-V^p)$ and $e^{-qx}V$, using $V\leq S\leq kU_i$.
The two exponents take the same form under the following changes of variables.
$$
 \begin{aligned}
 2x+2q|x-\xi_i|&=|2\xi_i-z|+q|z| &&\quad\text{for }z=2(\xi_i-x),\\
 2|x-\xi_i|+2qx&=|2\xi_i-z|+q|z| &&\quad\text{for }z=2x.
 \end{aligned}
$$
Extending both integrals in $z$ to $\R$ and using the calculation preceding \eqref{red:convolution-decay} with $\beta=q$, we obtain
\begin{align*}
 e^{\xi_1}\|S^p-V^p\|_{L^2(0,\infty)}+\|e^{-qx}V\|_2
 &\leq C\left(\sum_{i=1}^k\int_\R e^{-|2\xi_i-z|-q|z|}\dd z\right)^{\frac{1}{2}}\\
 &\leq C
 \begin{cases}
 e^{-\min\{q,1\}\xi_1}&\text{if }q\ne1,\\
 \sqrt{1+\xi_1}\,e^{-\xi_1}&\text{if }q=1.
 \end{cases}
\end{align*}
Here $\xi_i\geq\xi_1$ and $(1+t)e^{-2t}$ decreases for $t\geq0$.
Since $q_0=1+\min\{q,1\}$, this yields $\|S^p-V^p\|_{L^2(0,\infty)}\leq C\sqrt{1+\xi_1}\,e^{-q_0\xi_1}$.
For $j\ne i$ the same coordinate $y$ gives
\begin{align*}
 \int_{D_i}U_i^{2q}U_j^2\dd x
 &\leq Ce^{-2d_{ij}}\int_{-\infty}^{\frac{d_{ij}}{2}}e^{2y-2q|y|}\dd y\\
 &\leq Ce^{-2d_{ij}}\left(\frac{1}{2p}
 +\int_0^{\frac{d_{ij}}{2}}e^{2(2-p)y}\dd y\right)
 \leq C(1+d_{ij})e^{-q_0d_{ij}}.
\end{align*}
By \eqref{energy:common-centers} and Theorem~\ref{thm:projected-energy},
$$
 \xi_k=O(\ell_\eps),\qquad e^{-d}\leq C\eps,\qquad
 e^{-2\xi_1}\leq C\eps\ell_\eps.
$$
In \textup{(Ct)}, $e^{-2\xi_1}=\eps\ell_\eps\Lambda_1^{-2}$.
Thus, using $d\leq d_{ij}\leq\xi_k$ for distinct centers, we bound the projection, the interaction, and their first derivatives in $L^2$ by
$$
 C\sqrt{1+\xi_k}\big(e^{-q_0\xi_1}+e^{-q_0d/2}\big)
 \leq C\ell_\eps^{\frac{1+q_0}{2}}\eps^{q_0/2}\leq C_\tau\eps^\tau.
$$
Since $\tau<\frac{q_0}{2}\leq1$, the exponent term and its first center derivatives are $O(\eps\ell_\eps)=o(\eps^\tau)$.
Hence
\begin{equation}\label{red:residual-without-mass}
 \|R_\eps-\lambda e^{-qx}V\|_2
 +\sum_{j=1}^k\|\partial_j(R_\eps-\lambda e^{-qx}V)\|_2
 \leq C_\tau\eps^\tau.
\end{equation}
The mass estimate and $\sum_{j=1}^k|\partial_jV|\leq pV$ give \eqref{red:rho2}.
\end{proof}

\Needspace{15\baselineskip}
\begin{theorem}[Projected correction]\label{red:correction}
Assume \eqref{red:mass} and \eqref{red:separation}, and fix $0<\sigma<\min\{1,\frac{q}{2}\}$.
For the centers \eqref{energy:common-centers} with any shift in Theorem~\ref{thm:projected-energy}, there exists $C_0>0$ such that, for all sufficiently small $\eps>0$, \eqref{red:nonlinear} has a unique solution $(\phi,c)$ with $\|\phi\|_*\leq C_0\rho_\eps$.
On an open neighborhood of each $\bar{\boldsymbol\xi}=\boldsymbol\xi(\boldsymbol\Lambda)$ with $\boldsymbol\Lambda\in\Q$, $\boldsymbol\xi\mapsto(\phi,c)$ is $C^1$ with values in $(\mathcal X_\eps\cap L^\infty_{\bar{\boldsymbol\xi}})\times\R^k$.
We have uniformly on $\Q$ for $\frac{1}{2}<\tau<\frac{q_0}{2}$
\begin{align}
 \|\phi\|_*+|c|+\sum_{l=1}^k\big(\|\partial_l\phi\|_*+|\partial_l c|\big)
 &\leq C\rho_\eps,\label{red:correction-star}\\
 \|\phi\|_{\HH}+|c|+\sum_{l=1}^k\big(\|\partial_l\phi\|_{\HH}+|\partial_l c|\big)
 &\leq C_\tau \kappa_\eps.\label{red:correction-energy}
\end{align}
\end{theorem}
\begin{proof}
We carry out the construction on $\mathcal Q_{\delta/2}$ and restrict it to $\Q$.
Indeed, by \eqref{energy:common-centers}, a perturbation $\boldsymbol\xi\mapsto\boldsymbol\xi+h$ replaces $\Lambda_1$ by $\Lambda_1e^{h_1}$ and $\Lambda_j$ by $\Lambda_je^{h_{j-1}-h_j}$ for $2\leq j\leq k$.
For $\boldsymbol\Lambda\in\Q$ and $|h|_\infty<\frac{1}{2}\log 2$, these parameters lie in the interior of the larger cube.

As in \cite[Proposition~3]{DDM2003}, we use contraction.
By Proposition~\ref{red:inverse}, \eqref{red:nonlinear} reduces to
$$
 \phi=T_\eps(\boldsymbol\xi)\big(R_\eps+N_\eps(\phi)\big).
$$
Set $r=C_0\rho_\eps$.
Choose $C_0$ large and then $\eps$ small, uniformly on $\mathcal Q_{\delta/2}$.
For every $v\in L^\infty_{\boldsymbol\xi}$ with $\|v\|_*\leq r$, Proposition~\ref{red:inverse} and Lemmas~\ref{red:nonlinear-estimates}--\ref{red:residual} give
\begin{align*}
 \|T_\eps(\boldsymbol\xi)\big(R_\eps+N_\eps(v)\big)\|_*
 &\leq C(\rho_\eps+r^{q_0})\\
 &=r\left(\frac{C}{C_0}+Cr^{q_0-1}\right)\leq\frac{3r}{4},\\
 \|T_\eps(\boldsymbol\xi)D_\phi N_\eps(v)\|_{\mathcal L(L^\infty_{\boldsymbol\xi})}
 &\leq Cr^{q_0-1}\leq\frac{1}{2}.
\end{align*}
For all $v,w$ in this closed convex ball, the mean value inequality gives
$$
 \|T_\eps(\boldsymbol\xi)\big(N_\eps(v)-N_\eps(w)\big)\|_*\leq\frac{1}{2}\|v-w\|_*.
$$
The unique fixed point $\phi\in\HH_0$ determines $c$ in \eqref{red:nonlinear} by Proposition~\ref{red:inverse}.

\smallskip
\emph{Dependence on the centers.}
Let $\boldsymbol\xi=\bar{\boldsymbol\xi}+h$ with $|h|_\infty<\frac{1}{2}\log 2$.
Since $\partial_lR_\eps=L_\eps Z_l$, integrating \eqref{red:mode-derivatives} gives
$$
 \|\partial_lR_\eps(\boldsymbol\xi)-\partial_lR_\eps(\bar{\boldsymbol\xi})\|_{L^\infty_{\bar{\boldsymbol\xi}}}
 \leq C|h|_\infty\quad\forall l\in\{1,\ldots,k\}.
$$
Thus, by Proposition~\ref{red:derivative} and Lemma~\ref{red:nonlinear-estimates},
$$
 (\boldsymbol\xi,v)\longmapsto
 v-T_\eps(\boldsymbol\xi)\big(R_\eps+N_\eps(v)\big)\in L^\infty_{\bar{\boldsymbol\xi}}
$$
is $C^1$ near $(\bar{\boldsymbol\xi},\phi)$, where $\phi$ is the fixed point at $\bar{\boldsymbol\xi}$.
By the Neumann series,
$$
 \left\|\left(\mathrm{Id}-T_\eps(\bar{\boldsymbol\xi})D_\phi N_\eps(\phi)\right)^{-1}
 \right\|_{\mathcal L(L^\infty_{\bar{\boldsymbol\xi}})}\leq 2.
$$
The implicit function theorem gives a $C^1$ branch $\phi(\boldsymbol\xi)$.
By the triangle inequality,
$$
 \limsup_{h\to0}\|\phi(\boldsymbol\xi)\|_*
 \leq\lim_{h\to0}e^{\sigma|h|_\infty}\|\phi(\boldsymbol\xi)\|_{L^\infty_{\bar{\boldsymbol\xi}}}
 =\|\phi\|_{L^\infty_{\bar{\boldsymbol\xi}}}\leq\frac{3}{4}r(\bar{\boldsymbol\xi})<r(\bar{\boldsymbol\xi}).
$$
Continuity of $r$ and uniqueness in the ball identify the branch with the fixed point.

\smallskip
\emph{Estimates.}
Set $f=R_\eps+N_\eps(\phi)$.
For $1\leq l\leq k$,
\begin{align*}
 \partial_l f&=\partial_lR_\eps+(\partial_lN_\eps)(\phi)
                 +D_\phi N_\eps(\phi)\partial_l\phi,\\
 \partial_l\phi&=(\partial_lT_\eps)f+T_\eps\partial_l f.
\end{align*}
Since $L^\infty_{\bar{\boldsymbol\xi}}\hookrightarrow L^2(0,\infty)$, $(\phi,c)$ is $C^1$ in $\HH_0\times\R^k$ by Proposition~\ref{red:derivative}.
Take
$$
 (X,Y)=(L^\infty_{\boldsymbol\xi},L^\infty_{\boldsymbol\xi})\quad\text{or}\quad (X,Y)=(\HH_0,L^2(0,\infty)).
$$
Propositions~\ref{red:inverse}--\ref{red:derivative} and Lemma~\ref{red:nonlinear-estimates}, in particular \eqref{red:N-total-derivative}, give
\begin{align*}
 &\|\phi\|_X+|c|+\|\partial_l\phi\|_X+|\partial_l c|\\
 &\qquad\leq C\big(\|f\|_Y+\|\partial_l f\|_Y\big)\\
 &\qquad\leq C\big(\|R_\eps\|_Y+\|\partial_lR_\eps\|_Y\big)
 +C\rho_\eps^{q_0-1}\big(\|\phi\|_Y+\|\partial_l\phi\|_Y\big).
\end{align*}
Since $\|v\|_2\leq A^{-\frac{1}{2}}\|v\|_{\HH}$ and $\rho_\eps^{q_0-1}=o(1)$, we absorb the last term.
Summing over $l$ and using \eqref{red:rho}--\eqref{red:rho2} gives \eqref{red:correction-star}--\eqref{red:correction-energy}.

Finally, the proof of Lemma~\ref{red:nonlinear-estimates} gives, for every $v\in L^\infty_{\bar{\boldsymbol\xi}}$,
$$
 \int_0^\infty e^{\eps x}|v|^{p_\eps+1}\dd x
 \leq\|e^{\eps x}W_{\bar{\boldsymbol\xi}}^{q+\eps}\|_\infty
 \|v\|_{L^\infty_{\bar{\boldsymbol\xi}}}^{q+\eps}\|v\|_2^2
 \leq C\|v\|_{L^\infty_{\bar{\boldsymbol\xi}}}^{p_\eps+1}.
$$
Thus $\boldsymbol\xi\mapsto\phi$ is $C^1$ in $\mathcal X_\eps$.
\end{proof}

\subsection{The reduced energy}
Let $(\phi,c)$ be as in Theorem~\ref{red:correction}.
Set
$$
 v=V+\phi,\qquad \mathcal F_\eps(\boldsymbol\xi)=E_\eps(v).
$$
For the centers \eqref{energy:common-centers} of Theorem~\ref{thm:projected-energy}, we write $\mathcal F_\eps(\boldsymbol\Lambda)=\mathcal F_\eps(\boldsymbol\xi(\boldsymbol\Lambda))$ and take gradients on $\Q$ with respect to $\boldsymbol\Lambda$.

\begin{proposition}\label{red:critical}
For all sufficiently small $\eps>0$,
$$
 \nabla_{\boldsymbol\Lambda}\mathcal F_\eps=0
 \quad\Leftrightarrow\quad \nabla_{\boldsymbol\xi}\mathcal F_\eps=0
 \quad\Leftrightarrow\quad c(\boldsymbol\xi)=0.
$$
In this case $\mathbb E^{-1}v$ is a bounded, positive radial weak solution of \mbox{\eqref{Main_equation}--\eqref{Main_equation2}}.
\end{proposition}
\begin{proof}
By \eqref{first-variation} and \eqref{red:nonlinear},
\begin{equation}\label{red:multiplier-functional}
 E_\eps'(v)(\psi)=\sum_{i=1}^k c_i\int_0^\infty Z_i\psi\dd x
 \qquad\forall\psi\in\mathcal X_\eps.
\end{equation}
By Lemma~\ref{lemmacotas} and Theorem~\ref{red:correction}, $\boldsymbol\xi\mapsto v$ is $C^1$ in $\mathcal X_\eps$.
Differentiating the constraints gives
$$
 \int_0^\infty Z_i\partial_l\phi\dd x
 =-\int_0^\infty\phi\,\partial_l Z_i\dd x
 =-\delta_{il}\int_0^\infty\phi\,\partial_l Z_l\dd x
 \quad\forall\,1\leq i,l\leq k.
$$
For $1\leq l\leq k$, $\partial_l V=-Z_l$ and \eqref{red:multiplier-functional} give
$$
 \partial_l\mathcal F_\eps
 =E_\eps'(v)(-Z_l+\partial_l\phi)
 =-\sum_{i=1}^k\mathsf G_{li}c_i-c_l\int_0^\infty\phi\,\partial_l Z_l\dd x.
$$
Fix $\frac{1}{2}<\tau<\frac{q_0}{2}$.
By \eqref{red:Zbounds} and \eqref{red:correction-energy}, uniformly on $\Q$,
$$
 \big|\nabla_{\boldsymbol\xi}\mathcal F_\eps+\mathsf Gc\big|
 \leq\|\phi\|_2\max_{1\leq l\leq k}\|\partial_l Z_l\|_2\,|c|
 \leq C_\tau \kappa_\eps|c|=o(1)|c|.
$$
Since $\mathsf G=\|U'\|_{L^2(\R)}^2\,\mathrm{Id}+o(1)$ by \eqref{red:gram}, $\nabla_{\boldsymbol\xi}\mathcal F_\eps=0$ if and only if $c=0$.
By \eqref{center-derivatives},
$$
 \nabla_{\boldsymbol\Lambda}\mathcal F_\eps
 =(D_{\boldsymbol\Lambda}\boldsymbol\xi)^{\mathsf T}\nabla_{\boldsymbol\xi}\mathcal F_\eps
 \quad\text{and}\quad
 \det D_{\boldsymbol\Lambda}\boldsymbol\xi=(-1)^{k-1}\prod_{j=1}^k\Lambda_j^{-1}\ne0.
$$

\smallskip
\emph{Nonnegativity.}
Assume $c=0$.
By truncation $v_-=\max\{-v,0\}\in\mathcal X_\eps$.
Since $V\geq0$, \eqref{red:correction-star} and the weight bound in the proof of Lemma~\ref{red:nonlinear-estimates} give
$$
 v_-\leq|\phi|\leq C\rho_\eps W_{\boldsymbol\xi}
 \quad\text{and}\quad
 \|e^{\eps x}v_-^{q+\eps}\|_\infty\leq C\rho_\eps^{q+\eps}=o(1).
$$
Testing with $-v_-$ and applying the weak comparison estimate \eqref{red:comparison-estimate} to $-v$ gives
\begin{align*}
 A\left(1-\frac{\lambda_*}{\lambda_1}\right)\|v_-\|_2^2
 &\leq\B_\lambda(v_-,v_-)\leq\B_\lambda(-v,v_-)\\
 &=\int_0^\infty e^{\eps x}v_-^{q+\eps}v_-^2\dd x
 \leq o(1)\|v_-\|_2^2.
\end{align*}
Thus $v\geq0$, and $v\not\equiv0$ since \eqref{profile-bounds}, \eqref{red:separation}, and \eqref{red:correction-star} yield
$$
 \|v(\xi_1+\cdot)-U\|_{L^\infty(-1,1)}
 \leq C\big(e^{-2\xi_1}+e^{-d}+\rho_\eps\big)=o(1).
$$

\smallskip
\emph{Boundedness at the origin.}
Since $E_\eps'(v)=0$, Propositions~\ref{prop:space-isomorphism} and~\ref{prop:energy} give \eqref{original-weak} for $u=\mathbb E^{-1}v$ in all of $B_1$.
In this step we fix $\eps$ and the centers and allow constants to depend on them.
For $x>0$, $|v(x)|\leq C W_{\boldsymbol\xi}(x)\leq Ck e^{\sigma\xi_k}e^{-\sigma x}$.
Set $a=\frac{\sigma q}{4}$.
By \eqref{weak-projection}, \eqref{red:nonlinear}, and $\eps<2a$,
\begin{gather*}
 Lv=F:=e^{\eps x}v^{p_\eps}+\lambda e^{-qx}v\quad\text{weakly on }(0,\infty),\\
 0\leq F\leq C\big(e^{-[(q+\eps)\sigma-\eps]x}+e^{-qx}\big)v
 \leq Ce^{-2ax}v\in L^2(0,\infty).
\end{gather*}
Extend $F$ by zero to $(-\infty,0]$.
By \eqref{red:Green-domination}, we can iterate the estimate following \eqref{red:convolution-decay} from $\beta=\sigma$.
Thus, by \eqref{Emden-Fowler},
$$
 v(x)=O(e^{-x})\quad\text{and}\quad
 \|u\|_{L^\infty(B_1)}=\|e^xv\|_{L^\infty(0,\infty)}<\infty.
$$

\smallskip
\emph{Positivity.}
As $g=u^{p_\eps}+\lambda u\in L^\infty(B_1)$, density gives \eqref{original-weak} on $\widetilde H_0^s(B_1)$.
For smooth $\widetilde g$, Bucur's formula \cite[Theorem~3.2]{Bucur} gives a continuous pointwise solution with datum $\widetilde g$.
It is also a viscosity solution and hence the weak solution by \cite[Remark~2.11]{RosOtonSerra}.
Applying \cite[Proposition~1.1]{RosOtonSerra} to the difference gives
$$
 \left\|u-\int_{B_1}G_0(\cdot,z)\widetilde g(z)\dd z\right\|_{C^s(\overline B_1)}
 \leq C\|g-\widetilde g\|_{L^\infty(B_1)}
 \quad\forall \widetilde g\in C^\infty(\overline B_1).
$$
Taking $\widetilde g=0$ gives $u\in C^s(\overline B_1)$, hence $g\in C(\overline B_1)$.
By \cite[Theorem~3.1]{Bucur},
$$
 0<G_0(y,z)\leq C|y-z|^{2s-N}\quad\forall y\ne z\text{ in }B_1\quad\text{and}\quad
 \sup_{y\in B_1}\|G_0(y,\cdot)\|_{L^1(B_1)}<\infty.
$$
Since $g\geq0$ and $g\not\equiv0$, uniform approximation by smooth data gives
\[
 u(y)=\int_{B_1}G_0(y,z)g(z)\dd z>0
 \qquad\forall y\in B_1.
\qedhere
\]
\end{proof}

\Needspace{16\baselineskip}
\begin{proposition}[Transfer of the expansion]\label{red:energy-transfer}
Fix $\frac{1}{2}<\tau<\frac{q_0}{2}$ and let $\kappa_\eps$ be as in Lemma~\ref{red:residual}.
For any shift in Theorem~\ref{thm:projected-energy} and any mass satisfying \eqref{red:mass},
\begin{equation}\label{red:energy-error}
 \|\mathcal F_\eps-E_\eps(V)\|_{C^1(\Q)}
 \leq C_\tau\sup_{\Q}\kappa_\eps^2.
\end{equation}
For the mass and shift paired in Theorem~\ref{thm:projected-energy} with $N\geq4s$, the error is $o(\eps)$, so $\mathcal F_\eps$ satisfies \eqref{energy:unified-expansion}.
In \textup{(L)}, for fixed $\lambda\in[0,\lambda_1)$, the bound is $O(\eps)$.
Theorem~\ref{thm:robin-energy} gives the corrected coefficient of $\Lambda_1^{-2}$.
\end{proposition}
\Needspace{20\baselineskip}
\begin{proof}
Following the comparison in \cite[Lemma~4, (4.3)]{DDM2003}, we integrate \eqref{first-variation} along $V+\theta\phi$, $0\leq\theta\leq1$.
By \eqref{weak-projection}, $E_\eps'(V)(\phi)=-\int_0^\infty R_\eps\phi\dd x$.
Using the definition of $N_\eps$ and $\int_0^1\theta\dd\theta=\frac{1}{2}$, we obtain
\begin{equation}\label{red:energy-identity}
 \begin{aligned}
 \mathcal F_\eps-E_\eps(V)
 &=-\int_0^\infty R_\eps\phi\dd x+\frac{1}{2}\B_\lambda(\phi,\phi)\\
 &\quad-\frac{1}{2}\int_0^\infty p_\eps e^{\eps x}V^{q+\eps}\phi^2\dd x
 -\int_0^1\int_0^\infty N_\eps(\theta\phi)\phi\dd x\dd\theta.
 \end{aligned}
\end{equation}

By \eqref{center-derivatives}, \eqref{red:potential-localization}, \eqref{red:rho2}, and \eqref{red:correction-energy},
\begin{align*}
 &\|\phi\|_{C^1(\Q;\HH_0)}+\|R_\eps\|_{C^1(\Q;L^2(0,\infty))}\\
 &\qquad+\|p_\eps e^{\eps x}V^{q+\eps}\phi\|_{C^1(\Q;L^2(0,\infty))}
 \leq C_\tau\sup_{\Q}\kappa_\eps.
\end{align*}
Since $\|\theta\phi\|_*\leq C\rho_\eps=o(1)$ by \eqref{red:correction-star}, Lemma~\ref{red:nonlinear-estimates} and \eqref{red:N-total-derivative} give, for $1\leq l\leq k$,
\begin{align*}
 \sup_{0\leq\theta\leq1}\left(\|N_\eps(\theta\phi)\|_2+
 \left\|\frac{\dd}{\dd\xi_l}N_\eps(\theta\phi)\right\|_2\right)
 &\leq C\rho_\eps^{q_0-1}\big(\|\phi\|_2+\|\partial_{\xi_l}\phi\|_2\big)\\
 &\leq C_\tau\rho_\eps^{q_0-1}\kappa_\eps.
\end{align*}
This uniform bound allows differentiation under the $\theta$-integral.
Applying the product rule and Cauchy--Schwarz at each $\boldsymbol\Lambda$ and using \eqref{center-derivatives} and \eqref{red:correction-energy}, we obtain
\begin{equation}\label{red:energy-remainder}
 \left\|\int_0^1\int_0^\infty N_\eps(\theta\phi)\phi\dd x\dd\theta
 \right\|_{C^1(\Q)}
 \leq C_\tau\sup_{\Q}\big(\rho_\eps^{q_0-1}\kappa_\eps^2\big).
\end{equation}
By continuity of the $L^2(0,\infty)$ pairing and $\B_\lambda$, each of the first three terms in \eqref{red:energy-identity} is bounded in $C^1(\Q)$ by $C_\tau\sup_{\Q}\kappa_\eps^2$.
This and \eqref{red:energy-remainder} give \eqref{red:energy-error} since $\sup_{\Q}\rho_\eps=o(1)$.

\smallskip
\emph{Mass term.}
Since $2\tau>1$, $\eps^{2\tau-1}=o(\ell_\eps^{-2})$.
For $N\geq4s$, we use $e^{-\xi_1}=\Lambda_1^{-1}e^{-\varsigma_\eps}$ in \eqref{red:rho2}.
The mass and shift pairs in Theorem~\ref{thm:projected-energy} give, uniformly on $\Q$,
$$
 \frac{\kappa_\eps^2}{\eps}\leq 2\eps^{2\tau-1}+C
 \begin{cases}
 \eps &\text{in (Hv) and (Hf) for }0<q<1,\\
 \eps\ell_\eps &\text{in (Hv) and (Hf) for }q=1,\\
 \eps^{2-q}&\text{in (Hv) for }1<q<2,\\
 \eps^{\frac{2-q}{q}}&\text{in (Hf) for }1<q<2,\\
 \ell_\eps^{-2}&\text{in (Cv)},\\
 \ell_\eps^{-1}&\text{in (Cf) and (Ct)}.
 \end{cases}
$$
For $q=1$, (Hv) and (Hf) give $\lambda^2e^{-2\xi_1}=O(\eps^2)$ and $\xi_1=O(\ell_\eps)$ uniformly on $\Q$.
In \textup{(Ct)}, $e^{-2\xi_1}=\eps\ell_\eps\Lambda_1^{-2}$ and $\lambda=O(\ell_\eps^{-1})$.
Hence the left-hand side of \eqref{red:energy-error} is $o(\eps)$.
More precisely, it is $O(\eps/\ell_\eps^2)$ in \textup{(Cv)} and $O(\eps/\ell_\eps)$ in \textup{(Cf)} and \textup{(Ct)}.

In \textup{(L)}, $q>2$ and $e^{-\xi_1}=\frac{\sqrt{\eps}}{\Lambda_1}$, so
$$
 \frac{\kappa_\eps^2}{\eps}
 =\left(\eps^{\tau-\frac{1}{2}}+\frac{\lambda}{\Lambda_1}\right)^2.
$$
Thus \eqref{red:energy-error} gives an $o(\eps)$ bound at $\lambda=0$ and an $O(\eps)$ bound for fixed $\lambda>0$.
See \eqref{robin:energy-difference} for the leading term.
\end{proof}

\Needspace{16\baselineskip}
\section{The corrected coefficient when \texorpdfstring{$2s<N<4s$}{2s < N < 4s}}\label{sec:robin}

Assume $2s<N<4s$ and $0\leq\lambda<\lambda_1$.
Then $q>2$.
For the centers \eqref{xi} in case \textup{(L)} of Theorem~\ref{thm:projected-energy}, set
$$
 \vartheta_\eps:=e^{-\xi_1}=\mu_1^b=\frac{\sqrt\eps}{\Lambda_1}.
$$
By Theorem~\ref{red:correction}, $\|\phi\|_{\HH}=O(\vartheta_\eps)$.
Theorem~\ref{thm:robin-energy} sharpens the $O(\eps)$ bound in Proposition~\ref{red:energy-transfer}.
Up to $o_{C^1(\Q)}(\eps)$, passing from $E_\eps(V)$ to $\mathcal F_\eps$ changes only the coefficient of $\eps\Lambda_1^{-2}$, from $a_4-\lambda d_{N,s}$ to $\frac{a_3}{2\gamma_{N,s}}g_\lambda(0)$.
By \eqref{robin:energy-difference}, the correction strictly lowers this coefficient for each fixed $\lambda>0$.

We keep $P$ and the modes of Section~\ref{sec:linear} in all six regimes.
The limit of $\frac{\phi}{\vartheta_\eps}$ recovers the Robin term of the projection with mass.
For the local projection in dimension three, see \cite[(2.1)--(2.2)]{DDM2004}.
For fixed $N,s$ and $\lambda_*<\lambda_1$, estimates as $\eps\downarrow0$ are uniform for $0\leq\lambda\leq\lambda_*$.

\subsection{The Robin value and its minimum}\label{sec:robin-minimum}

In the three-dimensional ball the local Robin value at the origin is $\frac{\sqrt\lambda\cot\sqrt\lambda}{4\pi}$ for $0<\lambda<\lambda_1^{\rm loc}$.
It vanishes at $\frac{\lambda_1^{\rm loc}}{4}$.
For the local Green and Robin functions, see \cite{Rey1990,Druet,FrankKoenigKovarik2021}.
In the fractional problem we locate the zero by a resolvent identity.

In this subsection, $(-\Delta)^s$ denotes the integral fractional Laplacian on $B_1$ with zero exterior condition and form domain $\widetilde H_0^s(B_1)$.
By the spectral theorem,
$$
 \mathscr R_\lambda:=\big((-\Delta)^s-\lambda\big)^{-1}
 =\int_0^\infty e^{\lambda t}e^{-t(-\Delta)^s}\dd t
 \quad\text{in }\mathcal L(L^2(B_1))
 \quad\forall\,0\leq\lambda<\lambda_1.
$$
The heat kernel $p_{B_1}$ of $(-\Delta)^s$ is the symmetric, jointly continuous transition density of the isotropic $2s$-stable process killed upon leaving $B_1$ \cite[p.~1308]{ChenKimSong2010}.
By \cite[Theorem~1.1(i)--(ii)]{ChenKimSong2010}, for $y,z\in B_1$,
$$
 0\leq p_{B_1}(t,y,z)\leq C
 \begin{cases}
 \min\{t^{-\frac{N}{2s}},\,t|y-z|^{-N-2s}\}
       &\text{if }0<t\leq1,\\
 e^{-\lambda_1 t}&\text{if }t>1,
 \end{cases}
$$
with the first bound $Ct^{-\frac{N}{2s}}$ on the diagonal.
Thus $\mathscr R_\lambda$ has the continuous off-diagonal kernel
$$
 G_\lambda(y,z)=\int_0^\infty e^{\lambda t}p_{B_1}(t,y,z)\dd t
 \qquad\forall y,z\in B_1,\ y\ne z.
$$
For $0\leq\lambda\leq\lambda_*<\lambda_1$,
$$
 0\leq(e^{\lambda t}-1)p_{B_1}(t,y,z)\leq C
 \begin{cases}
 t^{1-\frac{N}{2s}}&\text{if }0<t\leq1,\\
 e^{-(\lambda_1-\lambda_*)t}&\text{if }t>1.
 \end{cases}
$$
Since $1-\frac{N}{2s}>-1$, dominated convergence extends $G_\lambda-G_0$ to a continuous function on $B_1\times B_1$, uniformly bounded for $0\leq\lambda\leq\lambda_*$, given by
$$
 \mathcal C_\lambda(y,z)
 :=\int_0^\infty(e^{\lambda t}-1)p_{B_1}(t,y,z)\dd t .
$$
By Tonelli's theorem and the semigroup property, for all $y,z\in B_1$,
\begin{align*}
 \lambda\int_{B_1}G_0(y,w)G_\lambda(w,z)\dd w
 &=\lambda\int_0^\infty\int_0^\infty
       e^{\lambda v}p_{B_1}(u+v,y,z)\dd v\dd u\\
 &=\int_0^\infty p_{B_1}(t,y,z)
       \left(\int_0^t\lambda e^{\lambda v}\dd v\right)\dd t
 =\mathcal C_\lambda(y,z).
\end{align*}
The same formula holds with $G_0$ and $G_\lambda$ interchanged by symmetry.

We next identify $G_0$ with Bucur's kernel.
For $f\in C_c^\infty(B_1)$, the pointwise solution in \cite[Theorem~3.2]{Bucur} is also a viscosity solution, hence equals $\mathscr R_0 f$ by \cite[Remark~2.11]{RosOtonSerra}.
Take $f$ to be a mollifier centered at $z$ and test the two representations against a mollifier centered at $y\ne z$.
Letting both radii tend to zero gives equality of the kernels by off-diagonal continuity.

By \cite[(1.16) and Theorem~3.1]{Bucur}, $0<G_0(y,z)\leq\Phi(y-z)=\gamma_{N,s}|y-z|^{-2b}$ for distinct $y,z\in B_1$.
Since $\mathcal C_\lambda$ is uniformly bounded, the columns $G_\lambda(\cdot,z)$ are bounded in $L^2(B_1)$ uniformly in $z\in B_1$ and $0\leq\lambda\leq\lambda_*$, as
$$
 \int_{B_1}|y-z|^{-4b}\dd y
 \leq\omega_{N-1}\int_0^2 r^{4s-N-1}\dd r<\infty.
$$
Thus the kernel identity with $G_0$ and $G_\lambda$ interchanged gives
$$
 G_\lambda(\cdot,z)=G_0(\cdot,z)+\lambda\mathscr R_\lambda G_0(\cdot,z)
 \quad\text{in }L^2(B_1)\quad\forall z\in B_1.
$$

At the origin the zero-mass projection gives
$$
 G(y):=G_0(y,0)=\gamma_{N,s}(|y|^{-2b}-h(y))
 \quad\forall y\in B_1\setminus\{0\},
 \qquad g_0(0)=\gamma_{N,s}h(0).
$$
In particular, $\|G\|_{L^2(B_1)}^2\leq\frac{\omega_{N-1}\gamma_{N,s}^2}{4s-N}$.
Taking $z=0$ in the column identity and letting $y\to0$ in $H_\lambda(y,0)=H_0(y,0)-\mathcal C_\lambda(y,0)$, respectively, we obtain
\begin{equation}\label{robin:definition}
 G_\lambda(\cdot,0)=G+\lambda\mathscr R_\lambda G
 \quad\text{and}\quad
 g_\lambda(0)=g_0(0)-\mathcal C_\lambda(0,0).
\end{equation}

\Needspace{6\baselineskip}
\begin{lemma}\label{lem:robin-resolvent}
\leavevmode
\begin{enumerate}
\item[\textup{(i)}] For every $0\leq\lambda<\lambda_1$,
\begin{align}
 g_\lambda(0)
 &=g_0(0)-\lambda\|G\|_2^2-\lambda^2
        \langle G,\mathscr R_\lambda G\rangle_{L^2(B_1)},\label{robin:exact}\\
 \frac{\dd}{\dd\lambda}g_\lambda(0)
 &=-\|G_\lambda(\cdot,0)\|_2^2<0.\notag
\end{align}
\item[\textup{(ii)}] The function $\lambda\mapsto g_\lambda(0)$ has a unique zero $\lambda_{\rm crit}\in(0,\lambda_1)$ and
\begin{equation}\label{robin:threshold}
 \lambda_{\rm crit}<\lambda_{\rm lin}=\frac{g_0(0)}{\|G\|_2^2}
          =\frac{a_4}{d_{N,s}}.
\end{equation}
\item[\textup{(iii)}] More precisely,
\begin{equation}\label{robin:threshold-interval}
 \frac{\lambda_1\lambda_{\rm lin}}{\lambda_1+\lambda_{\rm lin}}
 \leq\lambda_{\rm crit}<\min\{\lambda_{\rm lin},\lambda_1\}.
\end{equation}
\end{enumerate}
\end{lemma}

\begin{proof}\leavevmode
\begin{enumerate}
\item[\textup{(i)}] Evaluating the kernel identity at $(0,0)$ and using \eqref{robin:definition}, we get
\begin{align*}
 g_0(0)-g_\lambda(0)
 &=\mathcal C_\lambda(0,0)
 =\lambda\langle G,G_\lambda(\cdot,0)\rangle_{L^2(B_1)}\\
 &=\lambda\|G\|_2^2+\lambda^2\langle G,\mathscr R_\lambda G\rangle_{L^2(B_1)}.
\end{align*}
In a real orthonormal eigenbasis $(e_n)_{n\geq1}$ of $(-\Delta)^s$ in $L^2(B_1)$, with eigenvalues $\lambda_1\leq\lambda_2\leq\cdots$, \eqref{robin:definition} and \eqref{robin:exact} give
\begin{equation}\label{robin:spectral}
 \begin{aligned}
 g_\lambda(0)&=g_0(0)-\sum_{n=1}^\infty
 \frac{\lambda\lambda_n}{\lambda_n-\lambda}\langle G,e_n\rangle^2,\\
 G_\lambda(\cdot,0)&=\sum_{n=1}^\infty
 \frac{\lambda_n}{\lambda_n-\lambda}\langle G,e_n\rangle e_n
 \quad\text{in }L^2(B_1).
 \end{aligned}
\end{equation}
For $0\leq\lambda\leq\lambda_*<\lambda_1$ and $n\geq1$,
$$
 \frac{\dd}{\dd\lambda}
 \left(\frac{\lambda\lambda_n}{\lambda_n-\lambda}\right)
 =\frac{\lambda_n^2}{(\lambda_n-\lambda)^2}
 \leq\left(\frac{\lambda_1}{\lambda_1-\lambda_*}\right)^2 .
$$
Since $\sum_{n=1}^\infty\langle G,e_n\rangle^2=\|G\|_2^2$, termwise differentiation and Parseval's identity give
$$
 \frac{\dd}{\dd\lambda}g_\lambda(0)
 =-\sum_{n=1}^\infty\frac{\lambda_n^2\langle G,e_n\rangle^2}
 {(\lambda_n-\lambda)^2}
 =-\|G_\lambda(\cdot,0)\|_2^2<0.
$$

\item[\textup{(ii)}] Choose $e_1\geq0$ \cite[Proposition~9(b)]{ServadeiValdinociVariational}.
Since $G>0$ almost everywhere, $\langle G,e_1\rangle>0$.
By \eqref{robin:spectral},
$$
 g_\lambda(0)\leq g_0(0)
 -\frac{\lambda\lambda_1}{\lambda_1-\lambda}\langle G,e_1\rangle^2
 \rightarrow-\infty\quad\text{as }\lambda\uparrow\lambda_1.
$$
Thus \textup{(i)} and $g_0(0)>0$ give a unique zero $\lambda_{\rm crit}\in(0,\lambda_1)$.
To identify the quotient, set $r=e^{-\frac{x}{b}}$.
By \eqref{low-mass-constant},
$$
 G(r)=\gamma_{N,s}e^xG_*(x)
 \quad\text{and}\quad r^Ne^{2x}=e^{-qx}.
$$
Hence
$$
 \|G\|_2^2=\omega_{N-1}\int_0^1 r^{N-1}G(r)^2\dd r
 =\frac{\omega_{N-1}\gamma_{N,s}^2}{b}
 \int_0^\infty e^{-qx}G_*(x)^2\dd x.
$$
Using \eqref{low-mass-constant} and \eqref{a3-closed}, we obtain
\begin{equation}\label{robin:normalization}
 d_{N,s}=\frac{a_3}{2\gamma_{N,s}}\|G\|_2^2
 \quad\text{and}\quad
 a_4=\frac{a_3}{2}h(0)=\frac{a_3}{2\gamma_{N,s}}g_0(0).
\end{equation}
Hence $\lambda_{\rm lin}=a_4/d_{N,s}$.
Since $G\ne0$ and $\mathscr R_{\lambda_{\rm crit}}e_n=(\lambda_n-\lambda_{\rm crit})^{-1}e_n$, \eqref{robin:exact} at $\lambda_{\rm crit}$ gives
$$
 0<\lambda_{\rm lin}-\lambda_{\rm crit}
 =\lambda_{\rm crit}^2
 \frac{\langle G,\mathscr R_{\lambda_{\rm crit}}G\rangle}{\|G\|_2^2}
 \leq\frac{\lambda_{\rm crit}^2}{\lambda_1-\lambda_{\rm crit}}.
$$

\item[\textup{(iii)}] By \textup{(ii)}, $\lambda_{\rm crit}<\min\{\lambda_{\rm lin},\lambda_1\}$.
For the lower bound,
\[
 \lambda_{\rm lin}\leq\lambda_{\rm crit}+\frac{\lambda_{\rm crit}^2}{\lambda_1-\lambda_{\rm crit}}
 =\frac{\lambda_1\lambda_{\rm crit}}
 {\lambda_1-\lambda_{\rm crit}}
 \quad\Rightarrow\quad
 \frac{\lambda_1\lambda_{\rm lin}}{\lambda_1+\lambda_{\rm lin}}
 \leq\lambda_{\rm crit}.
\qedhere
\]
\end{enumerate}
\end{proof}

For a general pole, $g_\lambda(z)=g_0(z)-\mathcal C_\lambda(z,z)$ once $H_0$ is extended to the diagonal.
For the gradient of $g_0$, see \cite{DjitteSueur2026}.

\begin{proposition}[The minimum is at the center]\label{prop:robin-center}
If $2s<N<4s$ and $0\leq\lambda<\lambda_1$, then
$$
 g_\lambda(z)-g_\lambda(0)
 \geq g_0(0)\big((1-|z|^2)^{-2b}-1\big)
 \qquad\forall z\in B_1.
$$
In particular, $g_\lambda$ attains its minimum only at the origin.
\end{proposition}

\begin{proof}
For distinct $y,z\in B_1$, Bucur's formula \cite[Theorems~3.1 and~3.3]{Bucur} gives
$$
 G_0(y,z)=\frac{\Gamma(\frac{N}{2})|y-z|^{-2b}}
 {4^s\pi^{\frac{N}{2}}\Gamma(s)^2}
 \int_0^{\mathfrak r(y,z)}\frac{t^{s-1}}{(1+t)^{\frac{N}{2}}}\dd t,
 \qquad
 \mathfrak r(y,z)=\frac{(1-|y|^2)(1-|z|^2)}{|y-z|^2}.
$$
The full integral is $\mathrm B(b,s)=\frac{\Gamma(b)\Gamma(s)}{\Gamma(\frac{N}{2})}$, so replacing $\mathfrak r$ by $\infty$ gives $\Phi(y-z)$.
Fix $z_0\in B_1$.
As $(y,z)\to(z_0,z_0)$ with $y\ne z$, $\mathfrak r(y,z)\to\infty$ and
\begin{align*}
 \int_{\mathfrak r}^\infty\frac{t^{s-1}}{(1+t)^{\frac{N}{2}}}\dd t
 &=\int_{\mathfrak r}^\infty t^{-1-b}
     \left(1+\frac{1}{t}\right)^{-\frac{N}{2}}\dd t
 =\frac{\mathfrak r^{-b}}{b}(1+o(1)),\\
 |y-z|^{-2b}\mathfrak r^{-b}
 &=\big((1-|y|^2)(1-|z|^2)\big)^{-b}.
\end{align*}
Thus $H_0$ extends continuously to the diagonal and
\begin{equation}\label{robin:zero-mass-function}
 g_0(z)=\frac{\Gamma(\frac{N}{2})}{b\,4^s\pi^{\frac{N}{2}}\Gamma(s)^2}
 (1-|z|^2)^{-2b}=g_0(0)(1-|z|^2)^{-2b}.
\end{equation}

For $\lambda\geq0$ in the stated range,
$$
 g_\lambda(z)=g_0(z)-
 \int_0^\infty(e^{\lambda t}-1)p_{B_1}(t,z,z)\dd t
 \qquad\forall z\in B_1.
$$
We apply the two-point comparison of Ba\~nuelos--M\'endez-Hern\'andez \cite[(5.11)]{BanuelosMendezHernandez2010} with zero potential.
The ball is its own symmetrization.
So is the process, since its L\'evy density is radially decreasing.
The free and killed transition densities are continuous.
Hence
\begin{equation}\label{robin:heat-diagonal}
 p_{B_1}(t,z,z)\leq p_{B_1}(t,0,0)
 \qquad\forall t>0,\ z\in B_1.
\end{equation}
This comparison uses the rearrangement inequality of \cite{BrascampLiebLuttinger}.
For survival probabilities see \cite[Section~3]{BanuelosLatalaMendez}.

By \eqref{robin:zero-mass-function} and \eqref{robin:heat-diagonal},
\begin{align*}
 g_\lambda(z)-g_\lambda(0)
 &=g_0(z)-g_0(0)\\
 &\quad+\int_0^\infty(e^{\lambda t}-1)
       \big(p_{B_1}(t,0,0)-p_{B_1}(t,z,z)\big)\dd t\\
 &\geq g_0(0)\big((1-|z|^2)^{-2b}-1\big).
\end{align*}
The last expression is positive for $z\ne0$.
\end{proof}

\paragraph{The linearized and Robin thresholds near the endpoints.}
Fix $N\in\{1,2,3\}$ and let $s\downarrow\frac{N}{4}$.
Since $0\leq h\leq1$,
$$
 \begin{aligned}
 \frac{\|G\|_2^2}{\omega_{N-1}\gamma_{N,s}^2}
 &=\int_0^1\big(r^{4s-N-1}-2r^{2s-1}h(r)+r^{N-1}h(r)^2\big)\dd r\\
 &=\frac{1}{4s-N}+O(1).
 \end{aligned}
$$
By \eqref{robin:zero-mass-function}, $g_0(0)$ stays bounded, while $\gamma_{N,s}$ stays bounded away from zero.
Hence $\lambda_{\rm lin}\to0$.
For $u\in\widetilde H_0^s(B_1)$, the two cross terms in \eqref{original-bilinear} between $B_1$ and $B_3\setminus B_2$ give $\mathcal E_s(u,u)\geq c\|u\|_2^2$ uniformly as $s\downarrow N/4$, since $u=0$ a.e. on the annulus, $|y-z|\leq4$ and $C_{N,s}$ has a positive limit.
Thus $\lambda_1\geq c>0$ by Rayleigh's principle.
By \eqref{robin:threshold-interval},
$$
 \frac{\lambda_1}{\lambda_1+\lambda_{\rm lin}}
 \leq\frac{\lambda_{\rm crit}}{\lambda_{\rm lin}}<1,
 \qquad
 \frac{\lambda_{\rm crit}}{\lambda_{\rm lin}}\rightarrow1
 \quad\text{and}\quad
 0<\frac{\lambda_{\rm crit}}{\lambda_1}
 <\frac{\lambda_{\rm lin}}{\lambda_1}\rightarrow0.
$$

\Needspace{13\baselineskip}
For $N=3$ and $s$ just above $\frac{3}{4}$,
$$
 0<\lambda_{\rm crit}<\lambda_{\rm lin}
 <\min\left\{\lambda_1,\frac{\lambda_1^{\rm loc}}{4}\right\}.
$$
At $\lambda=\lambda_{\rm lin}$, the coefficients of $t^2$ in Theorems~\ref{thm:projected-energy} and~\ref{thm:robin-energy}, respectively, satisfy
$$
 a_4-\lambda_{\rm lin}d_{N,s}=0
 \qquad\text{and}\qquad
 \frac{a_3}{2\gamma_{N,s}}g_{\lambda_{\rm lin}}(0)<0.
$$
Since $t=\Lambda_1^{-1}$, the correction alone supplies the quadratic term that selects the outer scale.
At this mass the local problem has no positive classical solution for any exponent at least $5$ (see Section~\ref{sec:introduction}).

Now fix $N\in\{1,2\}$ and $\frac{N}{4}<s_0\leq s<\frac{N}{2}$.
By \eqref{robin:zero-mass-function}, $b\,g_0(0)\simeq1$ uniformly in $s$.
For $0<r=|y|<1$, using $r^2t\leq1-r^2<1$ in Bucur's formula gives
\begin{align*}
 0<G(y)&=b\,g_0(0)r^{2s_0-N}\int_0^{r^{-2}-1}
 \frac{(r^2t)^{s-s_0}t^{s_0-1}}{(1+t)^{\frac{N}{2}}}\dd t
 \leq Cr^{2s_0-N}\mathrm B\left(s_0,\frac{N}{2}-s_0\right),\\
 \|G\|_{L^2(B_1)}^2&\leq C\int_0^1r^{4s_0-N-1}\dd r<\infty,\quad\text{so}\quad
 \lambda_{\rm lin}=\frac{g_0(0)}{\|G\|_{L^2(B_1)}^2}\rightarrow\infty
 \quad\text{as }s\uparrow\frac{N}{2}.
\end{align*}
For fixed $u\in C_c^\infty(B_1)$ with $\|u\|_2=1$, Rayleigh's principle and Plancherel's identity give $\lambda_1\leq\mathcal E_s(u,u)\leq1+\|\nabla u\|_2^2$ uniformly in $s$, since $|\zeta|^{2s}\leq1+|\zeta|^2$ for all $\zeta\in\R^N$.
Thus $\lambda_{\rm lin}>\lambda_1$ near this endpoint and \eqref{robin:threshold-interval} gives
$$
 \frac{\lambda_{\rm lin}}{\lambda_1+\lambda_{\rm lin}}
 \leq\frac{\lambda_{\rm crit}}{\lambda_1}<1,
 \qquad \frac{\lambda_{\rm crit}}{\lambda_1}\rightarrow1.
$$
Thus $a_4-\lambda d_{N,s}>0$ on $[0,\lambda_1)$ and
$$
 a_4-\lambda d_{N,s}>0>\frac{a_3}{2\gamma_{N,s}}g_\lambda(0)
 \qquad\forall\lambda\in(\lambda_{\rm crit},\lambda_1).
$$

\begin{corollary}[The critical variational threshold]\label{cor:robin-BN}
Let $0\leq\lambda<\lambda_1$ and let $S_\lambda$ be as in \eqref{intro:quotient}.
Then $S_0=S_{N,s}$, the sharp Sobolev constant on $\R^N$, and
$$
 S_\lambda<S_0
 \quad\Leftrightarrow\quad S_\lambda\text{ is attained}
 \quad\Leftrightarrow\quad \lambda_{\rm crit}<\lambda<\lambda_1.
$$
\end{corollary}

\begin{proof}
Zero extension gives $S_0\geq S_{N,s}$.
For every $0\ne v\in C_c^\infty(\R^N)$, the dilation $v_\mu(y)=\mu^{-b}v\left(\frac{y}{\mu}\right)$ preserves both the energy and the $L^{2_s^*}(\R^N)$-norm.
Since $v_\mu\in C_c^\infty(B_1)$ for all sufficiently small $\mu>0$, density in $\mathcal D^{s,2}(\R^N)$ and the Sobolev inequality give $S_0\leq S_{N,s}$ (see also \cite[p.~2, after (1.9)]{DeNittiKoenig}).

For $0\leq\lambda<\lambda_1$, Rayleigh's principle gives coercivity of $(-\Delta)^s-\lambda$ on $\widetilde H_0^s(B_1)$ with constant $1-\frac{\lambda}{\lambda_1}>0$ relative to $\mathcal E_s$.
Since $B_1$ is smooth and $2s<N<4s$, we apply \cite[Theorem~1.2]{DeNittiKoenig} with $a\equiv-\lambda$.
De Nitti and K\"onig normalize the singular part to $|y-z|^{-2b}$, so their Robin function is $\gamma_{N,s}^{-1}g_\lambda$.
Hence
$$
 S_\lambda<S_0\quad\Leftrightarrow\quad S_\lambda\text{ is attained}
 \quad\Leftrightarrow\quad g_\lambda(z)<0\text{ for some }z\in B_1.
$$
Proposition~\ref{prop:robin-center} gives $\min_{B_1}g_\lambda=g_\lambda(0)$, and Lemma~\ref{lem:robin-resolvent} gives $g_\lambda(0)<0$ exactly when $\lambda>\lambda_{\rm crit}$.
Since $S_\lambda\leq S_0$ by \eqref{intro:quotient}, $S_{\lambda_{\rm crit}}=S_0$ and the infimum is not attained.
\end{proof}

\subsection{The correction and the exact coefficient}

Only the mass term of the outer bubble survives in the limit of $\frac{R_\eps}{\vartheta_\eps}$ as $\xi_1\to\infty$.

Let $\psi_\lambda\in\HH_0$ solve
\begin{equation}\label{robin:g}
 (L-\lambda e^{-qx})\psi_\lambda=f_\lambda,\qquad
 f_\lambda(x)=\lambda\alpha_{N,s}e^{-qx}G_*(x)
 \quad\forall x>0.
\end{equation}
By \eqref{low-mass-constant}, $0<G_*(x)\leq e^x$ for all $x>0$, so $0\leq f_\lambda(x)\leq\lambda\alpha_{N,s}e^{-(q-1)x}$.
Since $q>2$, $\|f_\lambda\|_{L^2(0,\infty)}\leq C\lambda$.
By \eqref{bilinear} and \eqref{red:coercivity}, Lax--Milgram gives a unique weak solution of \eqref{robin:g} with $\|\psi_\lambda\|_{\HH}\leq C\lambda$ uniformly for $0\leq\lambda\leq\lambda_*<\lambda_1$.
For $r=e^{-x/b}$ we have $e^{px}f_\lambda(x)=\lambda\alpha_{N,s}e^xG_*(x) =\frac{\lambda\alpha_{N,s}}{\gamma_{N,s}}G(r)$.
Since $b(p+1)=N$,
$$
 \int_0^\infty f_\lambda\,\mathbb E(u)\dd x
 =\frac{b\lambda\alpha_{N,s}}{\omega_{N-1}\gamma_{N,s}}\int_{B_1}G u\dd y
 \qquad\forall u\in\widetilde H^s_{0,\mathrm{rad}}(B_1).
$$
By orthogonal invariance and uniqueness, $\mathscr R_\lambda G$ is radial.
Testing \eqref{robin:g} with $\mathbb E(u)$, we obtain from \eqref{quadratic-normalization} and the polarized second identity in \eqref{integral-transform}
\begin{equation}\label{robin:g-original}
 \mathbb E^{-1}(\psi_\lambda)
 =\frac{\lambda\alpha_{N,s}}{\gamma_{N,s}}\mathscr R_\lambda G.
\end{equation}
In particular, $\psi_\lambda\geq0$ by positivity of the Green kernel.
Taking $u=\mathbb E^{-1}(\psi_\lambda)$ above and using \eqref{robin:g}, \eqref{robin:g-original}, and \eqref{a3-closed}, we obtain
\begin{equation}\label{robin:g-energy}
 \begin{aligned}
 \frac{1}{2}\B_\lambda(\psi_\lambda,\psi_\lambda)
 &=\frac{1}{2}\int_0^\infty f_\lambda\psi_\lambda\dd x\\
 &=\frac{b}{2\omega_{N-1}}
 \left(\frac{\lambda\alpha_{N,s}}{\gamma_{N,s}}\right)^2
 \langle G,\mathscr R_\lambda G\rangle_{L^2(B_1)}\\
 &=\frac{a_3}{2\gamma_{N,s}}\lambda^2\langle G,\mathscr R_\lambda G\rangle_{L^2(B_1)}.
 \end{aligned}
\end{equation}

\begin{lemma}[Strong profile of the correction]\label{lem:robin-correction}
The correction $\phi=\phi_{\boldsymbol\xi(\boldsymbol\Lambda)}$ of Theorem~\ref{red:correction} satisfies, uniformly for $0\leq\lambda\leq\lambda_*<\lambda_1$,
\begin{equation}\label{robin:strong}
 \left\|\frac{\phi}{\vartheta_\eps}-\psi_\lambda\right\|_{C^1(\Q;\HH_0)}
 \rightarrow0\qquad\text{as }\eps\downarrow0.
\end{equation}
Here the $C^1$ norm is taken in $\boldsymbol\Lambda$, and $\psi_\lambda$ is independent of $\boldsymbol\Lambda$.
\end{lemma}

\begin{proof}
\emph{The residual.}
Since $\inf_{\boldsymbol\Lambda\in\Q}\xi_1=\frac{\ell_\eps}{2}+\log\delta\to\infty$, Proposition~\ref{prop:other-dimensions} gives, for each fixed $x>0$,
$$
 e^{\xi_1}(V_1,\partial_{\xi_1}V_1)
 \rightarrow\alpha_{N,s}G_*(x)(1,-1)
 \quad\text{uniformly on }\Q.
$$
For $1\leq i,j\leq k$, \eqref{xi} and \eqref{center-derivatives} give
$$
 \frac{e^{-\xi_i}}{\vartheta_\eps}=\eps^{i-1}\prod_{m=2}^i\Lambda_m,
 \qquad
 \Lambda_j\partial_{\Lambda_j}\left(\frac{V_i}{\vartheta_\eps}\right)
 =\frac{1}{\vartheta_\eps}
 \begin{cases}
 \partial_{\xi_i}V_i+V_i&\text{if }j=1,\\
 -\partial_{\xi_i}V_i&\text{if }2\leq j\leq i,\\
 0&\text{if }j>i.
 \end{cases}
$$
The leading terms cancel for $i=j=1$.
By \eqref{profile-bounds},
$$
 e^{-qx}\frac{|V_i|+|\partial_{\xi_i}V_i|}{\vartheta_\eps}
 \leq C\eps^{i-1}e^{-(q-1)x}
 \qquad\forall x>0,\quad 1\leq i\leq k.
$$
Since $e^{-(q-1)x}\in L^2(0,\infty)$, dominated convergence after taking the supremum over $\Q$ yields
$$
 \frac{\lambda e^{-qx}V}{\vartheta_\eps}
 \rightarrow f_\lambda\quad\text{in }C^1(\Q;L^2(0,\infty)).
$$
Fix $\frac{1}{2}<\tau<1$.
By \eqref{center-derivatives}, \eqref{red:residual-without-mass}, and $\vartheta_\eps^{-1}=\frac{\Lambda_1}{\sqrt\eps}$,
$$
 \left\|\frac{R_\eps-\lambda e^{-qx}V}{\vartheta_\eps}
 \right\|_{C^1(\Q;L^2(0,\infty))}
 \leq C_\tau\eps^{\tau-\frac{1}{2}}=o(1).
$$
Consequently,
\begin{equation}\label{robin:residual-limit}
 \frac{R_\eps}{\vartheta_\eps}\rightarrow f_\lambda
 \quad\text{in }C^1(\Q;L^2(0,\infty)).
\end{equation}

\smallskip
\emph{The orthogonality conditions.}
With $\mathsf G$ as in \eqref{red:gram}, set
$$
 \boldsymbol\beta=\mathsf G^{-1}
 \left(\int_0^\infty\psi_\lambda Z_i\dd x\right)_{i=1}^k,
 \qquad
 \widetilde\psi_\lambda=\psi_\lambda-\sum_{i=1}^k\beta_iZ_i .
$$
Then $\int_0^\infty\widetilde\psi_\lambda Z_j\dd x=0$ for $1\leq j\leq k$.
For fixed $\lambda$, $\psi_\lambda$ is independent of $\boldsymbol\Lambda$, whereas $\widetilde\psi_\lambda$ depends on $\eps$ and $\boldsymbol\Lambda$ through the modes $Z_i$.
For each fixed $R>0$, \eqref{red:Zbounds} and \eqref{red:potential-localization} give, as $\eps\downarrow0$,
$$
 \|Z_i\|_{C^1(\Q;L^2(0,R))}
 +\|p_\eps e^{\eps x}V^{q+\eps}\|_{C^1(\Q;L^\infty(0,R))}=o(1).
$$
Both norms are bounded on the full half-line.
Splitting at $R$ and then letting $R\to\infty$, we obtain for fixed $\lambda$
$$
 \left\|\int_0^\infty\psi_\lambda Z_i\dd x\right\|_{C^1(\Q)}
 +\|p_\eps e^{\eps x}V^{q+\eps}\psi_\lambda\|_{C^1(\Q;L^2(0,\infty))}=o(1).
$$
Differentiating the Gram system gives, for $1\leq j\leq k$,
$$
 \mathsf G\,\partial_{\Lambda_j}\boldsymbol\beta
 =\left(\int_0^\infty\psi_\lambda\partial_{\Lambda_j}Z_i\dd x\right)_{i=1}^k
 -(\partial_{\Lambda_j}\mathsf G)\boldsymbol\beta.
$$
Since $\mathsf G^{-1}$ and $\partial_{\Lambda_j}\mathsf G$ are bounded by \eqref{red:gram} and \eqref{red:mode-derivatives},
$$
 \|\boldsymbol\beta\|_{C^1(\Q;\R^k)}=o(1)
 \quad\text{and}\quad
 \|\widetilde\psi_\lambda-\psi_\lambda\|_{C^1(\Q;\HH_0)}=o(1).
$$
By \eqref{robin:g} and the bounds on $L_\eps Z_i$ in \eqref{red:mode-derivatives},
\begin{equation}\label{robin:g-projected}
 \begin{aligned}
 L_\eps\widetilde\psi_\lambda
 &=f_\lambda-p_\eps e^{\eps x}V^{q+\eps}\psi_\lambda-\sum_{i=1}^k\beta_iL_\eps Z_i\\
 &=f_\lambda+o_{C^1(\Q;L^2(0,\infty))}(1).
 \end{aligned}
\end{equation}

\smallskip
\emph{The projected inverse.}
Here $q>2$, so $q_0=2$ and $\kappa_\eps=\eps^\tau+\lambda\vartheta_\eps$.
By \eqref{red:rho} and \eqref{red:rho2}, $\sup_{\Q}\rho_\eps=o(1)$ and $\frac{\kappa_\eps}{\vartheta_\eps}=\lambda+\Lambda_1\eps^{\tau-\frac{1}{2}}=O(1)$.
Since $\Lambda_j\partial_{\Lambda_j}(\vartheta_\eps^{-1})=\delta_{1j}\vartheta_\eps^{-1}$ for $1\leq j\leq k$, \eqref{center-derivatives}, \eqref{red:correction-star}--\eqref{red:correction-energy}, and Lemma~\ref{red:nonlinear-estimates} (in particular \eqref{red:N-total-derivative}) give
$$
 \left\|\frac{\phi}{\vartheta_\eps}\right\|_{C^1(\Q;\HH_0)}\leq C,
 \qquad
 \left\|\frac{N_\eps(\phi)}{\vartheta_\eps}\right\|_{C^1(\Q;L^2(0,\infty))}
 \leq C\sup_{\Q}\rho_\eps=o(1).
$$
By \eqref{robin:residual-limit} and \eqref{robin:g-projected},
$$
 \bar R_\eps:=\frac{R_\eps+N_\eps(\phi)}{\vartheta_\eps}
 -L_\eps\widetilde\psi_\lambda=o_{C^1(\Q;L^2(0,\infty))}(1).
$$
Dividing \eqref{red:nonlinear} by $\vartheta_\eps$ and subtracting \eqref{robin:g-projected}, we obtain
$$
 L_\eps\left(\frac{\phi}{\vartheta_\eps}-\widetilde\psi_\lambda\right)
 =\bar R_\eps+\sum_{i=1}^k\frac{c_i}{\vartheta_\eps}Z_i.
$$
Both functions satisfy the orthogonality conditions.
Hence
$$
 \frac{\phi}{\vartheta_\eps}-\widetilde\psi_\lambda
 =T_\eps(\boldsymbol\xi(\boldsymbol\Lambda))\bar R_\eps .
$$
By the chain rule, \eqref{center-derivatives}, and Propositions~\ref{red:inverse} and~\ref{red:derivative},
$$
 \left\|\frac{\phi}{\vartheta_\eps}-\psi_\lambda\right\|_{C^1(\Q;\HH_0)}
 \leq C\|\bar R_\eps\|_{C^1(\Q;L^2(0,\infty))}
 +\|\widetilde\psi_\lambda-\psi_\lambda\|_{C^1(\Q;\HH_0)}
 =o(1).
$$

\smallskip
\emph{Uniformity in $\lambda$.}
For $0\leq\lambda\leq\lambda_*$, \eqref{robin:g} and $\psi_\lambda\geq0$ give
$$
 (L-\lambda_*e^{-qx})(\psi_\lambda-\psi_{\lambda_*})
 =(\lambda-\lambda_*)e^{-qx}(\alpha_{N,s}G_*+\psi_\lambda)\leq0.
$$
Testing with $(\psi_\lambda-\psi_{\lambda_*})_+\in\HH_0$ and using \eqref{red:comparison-estimate} gives $0\leq\psi_\lambda\leq\psi_{\lambda_*}$ a.e. Since $\psi_{\lambda_*}\in L^2(0,\infty)$, we obtain
$$
 \sup_{0\leq\lambda\leq\lambda_*}\|\psi_\lambda\|_{L^2(R,\infty)}
 =\|\psi_{\lambda_*}\|_{L^2(R,\infty)}
 \rightarrow0\quad\text{as }R\to\infty.
$$
To use this uniform bound, we split the integrals at $R>0$ and obtain
\begin{equation}\label{robin:cutoff}
 \begin{aligned}
 &\|p_\eps e^{\eps x}V^{q+\eps}\psi_\lambda\|_2
 +\left|\int_0^\infty\psi_\lambda Z_i\dd x\right|\\
 &\quad\leq\big(\|p_\eps e^{\eps x}V^{q+\eps}\|_{L^\infty(0,R)}
 +\|Z_i\|_{L^2(0,R)}\big)\|\psi_\lambda\|_2
 +C\|\psi_\lambda\|_{L^2(R,\infty)}.
 \end{aligned}
\end{equation}
The same estimate holds for $p_\eps e^{\eps x}\partial_{\Lambda_j}(V^{q+\eps})$ and $\partial_{\Lambda_j}Z_i$.
First let $\eps\downarrow0$, then $R\to\infty$.
The remaining estimates from Section~\ref{sec:linear} are uniform on $[0,\lambda_*]$.
This proves \eqref{robin:strong}.
\end{proof}

\Needspace{5\baselineskip}
\begin{theorem}[Corrected reduced energy]\label{thm:robin-energy}
Assume $2s<N<4s$ and $0\leq\lambda<\lambda_1$.
For the centers \eqref{xi} and the constant $C_\eps$ of Theorem~\ref{thm:projected-energy} in \textup{(L)},
$$
 \mathcal F_\eps=C_\eps+\eps\Psi+o_{C^1(\Q)}(\eps),
$$
where
\begin{equation}\label{robin:limiting}
 \Psi(\boldsymbol\Lambda)
 =\frac{a_3}{2\gamma_{N,s}}g_\lambda(0)\Lambda_1^{-2}-ka_2\log\Lambda_1
 +\sum_{i=2}^k\big((k-i+1)a_2\log\Lambda_i-a_3\Lambda_i\big).
\end{equation}
Only the coefficient of $\Lambda_1^{-2}$ in \eqref{energy:common-function} changes, from $a_4-\lambda d_{N,s}$ to
$$
 \frac{a_3}{2\gamma_{N,s}}g_\lambda(0)=a_4-\lambda d_{N,s}
 -\frac{1}{2}\B_\lambda(\psi_\lambda,\psi_\lambda).
$$
The remainder is uniform for $0\leq\lambda\leq\lambda_*<\lambda_1$.
\end{theorem}

\begin{proof}
Set $\psi=\frac{\phi}{\vartheta_\eps}$.
In \textup{(L)}, $q>2$ and $q_0=2$.
Fix $\frac{1}{2}<\tau<1$.
Since $\vartheta_\eps=\frac{\sqrt\eps}{\Lambda_1}$,
$$
 \kappa_\eps=\eps^\tau+\lambda\vartheta_\eps=O(\sqrt\eps)
 \quad\text{and}\quad
 \|\vartheta_\eps^{-2}\|_{C^1(\Q)}\leq\frac{C_\delta}{\eps}.
$$
Hence \eqref{red:energy-remainder} and \eqref{red:rho} give
$$
 \left\|\frac{1}{\vartheta_\eps^2}
 \int_0^1\int_0^\infty N_\eps(\theta\phi)\phi\dd x\dd\theta
 \right\|_{C^1(\Q)}
 \leq\frac{C_\tau}{\eps}\sup_{\Q}\big(\rho_\eps \kappa_\eps^2\big)
 \leq C_\tau\sup_{\Q}\rho_\eps=o(1).
$$
By \eqref{red:potential-localization}, \eqref{robin:strong}, and \eqref{robin:cutoff},
\begin{align*}
 &\|p_\eps e^{\eps x}V^{q+\eps}\psi\|_{C^1(\Q;L^2(0,\infty))}\\
 &\quad\leq C\|\psi-\psi_\lambda\|_{C^1(\Q;\HH_0)}
       +\|p_\eps e^{\eps x}V^{q+\eps}\psi_\lambda\|_{C^1(\Q;L^2(0,\infty))}=o(1).
\end{align*}
Pairing with $\psi$ and using Lemma~\ref{lem:robin-correction}, we get
\begin{align*}
 &\left\|\int_0^\infty p_\eps e^{\eps x}V^{q+\eps}\psi^2\dd x\right\|_{C^1(\Q)}\\
 &\quad\leq C\|p_\eps e^{\eps x}V^{q+\eps}\psi\|_{C^1(\Q;L^2(0,\infty))}
 \|\psi\|_{C^1(\Q;\HH_0)}=o(1).
\end{align*}

Dividing \eqref{red:energy-identity} by $\vartheta_\eps^2$ and using \eqref{robin:residual-limit}, \eqref{robin:strong}, and \eqref{robin:g-energy}, we obtain
\begin{align*}
 \frac{\mathcal F_\eps-E_\eps(V)}{\vartheta_\eps^2}
 &=-\int_0^\infty\frac{R_\eps}{\vartheta_\eps}\psi\dd x
   +\frac{1}{2}\B_\lambda(\psi,\psi)+o_{C^1(\Q)}(1)\\
 &\rightarrow-\int_0^\infty f_\lambda\psi_\lambda\dd x
                  +\frac{1}{2}\B_\lambda(\psi_\lambda,\psi_\lambda)\\
 &=-\frac{1}{2}\B_\lambda(\psi_\lambda,\psi_\lambda)
 \qquad\text{in }C^1(\Q).
\end{align*}
For $\lambda>0$ this limit is strictly negative by coercivity and $f_\lambda\ne0$.
Since $\vartheta_\eps^2=\eps\Lambda_1^{-2}$,
\begin{equation}\label{robin:energy-difference}
 \mathcal F_\eps-E_\eps(V)
 =-\frac{\eps}{2}\Lambda_1^{-2}\B_\lambda(\psi_\lambda,\psi_\lambda)
 +o_{C^1(\Q)}(\eps).
\end{equation}

Adding \eqref{robin:energy-difference} to \eqref{energy:unified-expansion} in \textup{(L)} and using \eqref{robin:normalization}, \eqref{robin:g-energy}, and \eqref{robin:exact}, we find
\begin{align*}
 a_4-\lambda d_{N,s}-\frac{1}{2}\B_\lambda(\psi_\lambda,\psi_\lambda)
 &=\frac{a_3}{2\gamma_{N,s}}\big(g_0(0)-\lambda\|G\|_2^2
   -\lambda^2\langle G,\mathscr R_\lambda G\rangle_{L^2(B_1)}\big)\\
 &=\frac{a_3}{2\gamma_{N,s}}g_\lambda(0).
\end{align*}
Since $V$ and $C_\eps$ are independent of $\lambda$, $E_\eps(V)-C_\eps-\eps\Psi_{\rm proj}$ is affine in $\lambda$.
Its $C^1(\Q)$ norm is convex, so the $o(\eps)$ bounds at $0$ and $\lambda_*$ in \eqref{energy:unified-expansion} hold uniformly on $[0,\lambda_*]$.
Uniformity in \eqref{robin:energy-difference} follows from Lemma~\ref{lem:robin-correction} and the estimates above.
\end{proof}

\paragraph{Comparison with the projection that includes the mass.}
For $\mu>0$, the resolvent identity gives
$$
 P_\lambda w_\mu:=\mathscr R_\lambda(w_\mu^p)
 =Pw_\mu+\lambda\mathscr R_\lambda Pw_\mu .
$$
By \eqref{bubbles}, \eqref{projection-sign}, and \eqref{pi-expansion}, for every $y\in B_1\setminus\{0\}$,
$$
 0<\mu^{-b}Pw_\mu(y)\leq\alpha_{N,s}|y|^{-2b},
 \qquad
 \mu^{-b}Pw_\mu(y)\rightarrow
 \alpha_{N,s}(|y|^{-2b}-h(y))=\frac{\alpha_{N,s}}{\gamma_{N,s}}G(y).
$$
Since $4b<N$, the majorant belongs to $L^2(B_1)$, so dominated convergence gives the limit in $L^2(B_1)$.
By boundedness of $\mathscr R_\lambda:L^2(B_1)\to\widetilde H_0^s(B_1)$ and \eqref{robin:g-original},
$$
 \frac{P_\lambda w_{\mu_1}-Pw_{\mu_1}}{\vartheta_\eps}
 =\lambda\mathscr R_\lambda(\mu_1^{-b}Pw_{\mu_1})
 \rightarrow\frac{\lambda\alpha_{N,s}}{\gamma_{N,s}}\mathscr R_\lambda G
 =\mathbb E^{-1}(\psi_\lambda)
 \quad\text{in }\widetilde H_0^s(B_1).
$$
Thus \eqref{robin:strong} gives, for $\varphi=\mathbb E^{-1}(\phi)$,
\begin{equation}\label{robin:projection-energy-norm}
 \varphi-(P_\lambda w_{\mu_1}-Pw_{\mu_1})
 =o(\vartheta_\eps)\qquad\text{in }\mathcal D^{s,2}(\R^N).
\end{equation}
By \eqref{robin:definition},
$$
 H_\lambda(\cdot,0)=H_0(\cdot,0)-\lambda\mathscr R_\lambda G
 =\gamma_{N,s}h-\lambda\mathscr R_\lambda G\quad\text{in }B_1 .
$$
By the Sobolev embedding, \eqref{robin:projection-energy-norm} gives the first equality below in $L^{2_s^*}(B_1)$.
For the second, we apply the same embedding to the resolvent limit above and use \eqref{pi-expansion} and the identity for $H_\lambda$.
\begin{equation}\label{robin:projection-identity}
 \begin{aligned}
 Pw_{\mu_1}+\varphi
 &=P_\lambda w_{\mu_1}+o(\vartheta_\eps)\\
 &=w_{\mu_1}-\frac{\alpha_{N,s}\vartheta_\eps}{\gamma_{N,s}}
 H_\lambda(\cdot,0)+o(\vartheta_\eps).
 \end{aligned}
\end{equation}
Here \eqref{pi-expansion} is uniform in $y$, while \eqref{robin:projection-identity} gives in $L^{2_s^*}(B_1)$ the analogue of the $H_\lambda$ term in \cite[Lemma~2.2]{DDM2004}.
For the inner bubbles, the estimate in Lemma~\ref{lem:robin-correction} gives
$$
 \|\lambda e^{-qx}V_i\|_2\leq C\eps^{i-1}\vartheta_\eps=o(\vartheta_\eps)
 \qquad\forall\,2\leq i\leq k .
$$

\smallskip
\emph{The outer scale.}
By \eqref{robin:limiting},
$$
 \Lambda_1\partial_{\Lambda_1}\Psi
 =-\frac{a_3}{\gamma_{N,s}}g_\lambda(0)\Lambda_1^{-2}-ka_2.
$$
If $\lambda_{\rm crit}<\lambda<\lambda_1$, then $g_\lambda(0)<0$.
By Lemma~\ref{lem:power-critical}, $\Psi$ has a unique nondegenerate maximum, with
\begin{equation}\label{robin:parameters}
 \Lambda_1^*=\left(\frac{-a_3g_\lambda(0)}{ka_2\gamma_{N,s}}\right)^{\frac{1}{2}}
\end{equation}
and $\Lambda_i^*$ as in \eqref{remaining-parameters} for $2\leq i\leq k$.
For $0\leq\lambda\leq\lambda_{\rm crit}$,
$$
 \Lambda_1\partial_{\Lambda_1}\Psi\leq-ka_2<0
 \qquad\forall\boldsymbol\Lambda\in(0,\infty)^k,
$$
with $\Lambda_1\partial_{\Lambda_1}\Psi=-ka_2$ at $\lambda=\lambda_{\rm crit}$.
This conclusion concerns only the scale \eqref{xi} and leaves open the possibility of solutions on other scales or by other means.

\section{Proofs of the main results}\label{sec:existence}

\begin{proof}[Proof of Theorem~\ref{thm:low}\textup{(ii)}]
For $2s<N<4s$ and $0\leq\lambda<\lambda_1$, Proposition~\ref{prop:robin-center} shows that $g_\lambda$ attains its minimum only at the origin.
By Lemma~\ref{lem:robin-resolvent}\textup{(i)--(ii)}, the map $\lambda\mapsto g_\lambda(0)$ is strictly decreasing with a unique zero $\lambda_{\rm crit}\in(0,\lambda_1)$.
Thus Corollary~\ref{cor:robin-BN} gives
\[
 S_\lambda<S_0\quad\Leftrightarrow\quad S_\lambda\text{ is attained}
 \quad\Leftrightarrow\quad g_\lambda(0)<0
 \quad\Leftrightarrow\quad\lambda>\lambda_{\rm crit}.
\qedhere
\]
\end{proof}

\begin{proof}[Proof of Theorem~\ref{thm:low}\textup{(i), (iii)} and Theorem~\ref{Mainresult}]
\addtolength{\abovedisplayskip}{0pt minus 0.7pt}
\addtolength{\belowdisplayskip}{0pt minus 0.7pt}
Fix $N,s$ and an integer $k\geq1$.
Let $\eta$ or $\nu$ range over a compact subset of its admissible interval.
Then \eqref{red:mass} holds for all small $\eps$ with a common $\lambda_*<\lambda_1$.
Since $\varsigma_\eps\simeq\ell_\eps$ in Theorem~\ref{thm:projected-energy}, \eqref{energy:common-centers} gives, uniformly on $\Q$,
$$
 \begin{gathered}
 \xi_1=\varsigma_\eps+O(1)\to\infty,\qquad
 \eps\xi_k=O(\eps\ell_\eps)\to0,\\
 \xi_{i+1}-\xi_i=\ell_\eps+O(1)\qquad\forall\,1\leq i<k.
 \end{gathered}
$$
For $k\geq2$, the minimum distance is attained by consecutive centers.
For $k=1$, $d=+\infty$.
Thus \eqref{red:separation} holds in both cases.

\smallskip
\emph{Critical points.}
For $N\geq4s$ take $\Psi=\Psi_{\rm proj}$ from Theorem~\ref{thm:projected-energy} and Proposition~\ref{red:energy-transfer}.
For $2s<N<4s$ take $\Psi$ as in \eqref{robin:limiting} of Theorem~\ref{thm:robin-energy}.
In all six cases,
$$
 \mathcal F_\eps=C_\eps+\eps\Psi+o_{C^1(\Q)}(\eps),
 \qquad
 \sup_{\Q}\left|\eps^{-1}\nabla\mathcal F_\eps-\nabla\Psi\right|=o(1).
$$
These estimates are uniform on the prescribed compact set.
For $N\geq4s$, the centers in \eqref{energy:common-centers} are independent of $\eta$ or $\nu$ in each regime.
Both $\lambda$ and $f(t)$ depend affinely on that parameter, so the remainder in \eqref{energy:unified-expansion} is affine as a $C^1(\Q)$-valued function.
Interpolating between the endpoints of a compact interval in the admissible range containing the set gives uniformity before reduction.
The bounds in Proposition~\ref{red:energy-transfer} are uniform on this interval by \eqref{red:mass} and \eqref{red:rho2}.
In \textup{(L)}, uniformity follows from Theorem~\ref{thm:robin-energy}.

By \eqref{energy:common-function} and \eqref{robin:limiting}, every critical point $\boldsymbol\Lambda^*$ of $\Psi$ satisfies
$$
 \frac{(k-i+1)a_2}{\Lambda_i^*}-a_3=0
 \quad\Rightarrow\quad
 \Lambda_i^*=\frac{(k-i+1)a_2}{a_3}\qquad\forall\,2\leq i\leq k.
$$
In \textup{(Hv)} and \textup{(Ct)}, Proposition~\ref{prop:critical-points} gives two nondegenerate critical points, with $\Lambda_1^{\rm M}=t_-^{-1}$ and $\Lambda_1^{\rm S}=t_+^{-1}$.
In \textup{(Hf)}, \textup{(Cf)}, \textup{(Cv)}, and \textup{(L)}, Lemma~\ref{lem:power-critical} and \eqref{robin:parameters} give a unique nondegenerate maximum of $\Psi$.

The limiting points depend continuously on the parameter, with $t_-^{-1}-t_+^{-1}$ bounded away from zero in \textup{(Hv)} and \textup{(Ct)}.
By compactness and nondegeneracy we may choose $\delta,c>0$ so that
$$
 \boldsymbol\Lambda^*\in\operatorname{int}\Q,\qquad
 |D^2\Psi(\boldsymbol\Lambda^*)h|\geq 2c|h|\quad\forall h\in\R^k .
$$
Taylor's formula and uniform continuity of $D^2\Psi$ give a common $r>0$ with
$$
 \mathcal U=B_r(\boldsymbol\Lambda^*)\Subset\operatorname{int}\Q,\qquad
 |\nabla\Psi(\boldsymbol\Lambda)|
 \geq c|\boldsymbol\Lambda-\boldsymbol\Lambda^*|
 \quad\forall\boldsymbol\Lambda\in\overline{\mathcal U}.
$$
In the two-branch cases, decrease $r$ so that the balls have disjoint closures.
Uniform convergence of the gradients gives, for small~$\eps$,
$$
 \sup_{\partial\mathcal U}
 \left|\eps^{-1}\nabla\mathcal F_\eps-\nabla\Psi\right|
 <cr\leq\min_{\partial\mathcal U}|\nabla\Psi|.
$$
The straight-line homotopy therefore gives, as in \cite[proof of Theorem~1]{DDM2003},
$$
 \deg(\eps^{-1}\nabla\mathcal F_\eps,\mathcal U,0)
 =\deg(\nabla\Psi,\mathcal U,0)
 =\operatorname{sgn}\det D^2\Psi(\boldsymbol\Lambda^*)\ne0.
$$
Hence there exists $\boldsymbol\Lambda_\eps\in\mathcal U$ such that
$$
 \nabla\mathcal F_\eps(\boldsymbol\Lambda_\eps)=0,\qquad
 c|\boldsymbol\Lambda_\eps-\boldsymbol\Lambda^*|
 \leq\sup_{\Q}\left|\eps^{-1}\nabla\mathcal F_\eps-\nabla\Psi\right|=o(1).
$$
All choices are uniform on the prescribed compact set.

\smallskip
\emph{The scales.}
At $\boldsymbol\xi_\eps=\boldsymbol\xi(\boldsymbol\Lambda_\eps)$, Proposition~\ref{red:critical} gives a bounded positive radial weak solution $u_\eps$ of \mbox{\eqref{Main_equation}--\eqref{Main_equation2}}.
By \eqref{energy:common-centers},
$$
 \mu_{i,\eps}^b=e^{-\xi_{i,\eps}}
 =\frac{e^{-\varsigma_\eps}}{\Lambda_{1,\eps}}\,
   \eps^{i-1}\prod_{m=2}^i\Lambda_{m,\eps}
 \qquad\forall\,1\leq i\leq k .
$$
The scale ratios and the weighted estimate in the definition of a $k$-bubble family follow from this identity and the bounds on the correction, as shown in Theorem~\ref{thm:profiles}\textup{(i)} below.

When the outer term of $\Psi$ has the form $ka_2\log t-\varkappa t^m$ with $m,\varkappa>0$, Lemma~\ref{lem:power-critical} gives
$$
 (\Lambda_1^*)^m=\frac{m\varkappa}{ka_2},
 \qquad
 \mu_{1,\eps}^{bm}\sim\frac{ka_2}{m\varkappa}\,e^{-m\varsigma_\eps}.
$$
Using $bq=2s$, the shifts in Theorem~\ref{thm:projected-energy} and \eqref{robin:parameters} in \textup{(L)}, we obtain
$$
 \begin{alignedat}{2}
 \mu_{1,\eps}^{2s}&\sim\frac{ka_2}{q\lambda a_5}\,\eps
 &&\qquad\text{in \textup{(Hf)}},\\
 \mu_{1,\eps}^{2s}&\sim\frac{2ka_2}{\lambda\alpha_{N,s}^2}\,\frac{\eps}{\ell_\eps}
 &&\qquad\text{in \textup{(Cf)}},\\
 \mu_{1,\eps}^{2s}&\sim\frac{2ka_2}{\alpha_{N,s}^2(\eta-\eta_0)}\,\eps
 &&\qquad\text{in \textup{(Cv)}},\\
 \mu_{1,\eps}^{N-2s}&\sim\frac{ka_2\gamma_{N,s}}{-a_3g_\lambda(0)}\,\eps
 &&\qquad\text{in \textup{(L)}}.
 \end{alignedat}
$$

\smallskip
\emph{The two families.}
In \textup{(Hv)} and \textup{(Ct)} let $u_\eps^{\rm M}$ and $u_\eps^{\rm S}$ correspond to $t_-$ and $t_+$, respectively.
Then
$$
 e^{2\varsigma_\eps}
 \big((\mu_{1,\eps}^{\rm M})^{2b},(\mu_{1,\eps}^{\rm S})^{2b}\big)
 \rightarrow(t_-^2,t_+^2),
 \qquad
 e^{-2\varsigma_\eps}=
 \begin{cases}
 \eps&\text{in \textup{(Hv)}},\\
 \eps\ell_\eps&\text{in \textup{(Ct)}}.
 \end{cases}
$$
Since the inner parameters have the same limits \eqref{remaining-parameters},
$$
 \frac{\mu_{i,\eps}^{\rm M}}{\mu_{i,\eps}^{\rm S}}
 \rightarrow\left(\frac{t_-}{t_+}\right)^{\frac{1}{b}}<1
 \qquad\forall\,1\leq i\leq k .
$$
The common term $C_\eps$ cancels in the energy difference.
After division by $\eps$, the inner terms in \eqref{energy:common-function} cancel in the limit by \eqref{remaining-parameters}.
Thus \eqref{energy-normalization} and Proposition~\ref{prop:critical-points} give
\begin{align*}
 \frac{J_\eps(u_\eps^{\rm M})-J_\eps(u_\eps^{\rm S})}{\eps}
 &\rightarrow\frac{\omega_{N-1}}{b}
 \big(\Psi(\boldsymbol\Lambda^{\rm M})-\Psi(\boldsymbol\Lambda^{\rm S})\big)\\
 &=\frac{\omega_{N-1}}{b}\big(f(t_-)-f(t_+)\big)>0.
\end{align*}
Since $f(t_-)-f(t_+)$ has a positive minimum on the compact set, the smaller outer scale gives the larger energy uniformly for small~$\eps$.
\end{proof}

\subsection{Profiles and energy of the solutions}\label{sec:profiles-energy}

The expansion \eqref{intro:leading-energy} holds in all six regimes.
In \textup{(Hv)} and \textup{(Ct)} the two energies first differ at order $\eps$.

\Needspace{6\baselineskip}
\begin{theorem}[Profiles and energy]\label{thm:profiles}
Let $u_\eps$ be any of the families constructed above.
\begin{enumerate}
\item[\textup{(i)}] \emph{Profile and convergence.}
Each $u_\eps$ is radial and belongs to $C^s(\R^N)\cap C^\infty(B_1)$, with optimal global H\"older exponent $s$.
As $\eps\downarrow0$, $u_\eps\rightharpoonup0$ in $\widetilde H_0^s(B_1)$ and
$$
 u_\eps=\sum_{i=1}^k Pw_{\mu_{i,\eps}}+\varphi_\eps,
 \qquad \|\varphi_\eps\|_{\mathcal D^{s,2}(\R^N)}\rightarrow0.
$$
The scales satisfy $\mu_{1,\eps}\to0$ and, for $k\geq2$,
$$
 \frac{\mu_{i+1,\eps}}{\mu_{i,\eps}}
 \sim\left(\eps\,\frac{(k-i)a_2}{a_3}\right)^{\frac{1}{b}}
 \qquad\forall\,1\leq i<k.
$$
For the whole-space bubbles,
$$
 \sup_{0<|y|<1}|y|^b
 \bigg|u_\eps(y)-\sum_{i=1}^k w_{\mu_{i,\eps}}(y)\bigg|
 \rightarrow0.
$$
\item[\textup{(ii)}] \emph{Energy.}
For the shift $\varsigma_\eps$ in Theorem~\ref{thm:projected-energy},
\begin{equation}\label{intro:leading-energy}
 J_\eps(u_\eps)=kS_{N,s}^{\frac{N}{2s}}
 \left[\frac{s}{N}-\frac{\eps}{2_s^*}
         \left(\varsigma_\eps+\frac{k-1}{2}\ell_\eps\right)\right]+O(\eps).
\end{equation}
\item[\textup{(iii)}] \emph{Correction for $2s<N<4s$.}
For the families of Theorem~\ref{thm:low}\textup{(iii)},
$$
 \mu_{1,\eps}^{-b}\varphi_\eps
 \rightarrow\frac{\lambda\alpha_{N,s}}{\gamma_{N,s}}\,\mathscr R_\lambda G
 \quad\text{in }\mathcal D^{s,2}(\R^N),
$$
where $G=G_0(\cdot,0)$ and $\mathscr R_\lambda$ is the exterior Dirichlet resolvent of $(-\Delta)^s-\lambda$ in $B_1$.
\end{enumerate}
\end{theorem}

\Needspace{5\baselineskip}
\begin{proof}[Proof of Theorem~\ref{thm:profiles}]\leavevmode
\begin{enumerate}
\item[\textup{(i)}] \emph{Profile.}
At the critical point $\boldsymbol\Lambda_\eps$, Proposition~\ref{red:critical} gives
\begin{equation}\label{exist:representation}
 u_\eps=\sum_{i=1}^k Pw_{\mu_{i,\eps}}+\varphi_\eps,
 \qquad \varphi_\eps=\mathbb E^{-1}(\phi_{\boldsymbol\xi_\eps}).
\end{equation}
By \eqref{energy:common-centers} and \eqref{remaining-parameters},
\begin{equation}\label{exist:scale-ratios}
 \mu_{1,\eps}\to0,\qquad
 \left(\frac{\mu_{i+1,\eps}}{\mu_{i,\eps}}\right)^b
 =\eps\Lambda_{i+1,\eps}\sim\eps\,\frac{(k-i)a_2}{a_3}
 \quad\forall\,1\leq i<k.
\end{equation}
For $\frac{1}{2}<\tau<\frac{q_0}{2}$, Theorem~\ref{red:correction}, \eqref{quadratic-normalization}, and the Sobolev inequality give
\begin{equation}\label{exist:remainder}
 \begin{aligned}
 \|\varphi_\eps\|_{\mathcal D^{s,2}(\R^N)}
 +\|\varphi_\eps\|_{L^{2_s^*}(B_1)}&\leq C_\tau\kappa_\eps=o(1),\\
 \|\phi_{\boldsymbol\xi_\eps}\|_*&\leq C\rho_\eps=o(1).
 \end{aligned}
\end{equation}
For $r=e^{-\frac{x}{b}}$ and $x>0$, \eqref{Emden-Fowler} gives
$$
 r^b\bigg(u_\eps(r)-\sum_{i=1}^k w_{\mu_{i,\eps}}(r)\bigg)
 =\sum_{i=1}^k\Pi_{\xi_{i,\eps}}(x)+\phi_{\boldsymbol\xi_\eps}(x).
$$
Since $W_{\boldsymbol\xi_\eps}\leq k$, \eqref{profile-bounds} and \eqref{exist:remainder} yield
\begin{align*}
 \sup_{0<r<1}r^b\bigg|u_\eps(r)-\sum_{i=1}^k w_{\mu_{i,\eps}}(r)\bigg|
 &\leq C\sum_{i=1}^k e^{-\xi_{i,\eps}}+k\|\phi_{\boldsymbol\xi_\eps}\|_*\\
 &\leq C\big(e^{-\xi_{1,\eps}}+\rho_\eps\big)=o(1).
\end{align*}
On every compact set $K\subset B_1\setminus\{0\}$, the weight $|y|^b$ is bounded away from zero and \eqref{bubbles} gives $\sup_K w_\mu=O_K(\mu^b)$.
Thus $u_\eps\to0$ locally uniformly in $B_1\setminus\{0\}$.

\smallskip
\emph{Regularity.}
Fix $\eps$ and write $u=u_\eps$, $g=u^{p_\eps}+\lambda u$.
By Proposition~\ref{red:critical}, $g\in L^\infty(B_1)$ and the equation holds weakly in all of $B_1$.
Hence \cite[Proposition~1.1]{RosOtonSerra} gives
$$
 \|u\|_{C^s(\R^N)}\leq C\|g\|_{L^\infty(B_1)}.
$$
For $\frac{3}{4}\leq|y|<1$ and $|z|\leq\frac{1}{2}$,
$$
 \frac{1}{4}\leq|y-z|\leq\frac{3}{2},\qquad
 \mathfrak r(y,z)=\frac{(1-|y|^2)(1-|z|^2)}{|y-z|^2}\simeq1-|y|.
$$
By the Green formula \cite[Theorem~3.1]{Bucur} and the representation at the end of the proof of Proposition~\ref{red:critical},
\begin{align*}
 G_0(y,z)&\geq c\int_0^{\mathfrak r(y,z)}\frac{t^{s-1}}{(1+t)^{\frac{N}{2}}}\dd t
 \geq c(1-|y|)^s,\\
 u(y)&\geq\int_{B_{\frac{1}{2}}}G_0(y,z)g(z)\dd z
 \geq c(1-|y|)^s\int_{B_{\frac{1}{2}}}g(z)\dd z .
\end{align*}
The last integral is positive.
Since $u=0$ on $\partial B_1$,
$$
 0<c_\eps\leq\frac{u(y)}{(1-|y|)^s}
 \leq\|u\|_{C^s(\R^N)}\qquad\forall y\in B_1\setminus B_{\frac{3}{4}} .
$$
Thus $s$ is optimal.

Choose $0<\beta<s$ with $\beta+2ms\notin\mathbb N$ for every integer $m\geq0$.
Since $u$ is bounded away from zero on compact subsets of $B_1$, the nonlinearity is smooth on each such range.
Fix $B_{4r}(y)\Subset B_1$.
For $0<\rho<r$ the standard mollifications satisfy $(-\Delta)^s u_\rho=g_\rho$ in $B_{2r}(y)$.
At each step, the H\"older norms of order $\beta+2ms$ of $u_\rho$ and $g_\rho$ on $B_{2r}(y)$ are bounded by those of $u$ and $g$ on $B_{4r}(y)$.
The global bound $\|u_\rho\|_\infty\leq\|u\|_\infty$ controls the tail.
We apply \cite[Corollary~2.4]{RosOtonSerra} after rescaling and pass to the limit on $B_{r/2}(y)$ by compactness at lower orders and lower semicontinuity of the H\"older seminorm.
Thus
$$
 u\in C^{\beta+2ms}_{\rm loc}(B_1)
 \ \Rightarrow\ g\in C^{\beta+2ms}_{\rm loc}(B_1)
 \ \Rightarrow\ u\in C^{\beta+2(m+1)s}_{\rm loc}(B_1).
$$
Iteration gives $u\in C^\infty(B_1)$.
The equation now holds pointwise.
Extend the nonlinearity by constants outside $[0,\|u\|_\infty]$ to make it Lipschitz.
The moving-plane theorem in \cite[Theorem~3.4]{ChenLiLi2017} also gives radial symmetry and monotonicity.

\smallskip
\emph{Weak convergence.}
By \eqref{original-projection} and scaling, for every $\psi\in C_c^\infty(B_1)$,
\begin{align*}
 |\mathcal E_s(Pw_\mu,\psi)|
 &\leq\mu^b\|\psi\|_{L^\infty(B_1)}\int_{\R^N}w_1^p(z)\dd z\rightarrow0,\\
 \|Pw_\mu\|_{\mathcal D^{s,2}(\R^N)}
 &\leq\|w_\mu\|_{\mathcal D^{s,2}(\R^N)}=\|w_1\|_{\mathcal D^{s,2}(\R^N)}.
\end{align*}
The first bound uses $y=\mu z$, $N-bp=b>0$, and $w_1^p\in L^1(\R^N)$ by \eqref{bubbles}.
The second follows from orthogonality and critical scaling.
Thus, by density in the energy norm (Section~\ref{sec:preliminaries}), $Pw_\mu\rightharpoonup0$ in $\widetilde H_0^s(B_1)$ as $\mu\to0$.
Since $k$ is fixed, \eqref{exist:representation}--\eqref{exist:remainder} give $u_\eps\rightharpoonup0$ in $\widetilde H_0^s(B_1)$.

\item[\textup{(ii)}] Testing $(-\Delta)^sw_1=w_1^p$ with the Sobolev optimizer $w_1$ (Subsection~\ref{sec:projected-bubbles}) gives $\|w_1\|_{L^{p+1}(\R^N)}^{p-1}=S_{N,s}$.
Using $U=\mathbb E(w_1)$ and $b(p+1)=N$ in \eqref{Emden-Fowler} and \eqref{constants}, we obtain
$$
 \frac{\omega_{N-1}}{b}(a_1,a_2)
 =\left(\frac{s}{N},\frac{1}{2_s^*}\right)\int_{\R^N}w_1^{p+1}\dd y
 =\left(\frac{s}{N},\frac{1}{2_s^*}\right)S_{N,s}^{\frac{N}{2s}}.
$$
Since $\boldsymbol\Lambda_\eps\to\boldsymbol\Lambda^*$, the reduced energy expansion in the existence proof, together with \eqref{energy-normalization} and \eqref{energy:constant}, gives
\begin{align*}
 \frac{b}{\omega_{N-1}}J_\eps(u_\eps)
 &=C_\eps+\eps\Psi(\boldsymbol\Lambda^*)+o(\eps)\\
 &=ka_1-\eps ka_2\left(\varsigma_\eps+\frac{k-1}{2}\ell_\eps\right)+O(\eps).
\end{align*}
This proves \eqref{intro:leading-energy}.

\item[\textup{(iii)}] In \textup{(L)}, $\vartheta_\eps=e^{-\xi_{1,\eps}}=\mu_{1,\eps}^b$.
Evaluating \eqref{robin:strong} at $\boldsymbol\Lambda_\eps\in\Q$ and using the continuity of $\mathbb E^{-1}$ (Proposition~\ref{prop:space-isomorphism}), we obtain from \eqref{robin:g-original} in $\mathcal D^{s,2}(\R^N)$
\[
 \mu_{1,\eps}^{-b}\varphi_\eps
 =\mathbb E^{-1}\left(\frac{\phi_{\boldsymbol\xi_\eps}}{\vartheta_\eps}\right)
 \rightarrow\mathbb E^{-1}(\psi_\lambda)
 =\frac{\lambda\alpha_{N,s}}{\gamma_{N,s}}\mathscr R_\lambda G.
\qedhere
\]
\end{enumerate}
\end{proof}

\Needspace{12\baselineskip}
\begin{proof}[Proof of Corollary~\ref{cor:common-mass}]
By \eqref{threshold:power} and \eqref{critical:tuned-constants}, for every $1\leq j\leq k$,
$$
 \begin{alignedat}{2}
 \eta_j^*&=\eta_1^*j^{1-\frac{q}{2}}\leq\eta_k^*<\eta
 &&\quad\text{if }N>4s,\\
 \nu_j^*&=\nu_1^*+\eta_0\log j\leq\nu_k^*<\nu
 &&\quad\text{if }N=4s.
 \end{alignedat}
$$
In either case $\lambda$ is independent of $j$.
For this mass Theorem~\ref{Mainresult} gives a pair of $j$-bubble solutions $u_{j,\eps}^{\rm M}$ and $u_{j,\eps}^{\rm S}$ with
$$
 J_\eps(u_{j,\eps}^{\rm S})<J_\eps(u_{j,\eps}^{\rm M})
 \qquad\forall\,1\leq j\leq k .
$$
For either member $u_\eps$ of the $j$th pair, Theorem~\ref{thm:profiles}\textup{(ii)} and $\varsigma_\eps=O(\ell_\eps)$ give
$$
 J_\eps(u_\eps)=j\,\frac{s}{N}S_{N,s}^{\frac{N}{2s}}+O(\eps\ell_\eps).
$$
Consequently,
$$
 J_\eps(u_{j+1,\eps}^{\rm S})-J_\eps(u_{j,\eps}^{\rm M})
 \rightarrow \frac{s}{N}S_{N,s}^{\frac{N}{2s}}>0
 \qquad\forall\,1\leq j<k.
$$
Since $k$ is fixed, a single $\eps_0>0$ suffices for all $2k$ levels to be distinct whenever $0<\eps<\eps_0$.
\end{proof}

For each fixed mass in Theorem~\ref{thm:low}\textup{(i), (iii)} the same argument with one family for each $1\leq j\leq k$ gives at least $k$ distinct energy levels for all sufficiently small $\eps$.
This also holds for $N=4s$ and $\lambda=\frac{\eta}{\ell_\eps}$ with fixed $\eta>\eta_0$.

\subsection*{Acknowledgments}
S. Alarc\'on was supported by FONDECYT grants 1211766 and 1221365, and by Proyectos Internos USM PI\_LIR\_25\_11 and PI\_LIR\_26\_18.
A. Macancela was supported by ANID BECAS/DOCTORADO NACIONAL 21252790.

\subsection*{Conflict of interest}
The authors declare that they have no conflict of interest.

\subsection*{Data availability}
Data sharing is not applicable to this article, as no datasets were generated or analyzed.

\subsection*{Use of AI}
During the preparation of this manuscript, the authors used ChatGPT to verify intermediate algebraic calculations, cross-check bibliographic details, refine the structural organization, and improve language clarity. It was not used to generate mathematical results or proofs. 
Following the use of this tool, the authors thoroughly reviewed and edited the content as needed and take full responsibility for the accuracy and integrity of this work.
\raggedbottom


\begin{thebibliography}{99}
\rightskip=0pt plus 1.5em\relax

\bibitem{AlarconBarriosQuaas2023}
S. Alarc\'on, B. Barrios and A. Quaas,
\emph{Linear non-degeneracy and uniqueness of the bubble solution
for the critical fractional H\'enon equation in $\mathbb R^N$},
Discrete Contin. Dyn. Syst. \textbf{43} (2023), no.~5, 1763--1786.
\href{https://doi.org/10.3934/dcds.2022178}{doi:10.3934/dcds.2022178}.

\bibitem{AlarconDelPezzoQuaas2026}
S. Alarc\'on, L. M. Del Pezzo and A. Quaas,
\emph{Positive fractional bubble towers for an equation with mixed Sobolev growth},
preprint (2026), \href{https://arxiv.org/abs/2611.35762}{arXiv:2611.35762}.

\bibitem{AoDelaTorreGonzalez2022}
W. Ao, A. DelaTorre and M. d. M. Gonz\'alez,
\emph{Symmetry and symmetry breaking for the fractional
Caffarelli--Kohn--Nirenberg inequality},
J. Funct. Anal. \textbf{282} (2022), no.~11, article 109438.
\href{https://doi.org/10.1016/j.jfa.2022.109438}{doi:10.1016/j.jfa.2022.109438}.


\bibitem{BanuelosLatalaMendez}
R. Ba\~nuelos, R. Lata{\l}a and P. J. M\'endez-Hern\'andez,
\emph{A Brascamp--Lieb--Luttinger-type inequality and applications to
symmetric stable processes}, Proc. Amer. Math. Soc. \textbf{129} (2001), no.~10, 2997--3008.
\href{https://doi.org/10.1090/S0002-9939-01-06137-8}{doi:10.1090/S0002-9939-01-06137-8}.

\bibitem{BanuelosMendezHernandez2010}
R. Ba\~nuelos and P. J. M\'endez-Hern\'andez,
\emph{Symmetrization of L\'evy processes and applications},
J. Funct. Anal. \textbf{258} (2010), no.~12, 4026--4051.
\href{https://doi.org/10.1016/j.jfa.2010.02.013}{doi:10.1016/j.jfa.2010.02.013}.

\bibitem{BrascampLiebLuttinger}
H. J. Brascamp, E. H. Lieb and J. M. Luttinger,
\emph{A general rearrangement inequality for multiple integrals},
J. Funct. Anal. \textbf{17} (1974), 227--237.
\href{https://doi.org/10.1016/0022-1236(74)90013-5}{doi:10.1016/0022-1236(74)90013-5}.

\bibitem{BrezisNirenberg}
H. Brezis and L. Nirenberg,
\emph{Positive solutions of nonlinear elliptic equations involving critical Sobolev exponents},
Comm. Pure Appl. Math. \textbf{36} (1983), 437--477.
\href{https://doi.org/10.1002/cpa.3160360405}{doi:10.1002/cpa.3160360405}.

\bibitem{Bucur}
C. Bucur, \emph{Some observations on the Green function for the ball
in the fractional Laplace framework}, Commun. Pure Appl. Anal.
\textbf{15} (2016), no.~2, 657--699.
\href{https://doi.org/10.3934/cpaa.2016.15.657}{doi:10.3934/cpaa.2016.15.657}.

\bibitem{ChenKim2018}
W. Chen and S. Kim,
\emph{Bubble-tower solutions to asymptotically critical nonlocal elliptic
equations on conformal infinities},
J. Differential Equations \textbf{265} (2018), 5115--5155.
\href{https://doi.org/10.1016/j.jde.2018.06.029}{doi:10.1016/j.jde.2018.06.029}.

\bibitem{ChenKimSong2010}
Z.-Q. Chen, P. Kim and R. Song,
\emph{Heat kernel estimates for the Dirichlet fractional Laplacian},
J. Eur. Math. Soc. \textbf{12} (2010), no.~5, 1307--1329.
\href{https://doi.org/10.4171/JEMS/231}{doi:10.4171/JEMS/231}.

\bibitem{ChenLiLi2017}
W. Chen, C. Li and Y. Li,
\emph{A direct method of moving planes for the fractional Laplacian},
Adv. Math. \textbf{308} (2017), 404--437.
\href{https://doi.org/10.1016/j.aim.2016.11.038}{doi:10.1016/j.aim.2016.11.038}.

\bibitem{ChenLongYang2022}
W. Chen, W. Long and J. Yang,
\emph{Sign-changing bubble tower solutions for a critical fractional problem},
Nonlinear Anal. \textbf{223} (2022), article 113054.
\href{https://doi.org/10.1016/j.na.2022.113054}{doi:10.1016/j.na.2022.113054}.


\bibitem{ChoiKimLee}
W. Choi, S. Kim and K.-A. Lee,
\emph{Asymptotic behavior of solutions for nonlinear elliptic problems with the fractional Laplacian},
J. Funct. Anal. \textbf{266} (2014), 6531--6598.
\href{https://doi.org/10.1016/j.jfa.2014.02.029}{doi:10.1016/j.jfa.2014.02.029}.


\bibitem{CoraIacopettiBN}
G. Cora and A. Iacopetti,
\emph{On the structure of the nodal set and asymptotics of least energy
sign-changing radial solutions of the fractional Brezis--Nirenberg problem},
Nonlinear Anal. \textbf{176} (2018), 226--271.
\href{https://doi.org/10.1016/j.na.2018.07.001}{doi:10.1016/j.na.2018.07.001}.

\bibitem{CoraIacopetti}
G. Cora and A. Iacopetti,
\emph{Sign-changing bubble-tower solutions to fractional semilinear elliptic problems},
Discrete Contin. Dyn. Syst. \textbf{39} (2019), 6149--6173.
\href{https://doi.org/10.3934/dcds.2019268}{doi:10.3934/dcds.2019268}.

\bibitem{CotsiolisTavoularis}
A. Cotsiolis and N. K. Tavoularis,
\emph{Best constants for Sobolev inequalities for higher order fractional
derivatives}, J. Math. Anal. Appl. \textbf{295} (2004), 225--236.
\href{https://doi.org/10.1016/j.jmaa.2004.03.034}{doi:10.1016/j.jmaa.2004.03.034}.

\bibitem{DavilaDelPinoDipierroValdinoci2015}
J. D\'avila, M. del Pino, S. Dipierro and E. Valdinoci,
\emph{Concentration phenomena for the nonlocal Schr\"odinger equation with
Dirichlet datum}, Anal. PDE \textbf{8} (2015), 1165--1235.
\href{https://doi.org/10.2140/apde.2015.8.1165}{doi:10.2140/apde.2015.8.1165}.

\bibitem{DavilaDelPinoSire}
J. D\'avila, M. del Pino and Y. Sire,
\emph{Nondegeneracy of the bubble in the critical case for nonlocal equations},
Proc. Amer. Math. Soc. \textbf{141} (2013), no.~11, 3865--3870.
\href{https://doi.org/10.1090/S0002-9939-2013-12177-5}{doi:10.1090/S0002-9939-2013-12177-5}.

\bibitem{DavilaDelPinoWei2014}
J. D\'avila, M. del Pino and J. Wei,
\emph{Concentrating standing waves for the fractional nonlinear
Schr\"odinger equation}, J. Differential Equations \textbf{256} (2014), 858--892.
\href{https://doi.org/10.1016/j.jde.2013.10.006}{doi:10.1016/j.jde.2013.10.006}.

\bibitem{DavilaLopezRiosSire}
J. D\'avila, L. L\'opez R\'ios and Y. Sire,
\emph{Bubbling solutions for nonlocal elliptic problems},
Rev. Mat. Iberoam. \textbf{33} (2017), 509--546.
\href{https://doi.org/10.4171/RMI/947}{doi:10.4171/RMI/947}.


\bibitem{deFigueiredo1989}
D. G. de Figueiredo,
\emph{Lectures on the Ekeland Variational Principle with Applications and Detours},
Tata Institute of Fundamental Research, Bombay, 1989.
\href{https://mathweb.tifr.res.in/Documents/Publications/Lectures/tifr81.pdf\#page=26}{Theorem~2.8, pp.~20--21}.

\bibitem{DeNittiKoenig}
N. De Nitti and T. K\"onig,
\emph{Critical functions and blow-up asymptotics for the fractional
Brezis--Nirenberg problem in low dimension},
Calc. Var. Partial Differential Equations \textbf{62} (2023), article 114.
\href{https://doi.org/10.1007/s00526-023-02446-1}{doi:10.1007/s00526-023-02446-1}.

\bibitem{DDM2003}
M. del Pino, J. Dolbeault and M. Musso,
\emph{``Bubble-tower'' radial solutions in the slightly supercritical
Brezis--Nirenberg problem}, J. Differential Equations
\textbf{193} (2003), no.~2, 280--306.
\href{https://doi.org/10.1016/S0022-0396(03)00151-7}{doi:10.1016/S0022-0396(03)00151-7}.

\bibitem{DDM2004b}
M. del Pino, J. Dolbeault and M. Musso,
\emph{A phase plane analysis of the ``multi-bubbling'' phenomenon
in some slightly supercritical equations},
Monatsh. Math. \textbf{142} (2004), no.~1--2, 57--79.
\href{https://doi.org/10.1007/s00605-004-0236-5}{doi:10.1007/s00605-004-0236-5}.

\bibitem{DDM2004}
M. del Pino, J. Dolbeault and M. Musso,
\emph{The Brezis--Nirenberg problem near criticality in dimension 3},
J. Math. Pures Appl. \textbf{83} (2004), 1405--1456.
\href{https://doi.org/10.1016/j.matpur.2004.02.007}{doi:10.1016/j.matpur.2004.02.007}.

\bibitem{DDMDuality}
M. del Pino, J. Dolbeault and M. Musso,
\emph{Duality in sub-supercritical bubbling in the Brezis--Nirenberg problem near the critical exponent},
in \emph{Partial Differential Equations and Inverse Problems}, Contemp. Math.,
vol.~362, Amer. Math. Soc., Providence, RI, 2004, pp.~339--350.
\href{https://doi.org/10.1090/conm/362/06622}{doi:10.1090/conm/362/06622}.

\bibitem{DelaTorreDelPinoGonzalezWei}
A. DelaTorre, M. del Pino, M. d. M. Gonz\'alez and J. Wei,
\emph{Delaunay-type singular solutions for the fractional Yamabe problem},
Math. Ann. \textbf{369} (2017), 597--626.
\href{https://doi.org/10.1007/s00208-016-1483-1}{doi:10.1007/s00208-016-1483-1}.


\bibitem{DNPV}
E. Di Nezza, G. Palatucci and E. Valdinoci,
\emph{Hitchhiker's guide to the fractional Sobolev spaces},
Bull. Sci. Math. \textbf{136} (2012), no.~5, 521--573.
\href{https://doi.org/10.1016/j.bulsci.2011.12.004}{doi:10.1016/j.bulsci.2011.12.004}.

\bibitem{DjitteSueur2026}
S. M. Djitte and F. Sueur,
\emph{A Brezis and Peletier type result for the fractional Robin function},
Potential Anal. \textbf{64} (2026), article 21.
\href{https://doi.org/10.1007/s11118-025-10240-1}{doi:10.1007/s11118-025-10240-1}.

\bibitem{Druet}
O. Druet, \emph{Elliptic equations with critical Sobolev exponents in dimension 3},
Ann. Inst. H. Poincar\'e Anal. Non Lin\'eaire \textbf{19} (2002), 125--142.
\href{https://doi.org/10.1016/S0294-1449(02)00095-1}{doi:10.1016/S0294-1449(02)00095-1}.

\bibitem{FernandezMedinaNevesPistoia2026}
A. J. Fern\'andez, M. Medina, S. L. N. Neves and A. Pistoia,
\emph{New solutions of the Brezis--Nirenberg problem in dimension three},
preprint (2026), \href{https://arxiv.org/abs/2612.30800}{arXiv:2612.30800}.

\bibitem{FrankKoenigKovarik2021}
R. L. Frank, T. K\"onig and H. Kova\v{r}\'ik,
\emph{Energy asymptotics in the three-dimensional Brezis--Nirenberg problem},
Calc. Var. Partial Differential Equations \textbf{60} (2021), article 58.
\href{https://doi.org/10.1007/s00526-021-01929-3}{doi:10.1007/s00526-021-01929-3}.

\bibitem{GJP2005}
Y. Ge, R. Jing and F. Pacard,
\emph{Bubble towers for supercritical semilinear elliptic equations},
J. Funct. Anal. \textbf{221} (2005), 251--302.
\href{https://doi.org/10.1016/j.jfa.2004.09.011}{doi:10.1016/j.jfa.2004.09.011}.

\bibitem{GuoLiPistoiaYan2021}
Y. Guo, B. Li, A. Pistoia and S. Yan,
\emph{The fractional Brezis--Nirenberg problems on lower dimensions},
J. Differential Equations \textbf{286} (2021), 284--331.
\href{https://doi.org/10.1016/j.jde.2021.03.018}{doi:10.1016/j.jde.2021.03.018}.

\bibitem{Ignat2008}
R. Ignat, \emph{Pohozaev type identities for an elliptic equation},
in \emph{Singularities in PDE and the Calculus of Variations},
CRM Proc. Lecture Notes, vol.~44, Amer. Math. Soc., Providence, RI, 2008, pp.~75--88.
\href{https://doi.org/10.1090/crmp/044/06}{doi:10.1090/crmp/044/06}.

\bibitem{Landkof1972}
N. S. Landkof, \emph{Foundations of Modern Potential Theory},
Grundlehren der mathematischen Wissenschaften, vol.~180,
Springer, New York--Heidelberg, 1972.
\href{https://doi.org/10.1007/978-3-642-65183-0}{doi:10.1007/978-3-642-65183-0}.

\bibitem{Lieb1983}
E. H. Lieb,
\emph{Sharp constants in the Hardy--Littlewood--Sobolev and related inequalities},
Ann. of Math. (2) \textbf{118} (1983), 349--374.
\href{https://doi.org/10.2307/2007032}{doi:10.2307/2007032}.

\bibitem{McLean}
W. McLean,
\emph{Strongly elliptic systems and boundary integral equations},
Cambridge University Press, Cambridge, 2000. ISBN 978-0-521-66332-8.


\bibitem{MussoPistoia}
M. Musso and A. Pistoia,
\emph{Tower of bubbles for almost critical problems in general domains},
J. Math. Pures Appl. \textbf{93} (2010), 1--40.
\href{https://doi.org/10.1016/j.matpur.2009.08.001}{doi:10.1016/j.matpur.2009.08.001}.

\bibitem{Rey1990}
O. Rey,
\emph{The role of the Green's function in a non-linear elliptic equation
involving the critical Sobolev exponent},
J. Funct. Anal. \textbf{89} (1990), 1--52.
\href{https://doi.org/10.1016/0022-1236(90)90002-3}{doi:10.1016/0022-1236(90)90002-3}.

\bibitem{RosOtonSerra}
X. Ros-Oton and J. Serra,
\emph{The Dirichlet problem for the fractional Laplacian: regularity up to the boundary},
J. Math. Pures Appl. \textbf{101} (2014), 275--302.
\href{https://doi.org/10.1016/j.matpur.2013.06.003}{doi:10.1016/j.matpur.2013.06.003}.

\bibitem{RosOtonSerraPohozaev}
X. Ros-Oton and J. Serra,
\emph{The Pohozaev identity for the fractional Laplacian},
Arch. Ration. Mech. Anal. \textbf{213} (2014), 587--628.
\href{https://doi.org/10.1007/s00205-014-0740-2}{doi:10.1007/s00205-014-0740-2}.

\bibitem{ServadeiValdinociLow}
R. Servadei and E. Valdinoci,
\emph{A Brezis--Nirenberg result for non-local critical equations in low dimension},
Commun. Pure Appl. Anal. \textbf{12} (2013), 2445--2464.
\href{https://doi.org/10.3934/cpaa.2013.12.2445}{doi:10.3934/cpaa.2013.12.2445}.

\bibitem{ServadeiValdinociHigh}
R. Servadei and E. Valdinoci,
\emph{The Brezis--Nirenberg result for the fractional Laplacian},
Trans. Amer. Math. Soc. \textbf{367} (2015), 67--102.
\href{https://doi.org/10.1090/S0002-9947-2014-05884-4}{doi:10.1090/S0002-9947-2014-05884-4}.

\bibitem{ServadeiValdinociVariational}
R. Servadei and E. Valdinoci,
\emph{Variational methods for non-local operators of elliptic type},
Discrete Contin. Dyn. Syst. \textbf{33} (2013), 2105--2137.
\href{https://doi.org/10.3934/dcds.2013.33.2105}{doi:10.3934/dcds.2013.33.2105}.

\bibitem{SunWeiYang2025}
L. Sun, J.-C. Wei and W. Yang,
\emph{On Brezis' first open problem: a complete solution},
preprint (2025), \href{https://arxiv.org/abs/2503.06904}{arXiv:2503.06904}.

\bibitem{SunWeiYang2026}
L. Sun, J.-C. Wei and W. Yang,
\emph{On the 3-D Brezis--Nirenberg problem with small parameter},
Commun. Contemp. Math. \textbf{28} (2026), no.~5, article 2640003.
\href{https://doi.org/10.1142/S0219199726400031}{doi:10.1142/S0219199726400031}.

\end{thebibliography}
\end{document}